\documentclass[11pt,reqno]{amsart}

\usepackage{amsmath,amssymb,amsthm,mathtools,mathabx}
\usepackage[colorlinks=true,
            linkcolor=blue,
            urlcolor=cyan,
            citecolor=green]{hyperref}
\usepackage{tikz-cd}

\usepackage[
backend=biber,
style=alphabetic,
sorting=nty
]{biblatex} 
\theoremstyle{plain}
\newtheorem{theorem}{Theorem}[section]
\newtheorem{lemma}[theorem]{Lemma}
\newtheorem{corollary}[theorem]{Corollary}
\newtheorem{conjecture}[theorem]{Conjecture}
\newtheorem{proposition}[theorem]{Proposition}
\theoremstyle{definition}
\newtheorem{definition}[theorem]{Definition}

\newcommand{\R}{\mathbb{R}}
\newcommand{\C}{\mathbb{C}}
\newcommand{\Z}{\mathbb{Z}}
\newcommand{\Q}{\mathbb{Q}}
\newcommand{\A}{\mathbb{A}}
\newcommand{\dual}{\vee}
\newcommand{\eps}{\varepsilon}
\newcommand{\SDel}{\mathbb{S}}

\newcommand{\Hom}{\operatorname{Hom}}
\newcommand{\End}{\operatorname{End}}
\newcommand{\Hod}{\operatorname{Hod}}

\newcommand{\Gal}{\operatorname{Gal}}

\newcommand{\tens}{\otimes}
\newcommand{\ol}[1]{{\overline{#1}}}
\newcommand{\ul}[1]{{\underline{#1}}}
\newcommand{\wt}[1]{{\widetilde{#1}}}
\newcommand{\wh}[1]{{\widehat{#1}}}
\newcommand{\hNT}{\widehat{h}}
\DeclarePairedDelimiter{\norm}{\lVert}{\rVert}
\DeclarePairedDelimiter{\abs}{\lvert}{\rvert}

\DeclareMathOperator{\Sym}{Sym}
\DeclareMathOperator{\Tr}{Tr}

\usepackage{epigraph}

\begin{document}

\title{Pink and mixed Hybrid Conjecture for $\mathcal{A}_g$}
\author{Rodolphe Richard}
\address{Department of Mathematics, University of Warwick}
\email{rodolphe.richard@normalesup.org}
\dedicatory{\raggedleft ``The Awen I sing / From deep I bring it in''\\ \raggedleft Taliesin (attributed)}

\date{\today}

\subjclass[2020]{Primary ??N??; Secondary ??K??}

\begin{abstract}
We prove the \emph{Pink Conjecture} on mixed Hecke orbits, and the more general \emph{Mixed Hybrid Conjecture}, for universal abelian varieties, the most important mixed Shimura varieties, over~$\ol{\Q}$. This implies the André-Oort Conjecture, the generalised André-Pink-Zannier Conjecture and the Hybrid Conjecture for Shimura varieties of abelian type. This also implies the Mordell-Lang conjecture for abelian varieties, and in particular the Manin-Mumford Conjecture and the Mordell Conjecture. This also implies the mixed André-Oort Conjecture, and the Pink Conjecture on generalised Hecke orbits in mixed Shimura varieties,  for universal abelian varieties. 

The extent of our results cover as well mixed Shimura varieties of Kuga type over a pure Shimura variety of abelian type.

The mixed hybrid conjecture is an important case of the Zilber-Pink conjectures.


\end{abstract}

\maketitle

\setcounter{tocdepth}{1}
\tableofcontents

\section{Introduction}\label{sec:introduction}

We prove the Pink Conjecture and the more general Mixed Hybrid conjecture in the universal abelian varieties~\ref{conj:MHCAg}, and by extension in mixed Shimura varieties of Kuga type over a pure Shimura variety of abelian type, for subvarieties defined over~$\ol{\Q}$. This extends several important results of Diophantine and Arithmetic Geometry. The Pink conjecture was previously studied by Gao~\cite{Gao:APZ} and Dill~\cite{Dill:20}. Their work is important to this article.
This article and the presented research was not generated.

\subsection{} We situate our result in the current landscape of Arithmetic and Diophantine Geometry.
We refer the reader to~\cite{Pila:Book} for statements of most of the Conjectures named below, and for further context.

We refer as "the Pink Conjecture" to the common generalisation \cite[Conj. 1.6]{PinkC05} of the Manin-Mumford Conjecture, the Mordell-Lang Conjecture, and a special case (cf. also~\cite{Yafaev:PhD} \cite{EdYa}) of the André-Oort Conjecture and André-pink-Zannier Conjecture. It is formulated in mixed Shimura varieties and is a particular case of the Zilber-Pink conjectures for mixed Shimura varieties.

Arguably the most important mixed Shimura varieties are the universal abelian varieties
\[
\mathcal{A}_g\to \mathbb{A}_g,
\]
Pink's conjecture for~$\mathcal{A}_g$ already implies the Manin-Mumford Conjecture, proved in the 80s (by M. Raynaud \cite{Raynaud:1983}, see also~\cite{Hindry:1988}, \cite{PZ:08}, \cite{R:Weyl1} \cite{R:Toulouse}), the original Mordell conjecture (proved by Faltings~\cite{Faltings:83}, \cite{Faltings:erratum}, \cite{Faltings:english}), and more generally the Mordell-Lang conjecture for abelian varieties (\cite{Faltings:91} \cite{Faltings91:general} for finitely generated subgroups (the Mordellic part), and~\cite{McQ95:Inventiones} for finite rank subgroups which, combined with~\cite{Vojta96:Inventiones} covers semi-abelian varieties as well, cf.~\cite[18.3 and subseq. ref.]{Pila:Book}), special cases of the André-Oort conjecture for abelian-type Shimura varieties, and the generalised Andre-Pink-Zannier conjecture for abelian-type, proved in the 2020s (\cite{RY:Compositio} \cite{RY:IHÉS}, cf. \cite{RY:Compositio-CRAS}\cite{RY:IHÉS-CRAS}).

The mixed hybrid conjecture for~$\mathcal{A}_g$ contains Pink's Conjecture for~$\mathcal{A}_g$, and
furthermore contains the André-Oort conjecture for abelian-type, to the full extent proved in the 2010s (see \cite[Part I, \S6]{Pila:Book} and references therein), the Mixed André-Oort conjecture studied by~\cite{Gao:CRAS} (which proves it follows from the André-Oort conjecture) for~$\mathcal{A}_g$, and the Hybrid conjecture~\cite{RY:LMSLNS} (generalising André-Oort conjecture and André-Pink-Zannier conjecture) for abelian type Shimura varieties~\cite{RY:LMS}.

The André-Oort conjecture has been announced in general \cite{AOFinal} (using~\cite{BSY}) and conditionally proved in~\cite{KUY} assuming the recently announced GRH. The general case of the André-Pink-Zannier Conjecture is widely open, and would follow from the weak adelic form of Mumford-Tate conjecture~\cite{RY:Compositio}. 
Assuming the weak adelic form of Mumford-Tate conjecture: we expect the proofs used here to apply to the mixed hybrid conjecture in Kuga-type mixed Shimura varieties; we believe the strategy followed here can be succesfully be applied to all mixed Shimura varieties. Any approach to the André-Pink-Zannier conjecture through large Galois orbits (e.g. Equidistribution, Pila-Zannier method, would imply the generalised Mumford-Tate conjecture~\cite{UY:Shafa}). 

The Zilber-Pink conjectures for (pure) Shimura varieties have been reduced to a large Galois orbit conjecture~\cite{Daw:Review} \cite{RY:New}. The Zilber-Pink conjectures for Abelian varieties seem to have been announced.

We prove here a concrete form of the Mixed hybrid Conjecture formulated in \cite{RY:Hybrid1}, see Conjecture~\ref{conj:MHCAg} below, called the mixed hybrid conjecture for~$\mathcal{A}_g$. 
For pure Shimura varieties, the relation between the hybrid conjecture and the Zilber-Pink conjectures has been detailed in~\cite{RY:LMSLNS,BD}.

\subsection{} The hierarchy of conjectures can be pictured in the following diagram.
\begin{tikzpicture}[
    set/.style={draw=black!80, thick, rounded corners=18pt, fill opacity=0.2},
    header/.style={font=\bfseries\large},
    region/.style={font=\small\bfseries, align=center}
]

\draw[set, fill=red]    (-4.5, -1.2) rectangle (4.5,  3.3); 
\draw[set, fill=blue]   (-4.5, -3.3) rectangle (4.5,  1.2); 

\draw[set, fill=green]  (-4.5, -3.3) rectangle ( 2.0, 3.3); 
\draw[set, fill=yellow] (-1.5, -3.3) rectangle ( 4.5, 3.3); 

\node[header, red!70!black]    at (-6.1,  1.8) {Special points};
\node[header, red!70!blue]    at (-6.1,  0) {Hybrid orbits};
\node[header, blue!70!black]   at (-6.1, -1.8) {Hecke orbits};
\node[header, green!50!black]  at (-2.1,  4.0) {Abelian varieties};
\node[header, orange!50!green]  at (0,  4.6) {Mixed SV};
\node[header, orange!80!black] at ( 2.1,  4.0) {Shimura varieties};

\node[region] at (-2.8,  1.8) {Manin-\\Mumford};
\node[region] at ( 0.2,  1.8) {Mixed\\ André-Oort};
\node[region] at ( 3.2,  1.8) {André-Oort};

\node[region] at (-2.8,  0.0) {Mordell-Lang\\finite rank};
\node[region] at ( 0.2,  0.0) {Mixed\\Hybrid\\Conjecture};
\node[region] at ( 3.2,  0.0) {Hybrid\\Conjecture};

\node[region] at (-2.8, -2.0) {Mordell-Lang\\finite type};
\node[region] at ( 0.2, -2.0) {};
\node[region] at ( 3.2, -2.0) {André-\\Pink-\\Zannier};

\end{tikzpicture}
\subsubsection{}
The missing label, which could be "the mordellic part of Pink Conjecture", is the common overlap of two following particular case of the mixed hybrid conjecture. 

Pink conjecture is a particular case of the mixed hybrid conjecture where the "hybridisation" occurs in the fibers of the base pure Shimura variety: one study finite ranks subgroups. 

In the opposite, the Mordellic part (Theorem~\ref{thm:Main}) of the Mixed hybrid conjecture forgets about torsion points or "high denominator" points in the fibers, but keeps the hybridisation coming from pure Shimura variety.

\subsubsection{}
For~$\mathcal{A}_g$ the mixed hybrid conjecture was reduced to its Mordellic part, using methods of equidistribution and o-minimality pioneered in~\cite{RU}, inspired by the equidistribution approach~\cite{R:Weyl1} to the Manin-Mumford conjecture.

\subsection{Main result}
Let~$A$ be an abelian variety over an algebraically closed field of characteristic zero. An irreducible subvariety~$X$ of~$A$ is said to be weakly special if it is a coset, that is of the form~$a+B$ with~$a\in A$ and~$B\leq A$ an abelian subvariety. Weakly special subvarieties of Shimura varieties can be defined as the locally totally geodesic subvarieties, and have other characterisations (cf. \cite{Moonen}). When~$K$ is not algebraically closed, a~$K$-irreducible subvariety of an abelian~$K$-variety is said to be weakly special if at least one, and then all, of its geometric components is weakly special as a~$\ol{K}$-subvariety of~$A_{\ol{K}}$.
\begin{definition}[{Compare \cite[Prop. 1.1, \S3]{Gao:APZ}, cf.~\cite[\S1.2.2]{Gao:PhD}}]\label{def:wspecial}
An irreducible subvariety~$\mathcal{X}\subseteq \mathcal{A}_g$ is said to be \emph{weakly special} if
\begin{enumerate}
    \item \label{def:wspecial1}
    its image~$W$ in~$\mathbb{A}_g$ is a weakly special subvariety;
    \item \label{def:wspecial2} if~$\eta_W$ is the generic point of~$W$, the fibre~$X=\mathcal{X}_{\eta_W}$ is a~$K$-weakly special subvariety  and of the fibre~$A=\mathcal{A}_{g,\eta_W}$, where~$K=\C(W)$ is the fraction field.
    \item \label{def:wspecial3} the geometric components~$X'\subseteq X_{\ol{K}}$ are of the form~$a+B$ with~$B\leq A(\ol{K})$ defined over~$\ol{\C(W)}$ and~$a\in \mathcal{A}(\C)$ for a constant abelian subscheme~$\mathcal{A}\leq \mathcal{A_g}|_W$ over~$W$. 
\end{enumerate}

\end{definition}
Since~$\mathcal{X}$ is the~$\C$-Zariski closure any geometric component of the~${\C(W)}$-variety~$X_{\ol{\eta_W}}$, this gives a constructive description of weakly special subvarieties of~$\mathcal{A}_g$.

Consider pointed abelian varieties~$(A,P\in A)$ and~$(B,Q\in B)$. We say that~$(B,Q)$ is a quotient of~$(A,P)$ if~$\phi(P)=Q$ for some surjective morphism~$\phi:A\to B$. We say that~$(A,P)$ and~$(B,Q)$ are isogeneous if there is~$n\in\Z_{\geq0}$ such that~$(A,nP)$ is a quotient of~$(B,Q)$ and~$(B,nQ)$ is a quotient of~$(A,P)$. An interpretation is that Deligne's $1$-motives $[k\to kP:\Z\to A]$ and~$[k\to kQ:\Z\to B]$, viewed as mixed~$\Z$-Hodge structures, become isomorphic in the category of mixed~$\Q$-Hodge structures.
\begin{definition}
The \emph{hybrid orbit of~$(A,P)$ in~$\mathcal{A}_g$} is the set of~$(B,Q,\omega)\in\mathcal{A}_g$ such that there exits a CM abelian variety~$C$ such that~$(B,Q)$ is isogeneous to a quotient of~$(A^{g}\times C,((P,\ldots,P),0))$.    
\end{definition}
\begin{conjecture}[Mixed hybrid conjecture for~$\mathcal{A}_g$]\label{conj:MHCAg}
Let~$X$ be an irreducible subvariety of~$\mathcal{A}_g$ and~$\Sigma\subseteq \mathcal{A}_g$ be the the mixed hybrid orbit of~$(A,P)$. If~$X\cap \Sigma$ is Zariski dense in~$X$, then~$X$ is a weakly special.
\end{conjecture}
The present paper follows~\cite{RY:LMS} which, 
by a method combining equidistribution and o-minimality, reduced Conjecture~\ref{conj:MHCAg} to~\cite{RY:LMS} and the following.
\begin{definition}
The mordellic part of the hybrid orbit of~$(A,P)$ in~$\mathcal{A}_g$ is the set of~$(B,Q,\omega)$ such that, for some CM abelian variety,~$(B,Q)$ is a quotient of~$(A\times C,(P,0))$.
\end{definition}
\begin{theorem}[Mordellic part of Conjecture~\ref{conj:MHCAg}]\label{thm:Main} 
    Let~$X$ be an irreducible $\ol{\Q}$-subvariety of~$\mathcal{A}_g$, and let~$\Sigma$ be the mordellic part of the hybrid orbit of~$(A,P)$. If~$X\cap \Sigma$ is Zariski dense in~$X$, then~$X$ is a weakly special.
\end{theorem}

Some important particular cases of conjecture~\ref{conj:MHCAg} are the following
\begin{itemize}
    \item Assume~$A=0$: mixed André-Oort conjecture. 
    \item Assume~$P=0$: relative manin mumford over hybrid orbit.
    \item Assume~$\mathcal{X}$ is contained in the image of the $0$-section~$\mathbb{A}_g\to \mathcal{A}_g$, i.e.~$Q=0$: hybrid conjecture.
    \item Assume~$\mathcal{X}$ is contained in a fibre: Mordell-Lang.
\end{itemize}

\subsection{Strategy}
\subsubsection{} Recall Theorem~\ref{thm:Main} implies the Mordell conjecture and~\cite{Faltings:91}, that concerns rational points, and thus no lower bounds on Galois degree can be true on a mixed hybrid orbits.ew The proof cannot rely entirely on equidistribution of Galois orbits or on the Pila-Zannier method. 

We employ a strategy formerly used by Dill in~\cite{Dill:20}, with partial success.

The Mordellic part of Mordell-Lang conjecture was proved using Vojta-Faltings method. Our focus is on the articulations of two steps of the method:
\begin{itemize}
    \item Vojta inequality, between the Néron-Tate heights of points of interest, is obtained, using diophantine approximation in abelian varieties.
    \item Using geometry of Number arguments one derives the finiteness of the set of points of interest.
\end{itemize}
Vojta-Faltings method is, infamously, ineffective. Vojta inequality itself has been made effective in the 1990s (\cite{Evertse}, \cite{Ferretti}, \cite{Rem:produit}, \cite{Rem:IVds}, \cite{Rem:IVG}).This is the second step which introduces ineffectivity.

This opened the way for semi-effective results on Mordell-Lang conjecture in family of subvarieties of a same abelian variety \cite{McQ:CRAS} \cite{JvB}.

In our problem, we need to work with a varrying abelian varieties as well.

We recall that a polarisation~$\omega_B$ on an abelian variety~$B$ determines a Néron-Tate Height function~$\wh{h}_{\omega_B}:B(\ol{\Q})\to\R_{\geq0}$, and that \cite{RY:LMS} defines a complexity Height function $,,,\Delta...$ on the hybrid orbit ...
\begin{theorem}\label{thm:NTheights bounds}
Let~$\mathcal{X}\subseteq \mathcal{A}_g$ be a subvariety, let~$Z(\mathcal{X})\subseteq \mathcal{X}$ be its Ueno locus. As~$(B,Q,\omega_B)$ ranges through points of~$\mathcal{X}\subseteq Z(\mathcal{X})$ contained in the mordellic part of the hybrid orbit of~$(A,P)$, we have a polynomial domination
\[
\wh{h}_{B} \preccurlyeq \Delta(B).
\]
\end{theorem}
(Note that Theorem~\ref{thm:NTheights bounds} will eventually be superseded by Theorem~\ref{thm:Main}.)

\subsubsection{} 
A key technical result of~\cite{RY:LMS} is the Large Galois degree bound
\[
\Delta(A_s)\preccurlyeq [\Q(s):\Q]
\]
as~$A_s$ ranges the hybrid orbit of~$A$ in~$\mathbb{A}_g$, where~$\Delta(A_s)$ is a Height function constructed on the hybrid orbit, sometimes understood as a "complexity" (\cite{Daw:Review}, or viewed as a "discriminant" (\cite{RY:New}).

Since~$\mathcal{X}\smallsetminus Z(\mathcal{X}$ AND AP ARe defined over a number field~$K$, the set~$...$ is invariant under~$Gal(\ol{K}/K)$. From a point~$x_n \in X\smallsetminus U$, we obtain a set
\[
\{A_{\sigma(s)},\sigma(x)^\sigma|\sigma \in Gal(\ol{K}/K)\}
\]
of cardinality polynomially as big as~$\Delta(A_s)$, of complexity
\[
(\Delta,\wh{h})=
(\Delta,\wh{h}).
\]
This is enough to leverage the Pila-Zannier method. 


\subsubsection{} The proof of Theorem~\ref{thm:height bound} follows Vojta-Faltings methods. It relies on an effective and generalised variant of Vojta's inequality by Rémond~\cite{Rem:IVG} and then Dill (using/credit unpub work). This is~\cite[A.1]{Dill:20} \cite{Dill:GVRI}, which we regard as a black box, which encompasses the Diophantine approximation side of Vojta-Faltings method. 

As noted by~\cite{Dill:20}, a main difficulty is to prove the assumptions of~\cite[A.1]{Dill:20}. This is a geometric problem on lower bounds on the degrees of subvarieties of abelian varieties. 

We solve this difficulty by introducing two novel tools.
\begin{itemize}
    \item We use Hermitian algebra and Demailly strong positivity to study the corresponding problem for the homology cycle class of the subvarieties, viewed as currents.
    \item We select isogenies~$A_s \to A$ by viewing the space of polarisations on~$A$ as a symmetric space and applying reduction theory to it.
\end{itemize}

\subsection{Structure of the article}

\subsubsection{Part one}
A central point of the article is the Height bound Theorem~\ref{thm:height bound}.

\paragraph{} Sections~\ref{sec:Hermitian}--\ref{sec:geo bounds} establish the geometric assumption of Vojta-Rémond-Dill inequality. We need lower bound on degrees of direct image of some cycles by a composition of isogenies followed by Vojta-Faltings map.

\paragraph{} 
Section~\ref{sec:reduction} uses reduction theory in the ample cone viewed as a symmetric space, in order to select isogenies between polarised abelian varieties which are approximately polarised isogenies. The choice of such isogenies is crucial for the geometric assumptions and the arishmetic assumtpions of Vojta-Rémond-Dill inequalities to hold true. We establish quantitative bounds on the scaling factor that we will need later.

\paragraph{} 
Sections~\ref{sec:heights}--\ref{sec:arithmetic assumptions} establish the arithmetic assumption of Vojta-Rémond-Dill inequality. We need upper bounds on polynomial representations of morphisms of abelian varieties in given projective coordinates.

Section~\ref{sec:Vojta method} derives Theorem~\ref{thm:height bound} from the Vojta-Rémond-Dill inequality using Vojta method.

\subsubsection{Part two} Using Theorem~\ref{thm:height bound} we are able to implement Pila-Zannier method.

\paragraph{} 
An important device of the approach~\cite{RY:Compositio} \cite{RY:IHÉS} \cite{RY:LMS} hybrid conjecture~\cite{RY:LMSLNS} is a parametrisation of hybrid orbits by a reductive homogeneous variety allowing the use affine weil height functions as a complexity parameter. In section~\ref{sec:parametrisation} we construct a parametrisation of the \emph{mixed} hybrid orbit~$\Sigma$ by rational points of a affine variety.

\paragraph{} 
The strategy of op.cit. use a reduction to the geometric part of André-Oort conjecture~\cite{Ullmo:Applications} or \cite{RU}. We use Z. Gao's extension~\cite{Gao:PhD} of~\cite{Ullmo:Applications}, the geometric part of the mixed André-Oort conjecture. This involves a reduction process passing to quotient mixed Shimura varieties. This requires to discuss the Kuga type mixed Shimura varieties in general. In passing, we define the mixed hybrid orbits and formulate in passing the mixed hybrid conjecture in this context. This is the part that allows us to prove Conjecture~\ref{conj:MHCAg} not only for the universal abelian varieties but also for mixed Shimura varieties of Kuga type over an pure Shimura variety of abelian type. We need to prove some functoriality properties of mixed hybrid orbits.

\paragraph{} 
In section~\ref{sec:Main} we prove the reduction of the mixed hybrid conjecture to the geometric part of mixed André-Oort conjecture.

\subsection{} The Research was supported by the University of Manchester.

\section{Hermitian algebra}\label{sec:Hermitian}
Let~$V$ be a~$\C$-vector space of dimension~$m<\infty$. We denote the complex conjugate and the~$\C$-linear dual of~$V$ by~$\ol{V}$ and~$V^\vee$ respectively. The real structure~$V\tens_\R\C\simeq V\oplus_\C \ol{V}$ induces a real structre
\[
\left({\bigwedge}_\R^\bullet V\right)\tens_\R\C
\simeq
{\bigwedge}_\R^\bullet \left(V\oplus \ol{V}\right)
\simeq 
\left({\bigwedge}_\C^\bullet V\right)
\tens_\C
\left({\bigwedge}_\C^\bullet \ol{V}\right)=\bigoplus V_{p,q}.
\]
By functoriality,~$\ol{v \wedge v'}=\ol{v}\wedge\ol{v'}$. We can thus check on~$p=1$ that
\[
\forall v_1,\ldots,v_p\in V, \eta_{v_1,\ldots,v_p}
:=(i v_1\wedge \ol{v_1})\wedge\ldots\wedge(i v_p\wedge \ol{v_p})\in {\bigwedge}_\R^\bullet V.
\]

Let~$V^{\geq0}_{p,p}$ be the convex cone generated by the subset
\[
V^{pure}_{p,p}:=\{\eta_{v_1,\ldots,v_p}|v_1,\ldots,v_p\in V\}.\] Every~$T\in V^{\geq0}_{p,p}$ can be written, for some positive measure space~$(X,dx)$ and~$T(-):X\to V^{pure}_{p,p}$ integrable in~$V_{p,p}$,
\begin{equation}\label{eq:integral representation}
T=\int_X T(x)\, dx.
\end{equation}

We write~$T\geq T'$ for~$T'-T\in V^{\geq0}_{p,p}$, and say Demailly-positive for~$T\geq 0$. For any multilinear
\[
\Phi:\prod V_{p_i,p_i} \to V_{q,q},
\]
we deduce from~\eqref{eq:integral representation} and Fubini's theorem that
\begin{equation}\label{eq:multilinear principle}
F \geq 0\text{ on }\prod V^{pure}_{p_i,p_i} \Rightarrow
F \geq 0\text{ on }\prod V^{\geq0}_{p_i,p_i}.
\end{equation}
For instance, 
\begin{equation}
V^{\geq0}_{p_1,p_1}\wedge\ldots\wedge V^{\geq0}_{p_n,p_n}
\subseteq 
V^{\geq0}_{p_1+\ldots+p_n,p_1+\ldots+p_n}.    
\end{equation}

\subsection{}
Therefore~$\leq$ is an~$\R$-algebra order on  the commutative, finite, graded~$\R$-algebra~$(A_\bullet,\cdot):=({\bigoplus} V_{p,p},\wedge)$. It follows that for positive~$a_i\leq a'_i$ we have
\begin{equation}
    \label{eq:monotonicity}
0\leq a_1\cdot \ldots \cdot a_n\leq a'_1\cdot \ldots \cdot a'_n.
\end{equation}
We deduce that the expansion
\[
(a_1+\ldots+a_n)^m=\sum_{1\leq i_1,\ldots,i_m\leq n} a_{i_1}\cdot \ldots \cdot a_{i_m}
\]
is term-by-term Demailly-positive. It is thus greater than the sub-sum of its multilinear terms
\begin{equation}\label{eq:power em bound}
    (a_1+\ldots+a_n)^m\geq m!\cdot \sum_{1\leq i_1<\ldots<i_m\leq n} a_{i_1}\cdot \ldots \cdot a_{i_m} = m! \cdot e_m(a_1,\ldots,a_n),
\end{equation}
where~$e_m$ is the elementary symmetric polynomial.

Let~$T_i=\int T_i(x_i) dx_i$ be as in~\eqref{eq:integral representation} and assume~$T_i\geq \eps_i T$ with~$\eps_i\in\R_{\geq0}$ and~$T\geq0$. By~\eqref{eq:power em bound} and multilinearity of~$e_m$, Fubini theorem and the motonicity~\eqref{eq:monotonicity} we get 
\begin{align}\label{eq:mixed discriminant}
\!\int\!\!\left(\sum_{i=1}^n T_i(x_i)\right)^m \!\!\!\!dx_1\cdots dx_n&\geq m!\cdot e_m\!\left(\int T_1(x_1)dx_1,\ldots,\int T_n(x_n)dx_n\!\right)\\
&\geq 
m! \cdot \left(\prod \eps_i\right) \cdot e_m(T,\ldots,T)\\
&=m! \cdot {m\choose n} \cdot \left(\prod \eps_i\right) \cdot T^m.
\end{align}

\subsection{} We define~$V^{p,q}:= (V^\vee)_{p,q}$, and~$V^{p,p}_{\geq0}:=(V^\vee)^{\geq0}_{p,q}$. The natural duality bracket
\[
\langle -|-\rangle: V^{p,q}\times V_{p,q} \to \C, 
\]
is compatible with real structure and Demailly order:
\begin{equation}\label{eq:bracket positif reel}
\langle V_{\R}^{p,q}| V_{p,q,\R}\rangle\subseteq \R\qquad
\langle V_{\geq0}^{p,q}| V^{\geq0}_{p,q}\rangle\subseteq \R_{\geq0}.     
\end{equation}

\begin{proof}Compatibility with real structure follows from functoriality of the complex conjugation. The positivity statement is \cite[III \S1.A (1.7)]{Demailly}, combined with the principle \eqref{eq:multilinear principle}. 
\end{proof}

This identifies~$V^{1,1}$ with the space of \emph{sesquilinear} forms on~$V$, and~$V^{1,1}_\R$ with the subspace of \emph{Hermitian symmetric} forms (\cite[III \S1.A (1.5)]{Demailly}), and~$V^{1,1}_{\geq0}$ with the cone of \emph{semi-positive definite} hermitian forms on~$V$ (\cite[III \S1.A (1.7)]{Demailly}). We let~$V^{1,1}_{>0}$ be the subset of positive definite Hermitian forms, and we pick~$\omega\in V_{>0}^{1,1}$ 

We write~$\omega^{[p]}:=\omega^p/p!$ in~$(A^\bullet,\cdot):=({\bigoplus} V^{p,p},\wedge)$, and define
\[
\deg'_{\omega}(T)=\langle \omega^{[p]}|T\rangle: V_{p,p}\to \C.
\]
Then~\eqref{eq:bracket positif reel} implies $\deg'_{\omega}(V_{p,p,\R})\subseteq \R$ and~$\deg'_{\omega}(V^{\geq0}_{p,p})\subseteq \R_{\geq0}$.
To~$T\in V_{p,p}$ we associate the sesquilinear form~$\omega_T\in V^{1,1}$ defined by
\begin{equation}\label{eq:def omegaT}
    \forall v\in V,
\langle \omega_T|v\wedge \ol{v}\rangle
=
\langle \omega^{[p+1]}|T\wedge v\wedge \ol{v}\rangle.
\end{equation} 
One readily see that for~$T\in V^\R_{p,p}$ (resp.~$T\geq 0$) we have~$\omega_T\in V^{1,1}_\R$ (resp. $\omega_T\geq 0$).

We can check that the Euclidean norm associated with~$\omega$ is given
by
\[
\forall v\in V, \norm{v}_\omega:=\Re(\omega(v,v))=\deg'_{\omega}(iv\wedge \ol{v})?
\]
More generally, the associated standard hermitian structure~$\bigwedge^{\bullet} V$, is such that
\[
\forall \delta\in V_{p,p},\norm{\delta}^2=\deg'_{\omega}(?\cdot \delta\wedge \ol{\delta}). 
\]
Indeed it is enough to compute to check the identity on a basis ?NO.

\subsubsection{} Let~$W,W'\leq V$ be~$\C$-linear subspaces generated by~$v_1,\ldots,v_p$ and~$v'_1,\ldots,v'_{p'}$. 
Let~$P_{W^\bot}$ be the orthogonal projector~$V\to W^\bot$, and let~$\omega_W:=P^\ast_{W^\bot} \omega=\omega|_{W^{\bot}}\oplus 0\cdot \omega|_{W}$. The identity of hermitian forms
\[
\omega_{\eta_{v_1,\ldots,v_p}}=\deg_{\omega}(\eta_{v_1,\ldots,v_p})\cdot \eta_{W}
\]
can be checked... From~$0\leq \omega_W\leq \omega$ we get
\[
\omega_{T}\leq \deg'_{\omega}(T)\cdot \omega
\]
for~$T=\eta_{{v_1,\ldots,v_p}}\in V^{pure}_{p,p}$ and, by the principle~\eqref{eq:multilinear principle} for~$T\geq0$. Therefore
one diagonalisation~$\omega_T$ in a Hermitian basis of~$\omega$ is such that
\[
\omega_T=\begin{pmatrix}
    \eps_1(T)&&\\
    &\ddots&\\
    &&\eps_m(T)
\end{pmatrix} \cdot \deg'_{\omega}(T) \cdot \omega,
\]
with~$0\leq \eps_1(T)\leq \ldots \leq\eps_m(T) \leq 1$.
It follows
\begin{equation}\label{eq:eps1 bound}
\frac{\omega_T^{m}}{\omega^{m}}=\frac{\omega_T^{[m]}}{\omega^{[m]}} = \left(\prod \eps_i(T)\right) \deg'_{\omega}(T)^m \leq \eps_1(T) \deg'_{\omega}(T)^m.
\end{equation}
We note that
\begin{equation}\label{eq:eps vs eps1T}
    \omega_T\geq \eps_1(T)\cdot \deg'_\omega(T) \cdot \omega
\end{equation}
and
\begin{equation}\label{eq:eps1 as quotient}
    \eps_1(T) = \inf_{0\neq v\in V} \frac{\norm{v}^2_{\omega_T}/\deg'_{\omega}(T)}{\norm{v}^2_\omega}
=
\inf_{0\neq v\in V} \frac{\langle\omega^{[p+1]} | T\wedge i v\wedge \ol{v}\rangle}{\langle\omega^{[p]} | T\wedge i v\wedge \ol{v}\rangle\cdot \langle\omega | i v\wedge \ol{v}\rangle},
\end{equation}
and
\begin{equation}\label{eq:eps1 avec cout}
\eps_1(T)\cdot \deg'_{\omega}(T)\geq \frac{\omega_T^m}{\omega^m}\cdot \deg'_{\omega}(T)^{1-m}.    
\end{equation}

\subsection{} Substituting~$T_i=\int T_i(x_i)$ with~$\omega_{T_i}=\int \omega_{T_i(x_i)}dxi$ and~$\eps_i$ with the right-hand-side of~\eqref{eq:eps1 avec cout}, the relation~\eqref{eq:mixed discriminant} yields
\begin{lemma}Let~$T_i=\int T_i(x_i)$ be as in~\eqref{eq:integral representation} and~$\omega_{T}$ be defined by~\eqref{eq:def omegaT}, for~$1\leq i\leq n$. Then 
\begin{multline}
    \int\frac{\left(\sum \omega_{T_i(x_i)}\right)^m}{\omega^m} ~dx_1\cdots dx_n
\geq m! \cdot {m\choose n} \cdot \prod \left( \eps_1(T_i)\cdot \deg_{\omega}(T_i)\right)\\
\geq m! \cdot {m\choose n} \cdot \left(\prod\frac{\omega^m_{T_i}}{\omega^m}\right)\cdot \left(\prod \deg_{\omega}(T_i)\right)^{1-m}.
\end{multline}
\end{lemma}
\begin{corollary} If~$\omega^m_{T_i}\in \frac{1}{a_i}\Z_{>0}\cdot \omega^m$, then
\[
\int \frac{\left(\sum\omega_{T_i(x_i)}\right)^m}{\omega^m} ~dx_1\cdots dx_n \geq \frac{n!}{m!}\cdot \frac{1}{\prod a_i}\cdot \left(\prod \deg_{\omega}(T_i)\right)^{1-m}.
\]
\end{corollary}

\subsection{}
\begin{theorem}[Hermitian angles theorem] 
\label{thm:angles} 
Let~$W,W'\leq V$ be~$\C$-linear subspaces of~$V$ of dimension~$p$ and~$p'$.
We have
\[
{\omega_W|_{W'}}^{[p']}
=
\langle \omega^{[p+p']}| \eta_W\wedge \eta_{W'}\rangle \cdot {\omega|_{W'}}^{[p']}. 
\]
Let~$\pi=\pi_{W^\bot}:V\to W^{\bot}$ be the orthogonal projection. We have
\[
\deg'_{\omega}(\eta_{W}\wedge\eta_{W'})=\abs{\det(\pi|_{W'})}^2=\frac{\pi|_{W'}^\ast \omega^{\dim(W')}}{\omega|_{W'}^{\dim(W')}}
\]
where~$\det(\pi|_{W'})$ is computed in orthonormal bases of~$W'$ and~$\pi(W')$.
\end{theorem}
\begin{proof}
The map~$A:W_1\oplus W_2\to W_1+W_2$ induces
\[
\det(A)\tens \det(\ol{A}):W_1^{d_1,d_1}\tens W_1^{d_2,d_2}\to (W_1+W_2)^{d_1,d_1}.
\]
In orthonormal bases of~$W_1$, $W_2$ and~$W_1+W_2$, we check
\[
\det(A)\tens \det(\ol{A})(
\omega|_{W_1}^{d_1}\tens 
\omega|_{W_2}^{d_2})=\abs{\det(A)}^2\cdot \omega|_{W_1+W_2}^{d_1+d_2}
\]
where~$\abs{\det(A)}^2$ is computed by a representative matrix in such bases.
Passing to dual bases, we obtain
\[
 \eta_{W_1}\wedge \eta_{W_2}=\abs{\det(A)}^2\cdot  \eta_{W_1+W_2}.
\]
The natural map~$B:(W_1+W_2,\omega|_{W_1+W_2}\to (W_1,\omega|_{W_1})\oplus(W_1^{\bot}\cap W_2,\omega_{W_1^{\bot}\cap W_2})$ is an isometry, hence~$\abs{\det(B)}=1$. We deduce~$\abs{\det(B\circ A)}^2=\abs{\det(A)}^2$.
But, with~$\pi=
\pi_{W_1^\bot}|_{W_2}$
\[
B\circ A = Id_{W_1}\oplus \pi.
\]
We deduce
\[
\eta_{W_1}\wedge \eta_{W_2}=\abs{\det(\pi)}^2\cdot  \eta_{W_1+W_2}.
\]
By definition,~$\abs{\det(\pi)}^2=\pi^\ast (\omega)^{d_2}/\omega_{W_2}^{d_2}$. Applying~$\deg'_\omega$, we obtain, 
\[
\deg'_{\omega}(\eta_{W_1}\wedge \eta_{W_2})=\abs{\det(\pi)}^2=\pi^\ast (\omega)^{d_2}/\omega|_{W_2}^{d_2}.\qedhere
\]
\end{proof}

\section{Quantitative McQuillan-Rémond-Dill Lemma}\label{sec:QMRD}
\begin{theorem}[Quantitative hermitian McQuillan-Rémond-Dill Lemma]
\label{thm:QuantitativeMRD}
Let~$(V,\omega)$ be a~$m$-dimensional Hermitian space, let~$\Delta:V\to V^m$ be the diagonal map, and consider Demailly-positive~$T_i\in V^{\geq0}_{p_i,p_i}$ for~$1\leq i\leq n$. Let $p:=p_1+\ldots+p_n$, and~$T:=T_1\tens\ldots \tens T_n\in (V^{\oplus n})_{p,p}$ and let~$\omega^{\boxplus n}$ be the Hermitian structure on~$V^n$.
Then
\[
\deg'_{\omega^{\boxplus n}}(T\wedge \eta_{\Delta(V)})
\geq 
\frac{m!}{n^m}\cdot {m \choose n}\cdot \prod \eps_1(T_i) \deg'_\omega(T_i).
\]
where~$\eps_1(T_i)\deg'_\omega(T_i)^m=\inf_{0\neq v\in V}
\frac{\left\langle \omega^{[p_i+1]}\middle| T_i\wedge v\wedge \ol{v} \right\rangle}{\langle \omega| v\wedge \ol{v}\rangle}\geq \frac{\omega_{T_i}^m}{\omega^m}\cdot\deg_{\omega}(T)^{1-m}$.
\end{theorem}
An immediate corollary is the following non-quantitative variant, in which we write~$\ker(T):=\{v\in V|v\wedge T=0\}$. 
\begin{corollary}
    If moreover~$n\geq m$ and~$\ker(T_1)=\ldots=\ker(T_n)=\{0\}$,
    \[
    T\wedge \eta_{\Delta(V)}\neq 0.
    \]
\end{corollary}
An interpretation in terms of incidence of linear subspaces is the following.
\begin{corollary}\label{coro:McQRD}
Assume moreover that~$T_i=\int_{X_i} \eta_{W_i(x_i)}d\mu_i(x_i)$ for~$p_i$-dimensional subspaces~$W_i(x_i)\leq V$.

Assume that for every~$0\neq v \in V$, and every~$1\leq i\leq n$, we do not have the almost everywhere property
\[
\forall_{\text{a.e.}} x_i \in X_i,
v\in W_i(x_i)
\]

Then we do not have
\[
\forall_{\text{a.e.}} x \in X, W_1(x_1)\oplus\ldots\oplus W_n(x_n) \cap \Delta(V) = 0.
\]
\end{corollary}
The motivation for Theorem~\ref{thm:QuantitativeMRD} is to effectivise the following.
\begin{corollary}[McQuillan-Rémond-Dill {\cite{McQ:CRAS}[Lemme 2.2] \cite[Lemme 2.1]{Rémond:2000} cf. \cite[p.1530]{Dill:20}}]
Let~$X_i$ be purely~$p_i$-dimensional subvarieties of an abelian variety~$A$, for~$1\leq i\leq n\geq m:=\dim(A)$.

Assume~$Stab_A(X_i)$ is finite for every~$i$.
Then the map 
\[
X:=X_1\times \ldots \times X_n\to A^n\to A^n/\Delta(A)
\]
is generically finite onto its image on some component of~$X$.
\end{corollary}
We only sketch the proof.
\begin{proof} Without loss of generality we may assume the~$X_i$ are irreducible. Let~$T=[X_i]\in H_{2p_i}(A;\Z)$ be the homology class of~$X_i$. Let~$\omega$ be a Kähler form on~$A$ viewed as hermitian structure on~$V:=H_1(A;\R)$. Then we have~$T_i=\int_{X_i} \eta_{W_i(x_i)}d\mu_i(x_i)\in V^{\geq0}_{p_i,p_i}$ with~$d\mu_i=\omega^{[p_i]}|_{X_i}$ and~$W_i(x_i)$ the tangent space at~$x_i$, which is well-defined $\mu_i$-almost everywhere.

One checks that~$v\in \ker [X_i]$ if and only if~$v$ is tangent almost everywhere to~$X_i$. We can deduce that~$\ker[X_i]=Lie(Stab_A(X_i))$.

Therefore, the assumption on~$Stab_A(X_i)$ implies the assumption of Corollary~\ref{coro:McQRD} with~$T_i=[X_i]$. From there we deduce that~$W_1(x_1)\oplus\ldots\oplus W_n(x_n) \cap \Delta(V) = 0$ generically and the Lemma follows.
\end{proof}

We need the following generalisation.
\begin{theorem}[Hybrid version of Theorem~\ref{thm:QuantitativeMRD-Hybrid}]
\label{thm:QuantitativeMRD-Hybrid}
Let~$(V,\omega)$ be a~$m$-dimensional Hermitian space, let~$U$ be a subspace and let~$\Delta:V\to V^m$ be the diagonal map, and consider Demailly-positive~$T_i\in V^{\geq0}_{p_i,p_i}$ for~$1\leq i\leq n$. Let $p:=p_1+\ldots+p_n$, and~$T:=T_1\tens\ldots \tens T_n\in (V^{\oplus n})_{p,p}$ and let~$\omega^{\boxplus n}$ be the Hermitian structure on~$V^n$.
Then
\[
\deg'_{\omega^{\boxplus n}}(T\wedge \eta_{\Delta(U)})
\geq 
\frac{m!}{n^m}\cdot {m \choose n}\cdot \prod e_{U,T_i}.
\]
where
\begin{multline}
e_{U,T_i} := \inf_{0\neq v\in U}
\frac{\left\langle \omega^{[p_i+1]}\middle| T_i\wedge v\wedge \ol{v} \right\rangle}{\langle \omega| v\wedge \ol{v}\rangle}
\geq\\ 
\eps_1(T_i)\deg'_\omega(T_i)^m=\inf_{0\neq v\in V}
\frac{\left\langle \omega^{[p_i+1]}\middle| T_i\wedge v\wedge \ol{v} \right\rangle}{\langle \omega| v\wedge \ol{v}\rangle}\geq \frac{\omega_{T_i}^m}{\omega^m}\cdot\deg_{\omega}(T)^{1-m}.
\end{multline}
\end{theorem}

\subsection{Proof of Theorem~\ref{thm:QuantitativeMRD-Hybrid}}
By~\eqref{eq:integral representation} we have integral representations
\[
T_i=\int_{X_i} \eta_{W_i(x_i)}d\mu_i(x_i)
\]
for positive measure spaces~$(X_i,\mu_i)$ of bounded mass, and measurable families of~$p_i$-dimensional subspaces~$W_i(x_i)\leq V$.

By Theorem~\ref{thm:angles} for the subspaces~$W=W_1(x_1)\oplus\ldots\oplus W_n(x_n)$  and~$W'=\Delta(U)$ in the hermitian space~$(V^{\oplus n},\omega^{\boxplus n})$,and linearity of~$\deg_{\omega^{\boxplus n}}(~)$ we have
\begin{multline}
    \deg_{\omega^{\boxplus n}}
    \left(\eta_{\Delta(U)} \wedge (\int \bigotimes \eta_{W_i(x_i)}  dx_1\ldots dx_m)\right)
\\=
\int \deg_{\omega^{\boxplus n}}(\eta_{\Delta(U)}\wedge \bigotimes \eta_{W_i(x_i)} ) dx_1\ldots dx_m
\\=
\int \deg_{\omega^{\boxplus n}}(\eta_{\Delta(U)}\wedge \eta_{W} ) dx_1\ldots dx_m
\\=
\int \frac{\bigl( (\pi_{W^\bot}|_{\Delta(U)})^\ast  (\omega|_{W^\bot})\bigr)^m}
{(\omega^{\boxplus n}|_{\Delta(U)})^m}dx_1\ldots dx_m
\end{multline}
Let us apply~$\Delta|_U^\ast=(U\to V)^\ast \circ \Delta^\ast$, remarking that~$\Delta|_U^\ast \omega^{\boxplus n}=n\omega|_U$ and 
\[
\Delta|_U^\ast \circ \left(\pi_{\bigoplus W_i^\bot}\right)^\ast  (\omega|_{\bigoplus W_i^\bot})=
\sum \pi_i^\ast \omega_{W_i^\bot}|_U = \sum \omega_{\eta_{W_i}}|_U.
\]
We obtain, combining with~\eqref{eq:mixed discriminant},
\begin{multline}
\deg_{\omega^{\boxplus n}}(\eta_{\Delta(U)} \wedge T)
=
\int \frac{\left(\sum \omega_{W_i(x_i)}|_U\right)^m}{(n \omega|_U)^m} dx_1\ldots d x_m
\\
\geq \frac{ m! }{ n^m}\cdot {m\choose n}
\prod \eps_1(T_i) \deg'_\omega(T_i).
\\ TODO 
\geq \frac{ m! }{ n^m}\cdot {m\choose n}
\prod e_{U,T_i}.
\end{multline}
This concludes the proof of Theorem~\ref{thm:QuantitativeMRD}.

\section{Balanced isogenies and Minimal angle of integral Hodge cycles}\label{sec:angle bound}
We consider~$m$-dimensional polarised abelian varieties~$(A,\omega)$ and~$(B,\omega')$ and an isogeny~$\phi:B\to A$ such that~$d^-\omega'\leq \phi^\ast\omega\leq d^+ \omega'$, for some~$d^-,d^+\in\R_{>0}$, where we view~$\omega$ and~$\omega'$ as hermitian structures on~$V=H_1(A;\R)$ and~$V'=H_1(B,\R)$.
The group of Hodge (homology) cycles of degree~$p$ on~$A$ is~$Hod_p(A):=H_p(A;\Z)\cap V_p,p$.
We define~$Hod^{\geq0}_p(A):=H_p(A;\Z)\cap V^{\geq0}_{p,p}$.

\begin{proposition}\label{prop:angle bound}
    Let~$T'\in Hod^{\geq0}_p(B)$ be such that~$\ker(T')=0$.
    Then
    \[
    \frac{\omega^m_{\phi(T)}}{\omega^m}\geq
    \frac{{(d^-)}^{pm}}{{(d^+)}^m}\cdot \frac{1}{\deg_{\omega'}(B)}    \]
\end{proposition}
We first prove a Lemma.
\begin{lemma}\label{eq:integralite trivia}
    Let~$T$ be a positive Hodge cycle of degree~$p$ on~$A$. 
    \begin{itemize}
    \item Then~$\omega_T \in H^2(A;\Z)$
    \item Then
    \[
    \omega^m_{T}\in H^{2m}(A,\Z) = \frac{\omega^m}{\langle \omega^m|[A]\rangle}\cdot \Z\]
    \item If~$T$ is positive, then
    \begin{equation}
        \label{eq:ratio geq 1/deg}
    \frac{\omega_{T}^m}{\omega^m}\geq  \frac{1}{\deg_\omega(A)}\cdot \Z_{\geq0}.
    \end{equation}
    \item we have and~$\omega_{T'}^m=0$ if and only if~$\ker(T)\neq 0$.
    \end{itemize}
\end{lemma}
\begin{proof}[Proof of Lemma~\ref{eq:integralite trivia}]
Consider~$\lambda,\lambda'\in H_1(A;\Z)$. Then, by~\eqref{eq:def omegaT},
\[
\langle \omega_T|\lambda\wedge \lambda'\rangle
=\langle \omega^{[p+1]}| T\wedge \lambda \wedge \lambda'\rangle.
\]
Since~$T\in H_{2p}(A;\Z)$, we have~$T\wedge \lambda\wedge\lambda'\in  H_{2p+2}(A;\Z)$. Since~$\omega^{[p+1]}\in H^{2p+2}(A;\Z)$, we have~$\langle \omega_T|\lambda\wedge \lambda'\rangle\in\Z$. Therefore~$\langle \omega_T|H_2(A;\Z)\rangle \subseteq \Z$. This proves~$\omega_T\in H^2(A;\Z)$.

By~ref?, we deduce~$\omega_T^{[m]}\in H^{2m}(A;\Z)$.

Since~$[A]$ is the basis of~$H_m(A;\Z)\simeq H^m(A;\Z)$, we have
\[
H^{2m}(A;\Z) = \frac{1}{\deg_{\omega}(A)}\cdot \omega^m \Z
\]

If~$T$ is positive, then~$\omega_T$ is positive, and~$\omega_T^m \in H^{2m}(A;\R)_{\geq0} = \omega^m\cdot \R_{\geq0}$.
We deduce~\eqref{eq:ratio geq 1/deg}.

From~\eqref{eq:def omegaT} comes~$\ker(R)=\ker(\omega_T)$. We deduce the last conclusion, for instance by diagonalising~$\omega_T$ in an orthonormal basis of~$\omega$.
\end{proof}

\subsection{Proof of Proposition~\ref{prop:angle bound}}
We first observe, with~$\omega''=\phi^\ast\omega$,
\[
 \frac{\omega^m_{\phi(T)}}{\omega^m}
 =
  \frac{\omega''^m_{T}}{\omega''^m}
\]
On~\eqref{eq:def omegaT}, we see, using~$d^-\omega'\leq\omega''$, that
\(
\omega''_T\geq (d^-)^p \omega'_T
\),
whence
\[
{\omega''_T}^m\geq {(d^-)}^{pm} {\omega'}_T^m.
\]
From Lemma~\ref{eq:integralite trivia} and our assumption, we get
\[
{\omega'}_T^m \geq \frac{1}{\deg_{\omega'}(B)}\cdot \omega'^m.
\]
and using~$\omega'\geq \frac{1}{d^+}\omega''$, we obtain
\[
{\omega''_T}^m
\geq
{(d^-)}^{pm} {\omega'_T}^m
\geq 
\frac{{d^-}^{pm}}{\deg_{\omega'}(B)}{\omega'}^m
\geq
\frac{{(d^-)}^{pm}}{{(d^+)}^m\deg_{\omega'}(B)}{\omega''}^m
\]
This concludes the proof.

\section{Reduction theory for isogenies}\label{sec:reduction}
\begin{theorem}\label{thm:reduction theorem}
Let~$A$ be an abelian variety and denote its isogeny class by~$I(A)$, and, for~$B\in I(A)$ by~$dmin(A,B)$ the minimal degree of an isogeny~$B\to A$. There exists~$C(A)$ such that, for every polarisation~$\omega$ on~$A$, every~$B\in I(A)$ and every polarisationm~$\omega'$ on~$B$, there exists an isogeny~$\phi: B\to A$ and~$0<d^-\leq d^+<\infty$ such that~$d^+/d^-\leq C(A)$, and
\[
d^-\cdot \omega' \leq \phi^\ast \omega \leq d^+\cdot \omega'
\]
and, as~$B$ ranges through~$I(A)$, and~$\omega$ through polarisations on~$B$,
\[
d^+\leq C(A,\omega) \cdot dmin(A,B)\cdot \deg_{\omega'}(B).
\]
\end{theorem}

Without loss of generality we may assume that
\[
A=\prod {D_i}^{m_i}
\]
for pairwise non isogeneous simple abelian varieties~$D_1,\ldots,D_k$, and that~$\omega$ is of the form~
\begin{equation}\label{eq:reduction WLOG}
    \omega_{D_1}^{\boxplus m_1}\boxplus\ldots\boxplus \omega_{D_k}^{\boxplus m_k}.
\end{equation}
We consider the~$\Q$-algebraic group
\[
G=(\End(A)\tens\Q)^\times\simeq \prod GL(m_i,\End(D_i)\tens\Q)
\]
and the arithmetic subgroup~$\Gamma=G(\Q)\cap \End(A)=Aut(A)$.
Let
\[
T:=\prod GL(1)^{m_i}\leq G=\prod GL(m_i,\End(D_i)\tens\Q)\leq G
\]
be the maximal split torus given by the product of the diagonal subgroups. Let
\[
T_+=
\prod T_{i,+}:=\prod \{(a_{i,j})_{1\leq j\leq m_i}| t_{i,1}\leq \ldots\leq t_{i,m_i}\}
\]
be the product of the standard Weyl chambers. Let~$P=\prod P_i$ be the corresponding minimal parabolic, where~$P_i\leq GL(m_i,\End(D_i^{m_i})\tens\Q)$ is the stabiliser of the increasing filtration
\[
(F_{i,j})_j=(H_1(D_i;\Q)^j\oplus \{0\}^{m_i-j})_{1\leq j\leq m_i}
. 
\]

\subsection{Reduction theory}
We use the fact that the ample cone~$Amp(A):=Hod^1_{\geq0}(A)$ is an extended symetric space of non-compact type of the real reductive group~$G(\R)^+$: the action of~$G(\R)^+$ on~$Amp(A)$ is transitive, and the stabilisers are maximal compact subgroups.
\begin{proof}
Let~$\omega$ be a polarisation and~$-^\dagger:\End(A)\tens \Q\to \End(A)\tens \Q$ be the associated Rosati involution. By\cite[Lemma 5.2.5]{BL:CAV}, it is enough to establish the property for the cone of~$\dagger$-symmetric totally positive elements of~$\End(A)\tens \Q$. Over~$\R$. In~\cite[IV \S3, Theorem 6 (p. 208)]{Mu:AV} we have a classification of the irreducible factors of the pairs~$(\End(A)\tens \R,-^\dagger)$. This corresponds,~\cite[Chapter X, table IV (type IV), table V (type I-III), p. 516-518]{Helgason}, to the semisimple symmetric space of Cartan type AI, type IV ($\mathfrak{a}_n$), AII respectively. We extend these semisimple symmetric spaces by a flat factor given the~$\R$-split centre of~$(\End(A)\tens \R)^{\times,+} \simeq \R_{<0}^k$. This proves the claim.
\end{proof}

Borel-Harish-Chandra reduction theory of arithmetic groups tells us the following.
\begin{theorem}[cf. {\cite[13.1, 12.2]{Borel:Intro}}]
There exsits a compact subset~$U\subseteq 
\bigcap \{\ker (\chi:P(\R) \to \R_{>0}|\chi \in \Hom(G_\Q,GL(1)_\Q)\}$, and~$t_0\in T_{+}$ and a finite set~$C\subseteq G(\Q)$ such that
\[
Amp(A)=\Gamma\cdot C\cdot U\cdot t_0 \cdot T_{+}\cdot \omega,
\]
and such that~$tUt^{-1}\subseteq U$ for every~$t\in T_+$.
\end{theorem}
We fix~$U$ and~$t_0$, and
we say that~$\omega'$ is \emph{reduced}
if~$\omega'\in U\cdot t_0 \cdot T_{+}\cdot \omega$. Possibly clearing numerators by an element~$k(A)\in \Z_{\geq1}\cdot Id_A\subseteq \End(A)$, we may assume~$C^{-1}\subseteq \End(A)$. For each~$\omega'\in Amp(A)$ we choose~$\gamma_{\omega'}\in\Gamma$ and~$c_{\omega'}\in C^{-1}$ such that~$\omega'_{red}:=c_{\omega'}\cdot \gamma_{\omega'}\cdot \omega'$ is reduced.

We have~$\Hom(P,GL(1)_\Q)\simeq \Hom(T,GL(1)_\Q)$ and their standard basis
\begin{equation}\label{eq:def chij}
\chi_{i,j}:((t_{i,j})_{1\leq j\leq m_i})_{1\leq i\leq j}\mapsto t_i,j.    
\end{equation}

Then for~$\omega'_{red} = g \cdot \omega$ with~$g= u\cdot t_0 \cdot t$ with~$u\in U$ and~$t_0\cdot t=((t_{i,j})_j)_i\in T_+$, the quantities
\[
m_{i,j}(\omega'_{red}):=\chi_{i,j}(g)
\]
do not depend on the choice of~$g$. With~$T(A):=\min_{i,j} (t_0)_{i,j}/(t_0)_{i,1}$, we have
\[
\min_{i,j} m_{i,j}(\omega'_{red})
\geq T(A)\cdot 
\min_{i} m_{i,1}(\omega'_{red}).
\]

\subsection{Interpretation~$m_{i,j}(g\cdot \omega)$} We consider the determinant morphism 
\[
\det:G\to GL(\bigoplus H(D_i^{m_i};\Q)) \simeq GL\left(\sum 2 m_i \dim(D_i),\Q\right) \to GL(1). 
\]
Then, for~$g\in G(\R)$, we have
\[
\deg_{g\cdot \omega}(A)=\det(g)\cdot \deg_\omega(A).
\]
When~$g=u\cdot t\in P$, we can restrict~$g$ to an endomorphism of every~$F=F_{(j_i)_i}\prod F_{i,j_i}$. Let~$D=D_{(j_i)_i}
\simeq \prod D_i^{j_i}$ be the abalian subvariety corresponding to~$F$. We have similarly, writing~$\deg'(B):=\deg(B)/\dim(B)!$ for multiplicativity,
\[
\deg'_{g\cdot \omega}(D)
=
\det(g|_F)\cdot \deg'_{\omega}(D).
\]
Using assumption~\eqref{eq:reduction WLOG} and definition~\eqref{eq:def chij}, this becomes
\[
\deg'_{g\cdot \omega}(D)
=
\prod_{i=1}^k (\prod_{1\leq l\leq j_i} t_{i,j})^{2 \dim(D_i)}
\cdot 
\prod_{i=1}^k\deg'_{\omega_{D_i}}(D_i)^{j_i}
\]
In particular, for~$F$ of the form~$D_i$, (i.e~$j_{i'}=\delta^i_{i'}$), we have
\[
\min_{1\leq i\leq k} m_{i,1}(g\cdot \omega)
\geq
\min_{1\leq i\leq k} \frac{\deg'_{g\cdot \omega}(D_{(\delta^i_{i'})_{i'}})}{\deg'_{\omega_{D_i}}(D_i)}\geq \frac{\min_{1\leq i\leq k} \deg'_{g\cdot \omega}(D_{(\delta^i_{i'})_{i'}})}{\max_{1\leq i\leq k} \deg'_{\omega_{D_i}}(D_i)}.
\]

For a vector~$(\tau_l)\in \R^n_{>0}$, from~$\tau_l/\min \tau_{l'} \geq 1$ we deduce
\[
\max \tau_l/\min \tau_l\leq {\prod}^{n}_{l=1}\left(\tau_{l}/\min \tau_{l'}\right)
\]
and thus
\[
\max \tau_l\leq (\min \tau_l)^{1-n} \cdot \prod \tau_l.
\]
We assume~$g\cdot \omega$ is reduced. Combining the above yields
\[
\max_{i,j} m_{i,j}(g\cdot \omega)\leq 
\left(\frac{1}{T(A)}\cdot
\frac{
\max_{1\leq i\leq k} 
\deg'_{\omega_{D_i}}(D_i)}
{
\min_{1\leq i\leq k} 
\deg'_{g\cdot \omega}(D_{(\delta^i_{i'})_{i'}})}
\right)^{2\dim(A)}
\cdot \frac{\deg'_{g\omega}(A)}{\deg'_{\omega}(A)}
\]
Whenever~$\deg'_{g\cdot \omega}(D),\deg'_\omega(A)\in\Z_{\geq1}$, this yields
\begin{equation}
\label{eq:tij bound}
\max_{i,j} m_{i,j}(g\cdot \omega)\leq \left( \max_{1\leq i\leq k} 
\deg'_{\omega_{D_i}}(D_i)/T(A)\right )^{2\dim A}\cdot \deg'_{g\omega}(A).
\end{equation}

\subsection{Balancing renormalisation}
We define~$m_{\max}(\omega):=\max_{i,j} m_{i,j}(\omega)$ and 
\[
r_{i,j} = \lfloor m_{\max}/m_{i,j}\rfloor\in\Z_{\geq 1}.
\]
Then
\[
r=r_{\omega_{red}}=((r_{i,j})_j)_i \in T(\Q)\cap \End(A), 
\]
and
\[
r\cdot ((m_{i,j})_{j})_{i} \in \prod  {]m_{\max}/2;m_{\max}]}^{m_i}
\]
We define the balanced form of~$\omega'$ as
\[
\omega'_{bal}:=r_{\omega'_{red}}\cdot \omega'_{red}=c_{\omega'}\cdot\gamma_{\omega'}\cdot r_{\omega'_{red}}\cdot \omega'.
\]
Note that
\[
r\cdot \omega'_{red}= r u r^{-1} \cdot r \cdot t_0\cdot t\cdot \omega
\]
with~$u':=r u r^{-1}\in U$ and therefore
\[
\frac{1}{2} m_{\max}\cdot u'\cdot \omega\leq \omega'_{bal}\leq m_{\max}\cdot u' \cdot \omega.
\]

We define~$C(A,\omega)= \min\{\lambda\in\R| \forall u \in U, \lambda^{-1}\omega \leq u \omega \leq \lambda \omega\}$.
We have, with~$...$
\[
C(A,\omega)\leq C(A):=...
\]

We have
\begin{equation}
    \label{eq:omega bal bound}
\frac{1}{2 C(A)} m_{\max}\cdot \omega\leq \omega_{bal}\leq m_{\max}\cdot C(A) \cdot \omega.
\end{equation}

\subsection{Application to isogenies} Let~$\phi:B\to A$ be an isogeny. Then~$\phi^{\ast}:Amp(A)\to Amp(B)$ is a bijection. Let~$\omega'':={\phi^{\ast}}^{-1}(\omega')$. We 
have
\[
\omega''_{bal} = {\phi_{bal}^{\ast}}^{-1} (\omega')
\]
where~$\phi_{bal}:= r_{\omega_{red}''}\cdot c_{\omega''}\cdot \gamma_{\omega''}\cdot\phi\in Hom(B,A)$ is an isogeny.

Applying~$\phi_{bal}^\ast$ to~\eqref{eq:omega bal bound} gives
\begin{equation}\label{eq:isogeny balance red}
\frac{1}{C(A)}m_{\max}\cdot \omega' \leq \phi_{bal}^\ast \omega \leq 2\cdot 2\cdot c(A)\cdot m_{\max}\cdot \omega'.
\end{equation}

\subsection{Proof of Theorem~\ref{thm:reduction theorem}}
Let~$\phi_{min}:B\to A$ be an isogeny of degree~$dmin(A,B)$. We prove Theorem~\ref{thm:reduction theorem} for~$\phi=(\phi_{min})_{bal}$. 

We consider~$\omega''_{red}=\gamma_{\omega''}\cdot \omega''=g\cdot \omega$ with~$\omega''={\phi_{min}^\ast}^{-1}\omega'$ and~$g=u\cdot t_0\cdot t$.

We note that for~$C\leq A$, we have
$\deg_{\omega}(C)\in\Z_{\geq1}$ and
\[
\deg_{\gamma\cdot\omega''}(C)
\geq 
\deg_{\omega'}((\gamma\cdot \phi_{min})^{-1}(C))\in\Z_{\geq1}.
\]
 We can thus use the bound~\eqref{eq:tij bound}, in which~$\deg_{g\omega}(A)=\deg(\phi_{min})\cdot \deg_{\omega'}(B)$.

We conclude by~\eqref{eq:isogeny balance red}.


This concludes the proof of Theorem~\ref{thm:reduction theorem}.

\section{Geometric bounds: Generalised Dill Lemma 4.5}
\label{sec:geo bounds}

\begin{theorem}\label{thm:geo bounds}
    Let~$\phi_i:B_i \to A_0 \times C_i$ and~$d^{-}_i,d^{+}_i, c_i$ be such that
    \begin{equation}\label{eq:diomega0 assumptiom}
            d_i^-\omega_i\leq \phi_i^\ast \omega_0\leq d_i^+\omega_i,\qquad d^+_i/d^-_i\leq c_i.
    \end{equation}

    Let~$T_i$ be Demailly-positive integral $p_i$-Hodge cycles on~$B_i$.

    Then, with~$T=\bigotimes T_i$ and
    \[
    \theta^{-1}:= \frac{m!}{n^m}\cdot {m \choose n}\cdot \prod \frac{1}{\deg'_{\omega_i}(B_i)}\cdot \prod \frac{1}{c_i^{(2p_i+1)/2}},
    \]
    we have
    \[
    \deg ((\Phi\circ VF)_\ast(T)\geq \theta^{-1}\cdot  
    \prod d_i^{p_i}\prod \deg_{\omega_i}(T_i)^{1-m}.
    \]
\end{theorem}
Combining Theorem~\ref{thm:geo bounds} with Theorem~\ref{thm:reduction theorem} yields the following.
\begin{corollary} \label{cor:geo bounds}
    There exists~$\phi_i:B_i\to A_i$ such that~\eqref{eq:diomega0 assumptiom} holds true with~$c_i=C(A_0,\omega_0)$ and~$d^+_i\leq dmin(A,B)\cdot \deg_{\omega_i}(B_i)$.

    We have, with~$a_i= d^-_i\cdot b_i^2$,
    \[
    \deg_{A_0^{n-1}\times [] C}((\Phi\circ [b] [1,\sqrt d_i] \circ VF)_\ast(T)\geq \theta^{-1}\cdot  
    \prod a_i^{p_i}\prod \deg_{\omega_i}(T_i)^{1-m}.
    \]
    with
    \[
    \theta^{-1}
    =
    \frac{m!}{n^m}\cdot {m \choose n}\cdot C(A,\omega)^{(2p+2n)/2}\cdot \prod \frac{1}{\deg'_{\omega_i}(B_i)^{1-p_i?}}
    \]
\end{corollary}

\section{On heights}\label{sec:heights}

\subsection{}\label{sec:subsec on heights}
Let~$A$ be an abelian variety. Associated with a morphism~$\nu:A\to P_N$ of varieties are: the line bundle~$\mathcal{N}:=\nu^\ast O_{P_N}(1)$; and the surjection~$\nu^\star: O^{N+1}_A\to \mathcal{N}$ deduced from~$O^{N+1}_{P_N}\to O_{P_N}(1)$. We can recover~$\nu$ from the surjection~$\nu^\star: O^{N+1}_A\to \mathcal{N}$.

Let~$h_{P_N}$ be the absolute logarithmic Weil height. For~$[x]\in P_N(\ol{\Q})$ with~$x\in\ol{\Q}^{N+1}$, we have a decomposition~$h([x])=h_\infty(x)+\sum_{p} h_p(x)$ into local heights, and~$h_v=\int_{w:\ol{\Q}\to \C_v} \log\norm{w(x)}_{\C_n^{N+1}} d\mu(w)$, where~$d\mu$ is a~$Gal(\ol{\Q}/\Q)$-invariant probability measure. There are two prominent conventions for~$h_{P_N}$: using~$L^\infty$-norms or using~$L^2$-norms at archimedean places.

We have an associated Weil height function:
\[
h_{\nu}(x)=h_{P_N}(\nu(x)):
A(\ol{\Q})\to \Z_{\geq1}.
\]

Recall that the Segre embedding
\[
([x],[y])\mapsto [x]\tens [y]:=[x\tens y]:P(\ol{\Q}^{({N+1})\cdot({L+1})})\simeq P_{(N+1)(L+1)-1}\]
has the property \[
h(x\tens y)=h(x)+h(y).
\]
(\cite[1.5.14]{BG} for~$L^\infty$ convention~\cite[1.5.7]{BG}, or else using~$\norm{x\tens y}_{\ell^2}=\norm{x}_{\ell^2}\cdot \norm{y}_{\ell^2}$).
It follows:
\begin{equation}
    \label{eq:Segre hnu}
h_{\nu\tens \lambda}= h_\nu+h_\lambda.
\end{equation}

Recall that Veronese embedding~$[\ul{x}]\mapsto \Sym^d[x]:=[(\prod X_i^{m_i})_{m_0+\ldots+m_N=d}]$ has property
\[
h(\Sym^d([x]))=d\cdot h([x])
\]
if we use the identification~$\ol{\Q}^{N+d\choose d}\to \Sym^d(\ol{\Q}^{N+1})$ given by monomial basis~$\prod X_i^{m_i}$ for~$L^\infty$ convention, and given by with weighted monomial basis~$\prod X_i^{m_i}/\sqrt{{d \choose m_0,\ldots,m_N}}$ for~$L^2$-convention, corresponding to using Bombieri-Weyl norm. It follows
\begin{equation}
\label{eq:Veronese hnu}
h_{\Sym^d\nu}=d\cdot h_\nu.    
\end{equation}

When~$\mathcal{N}$ is symmetric, the Néron-Tate height is given by
\[
\wh{h}_{\mathcal{N}}(x):=\lim_{b\in\Z_{\geq1}} \frac{h_\nu([b](x))}{b^2}. 
\]
This function~$\wh{h}_{\mathcal{N}}:A(\ol{\Q})\to\R_{\geq0}$ depends only on the Chern class~$c_1(\mathcal{N})\in NS(A)$. For another symmetric and globally generated~$\mathcal{N}'$, we have have
\begin{equation}
\label{eq:Segre hNT}
\wh{h}_{\mathcal{N}\tens \mathcal{N}'}
=
\wh{h}_{\mathcal{N}}+\wh{h}_{\mathcal{N}'}.    
\end{equation}
We can extend the definition to any symmetric~$\mathcal{N}$ by knowing it on very ample symmetric~$\mathcal{N}$. For reference, one has
\begin{equation}
    \label{eq:Veronese hNT}
\wh{h}_{\mathcal{N}^{\tens d}}=d\cdot \wh{h}_{\mathcal{N}}
\end{equation}
which is the counterpart of \eqref{eq:Veronese hnu}.

We are interested in controlling various coordinate systems~$\nu$. We use the corresponding Neron-Tate height as a reference, and introduce various quantities that measure the skewness of~$h_\nu$ compared to~$\wh{h}_\mathcal{N}$.

We define
\begin{align}
\label{eq:skew Cinfty}
C_\infty(h_\nu)&
:=\sup \left\{ \abs*{h_\nu(x)-\wh{h}_\mathcal{N}(x)}\,|\,x\in A(\ol{\Q})\right\}
\\
\label{eq:skew C0}
C_0(h_\nu)&
:=\sup \left\{ \abs*{h_\nu(x)-\wh{h}_\mathcal{N}(x)}\,|\,x\in A(\ol{\Q})_{tors}\right\}    
\\
\label{eq:skew Cb}
C_b(h_\nu)&
:=\sup \left\{ \abs*{\frac{h_\nu([b](x))}{b^2}-h_\nu(x)}\,|\,x\in A(\ol{\Q})\right\}
\\
\label{eq:skew Cb0}
C_{0,b}(h_\nu)&
:=\sup \left\{ \abs*{\frac{h_\nu([b](x))}{b^2}-h_\nu(x)}\,|\,x\in A(\ol{\Q})_{tors}\right\}   
\end{align}
Using~\eqref{eq:Segre hnu} with~\eqref{eq:Segre hNT} and~\eqref{eq:Veronese hnu} with~\eqref{eq:Veronese hNT} we deduce
\begin{equation}\label{eq:Segre Cx}
C_\infty(h_{\nu\tens\nu'})\leq
C_\infty(h_{\nu})+
C_\infty(h_{\nu'})\leq 2 C_\infty(h_{\nu\tens\nu'})
\qquad
C_b(h_{\Sym^d\nu})=d\cdot 
C_b(h_{\nu}).
\end{equation}
and similar formulas for~$C_0$ and~$C_{b,0}$.
\begin{lemma}\label{lem:7.1}
    We have
    \(
    C_\infty(h_\nu)\leq (1+1/b^2)\cdot C_b(h_\nu)
    \)
\end{lemma}
\begin{proof} By definition,
\(
\wh{h}_{\mathcal{N}}(x')=h_\nu(x)+\sum_{i\geq 0} \frac{1}{b^{2i}}\frac{h_\nu([b][b^i](x'))}{b^2}-h_\nu([b^i](x)). 
\)
Using~\eqref{eq:skew Cb} for~$x=[b^{2i}](x')$ we get    
\(
\abs{\wh{h}_{\mathcal{N}}(x)
-
h_\nu(x)}
\leq (\sum 1/b^{2i})\cdot C_b(h_\nu).\qedhere
\)
\end{proof}
The same proof give more precisely
\[
\wh{h}_{\mathcal{N}}(x)
-
h_\nu(x)
\leq 
(1+1/b^2)\cdot\sup \left\{ \frac{h_\nu([b](x))}{b^2}-h_\nu(x)\,|\,x\in A(\ol{\Q})\right\}.  
\]
The same proof, for~$x'\in A_{tors}$, gives also
\[
C_0(h_\nu)\leq (1+1/b^2)\cdot C_{0,b}(h_\nu).
\]

Assume that~$\nu$ induces a surjection~$\ol{\Q}^{N+1}\to \Gamma(\mathcal{N})$ and that~$\mathcal{N}$ is \emph{normally generated} by which we mean:
\begin{equation}
\text{for all~$d\in\Z_{\geq1}$ the map~$\Sym^d(\Gamma(\mathcal{N}))\to \Gamma(\mathcal{N}^{\tens d})$ is surjective.} 
\end{equation}
A fortiori~$\Sym^d(\ol{\Q}^{N+1})\to \Gamma(\mathcal{N}^{\tens d})$ is a surjection.
Let~$Z_0,\ldots,Z_N\in\ol{\Q}^{N+1}$ be the projective coordinates, and choose for each~$[b]^\ast Z_n\in\Gamma([b]^\ast\mathcal{N})=\Gamma(\mathcal{N}^{\tens b^2})$ a lift~$\psi_{[b],n}\in \Sym^{b^2}(\ol{\Q}^{N+1})$. Then~$\psi_{[b]}=(\psi_{[b],0},\ldots,\psi_{[b],N})$ induces a regular morphism, homogenous of degree~$b^2$,
\[
[\psi_{[b]}]:[x]\mapsto [\psi_{[b],0}(x):\ldots:\psi_{[b],N}(x)]:P_N \to P_N
\]
such that
\[
[\psi_{[b]}]\circ\nu(x)=\nu([b](x)).
\]
\begin{lemma}
    We have
    \begin{equation}\label{eq:lem 7.2}
    h_\nu([b](x))=h_{P_N}([\psi_{[b]}]\circ\nu(x))
    \leq h(\psi_b)+b^2 h_\nu(x)+\log({N+b^2 \choose N})    
    \end{equation}
    where projective height of vector of coefficients of~$\psi_{[b]}$. Without~$log$ term in~$L^2$ convention.
\end{lemma}
\begin{proof} The value~$\psi_{[b],n}(x)$ is the scalar product of the vector of coefficients, say~$v_n$ of~$\psi_{[b],n}$ with the vector~$\Sym^d(x)$. Using the matrix, say~$M$, with rows the~$v_n$, we obtain~$\psi_{[b]}(x)=M\times \Sym^d(x)$. This is then \cite[2.8.9]{BG}.
\end{proof}
For reference, we recall
\begin{multline}\label{eq:combi log ref}
\log\,{n+d\choose d}\,=
\log\,{n+d\choose n}\,\\=\log\dim\Sym^d(\ol{\Q}^{n+1})\leq
\log\dim (\ol{\Q}^{n+1})^{\tens d}\\=d\cdot \log(n+1).    
\end{multline}
\begin{corollary}
We have
\begin{equation}\label{eq:cor 7.3 eq1}
C_{b}(h_\nu)\leq \frac{h([\psi_b])}{b^2} + \log(1+N).
\end{equation}
\begin{equation}\label{eq:cor 7.3 eq2}
\abs*{\wh{h}_{\mathcal{N}}(x)
-
h_\nu(x)}
\leq C_\infty(h_\nu)\leq (1+1/b^2)\cdot (\frac{h([\psi_b])}{b^2}+\log(1+N)).
\end{equation}
\end{corollary}
\begin{proof} Divide~\eqref{eq:lem 7.2} by~$b^2$, substract~$h_\nu(x)$ one each side, and substitute the log term using~\eqref{eq:combi log ref}. We deduce~\eqref{eq:cor 7.3 eq1}. Using Lemma~\ref{lem:7.1} we deduce~\eqref{eq:cor 7.3 eq2}.
\end{proof}
The following invariance applies in particular to~$\phi=[b]:A\to A$.
\begin{lemma}\label{lem:functoriality invariance C skew}
For any morphism~$\phi:A'\to A$ of abelian variety, one has, with~$C$ standing for any of~$C_\infty$,~$C_0$,~$C_b$ or~$C_{b,0}$,
\[
C(h_{\nu\circ \phi})\leq C(h_{\nu})
\]
with equality whenever~$\phi$ is surjective.
\end{lemma}
\begin{proof}Immediate from the definitions. We recall that~$\wh{h}_{\phi^\ast\mathcal{N}}=\wh{h}_{\mathcal{N}}\circ \phi$ and~$[b]\circ \phi=\phi\circ [b]$.
\end{proof}

\begin{proposition}\label{prop:diff C height}
    Consider~$(\mu,\lambda,\nu):A\to P_M\times P_L\times P_N$, and such that associated line bundles~$\mathcal{M}$, $\mathcal{L}$, $\mathcal{N}$ are symmetric and have property
    \[
    \mathcal{N}\simeq \mathcal{L}\tens \mathcal{M}.
    \]
    Assume that~$\mathcal{N}$ is normally generated by~$\nu^\star$ and let~$\Psi=[\wt{\Psi}]:P_N\dashrightarrow P(\ol{\Q}^{L+1}\tens \ol{\Q}^{M+1})$, for a linear map~$\wt{\Psi}:\ol{\Q}^{N+1}\to \ol{\Q}^{L+1}\tens \ol{\Q}^{M+1}$, be such that~$\Psi\circ \nu=\lambda\tens \mu$. Let~$h(\Psi)$ be the height...

    Then
    \begin{equation}\label{eq:skew difference}
    \frac{C_\infty(h_\lambda)+C_\infty(h_\mu)}{2} \leq C_\infty(h_{\lambda\tens\mu})\leq h(\Psi)+C_\infty(h_\nu)+\log(1+N).
    \end{equation}
    In~$L^2$-convention we can discard the trailing~$\log$ term.
    
\end{proposition}
\begin{proof}
    We have
    \[
    h_\lambda(x)+h_\mu(x)=h_{\lambda\tens \mu}(x)=h(\Psi\circ \nu(x))\leq h(\Psi)+h(x)+\log(1+N)
    \]
    and
    \[
    \wh{h}_\lambda(x)+\wh{h}_\mu(x)=\wh{h}_\nu(x).
    \]
    Substracting the equality from the inequality
    \[
    h_\lambda(x)-\wh{h}_\lambda(x)+h_\mu(x)-\wh{h}_\mu(x)\leq h_\lambda(x)-\wh{h}_\lambda(x)+h([\Psi])+\log(1+N).
    \]
    Passing to supremum,
    \[
    \sup(h_\lambda(x)-\wh{h}_\lambda(x)+h_\mu(x)-\wh{h}_\mu(x))\leq C_\infty(h_\nu)+h([\Psi])+\log(1+N).
    \]
    which is~\eqref{eq:skew difference}. Combining with~\eqref{eq:Segre Cx} concludes the proof.
\end{proof}

\subsection{Application}\label{sec:subsec on heights application}
We will eventually be interested in a commutative diagram as below, where in the top row are morphisms of abelian varieties. We use the notation~$P_l\tens P_k$ to denote the target of the Segre embedding~$P_k\times P_l\to P_k\tens P_l:=P(\ol{\Q}^{k+1}\tens \ol{\Q}^{l+1})$.
\[
\begin{tikzcd}
\prod B_i 
    \arrow[r,"{[\ul{b}]}"]
    \arrow[d, "\prod \nu_i"]
 &
\prod B_i 
    \arrow[rr,"\Phi=\prod \phi_i"]
    \arrow[dr,"\prod f_i"]
    \arrow[d, "\prod \nu_i"]
 & 
 & 
\prod A_i
    \arrow[rr, "V"]
    \arrow[dr,"g"]
    \arrow[d, "\prod \lambda_i"]
 &
 & 
A 
    \arrow[d, "\mu"] & 
\\
\prod P_{N_i}
    \arrow[r,"\prod \psi_{b_i}"]
    \arrow[rrrdd,bend right=19,swap,"K"]
 &
\prod P_{N_i}
    \arrow[dr,swap,"\prod F_i"]
 &
\prod P_{f_i}
    \arrow[d]
 &
\prod P_{L_i}
    \arrow[dl]
    \arrow[dr,"G"]
 & 
P_g
    \arrow[d]
 &
P_M 
    \arrow[dl]
\\
 &
 &
\bigotimes P_{L_i}\tens P_{f_i}
    \arrow[dr,"\Phi^\ast G"]
 &
 &
P_{g}\tens P_M
    \arrow[dl]
\\
 &
 &
 &
P_{f_i\tens g\tens M}
\end{tikzcd}
\]
In this diagram,~$G$ is multihomogeneous of degree~$(t_1,\ldots,t_m)$ and corresponds to a linear map (given by the matrix of coefficients of~$G$)
\[
\wt{G}:\bigotimes \Sym^{t_i} \ol{\Q}^{L_i+1}
\to
\ol{\Q}^{g+1}\tens\ol{\Q}^{M+1},
\]
and the~$F_i$ are homogeneous of degree~$d_i$ and correspond to linear maps
\[
\wt{F}:\Sym^{d_i}\ol{\Q}^{N_i+1}
\to
\ol{\Q}^{L+1}
\]
Correspondingly we have
\[
\bigotimes \Sym^{d_i}\ol{\Q}^{N_i+1}
\to
\bigotimes \ol{\Q}^{L+1}.
\]

\subsubsection{}
We are interested in bounding~$C(\xi\circ [b])$, where~$\xi=g\circ \left(\Phi \tens \bigotimes f_i\right)$, for the
map
\[
\xi\circ [\ul{b}]:\prod B_i \xrightarrow[]{[\ul{b}]} \prod B_i\to P_g\times \prod P_{f_i
}\to P_g\tens \bigotimes P_{f_i}.
\]
By Lemma~\ref{lem:functoriality invariance C skew} we have~$C(\xi\circ [b])=C(\xi)$. We may assume~$[\ul{b}]$ and~$\prod \psi_{b_i}$ are the identity map. By Proposition~\ref{prop:diff C height}, we have
\[
C(\xi)\leq C(\bigotimes \Sym^{d_i}\nu_i)+h([K])+C(\mu)\leq h([K])+C(\mu)+\sum d_i\cdot C(\nu_i).
\]
\subsubsection{} Let~$\mathcal{M}_A\to A$, $\mathcal{M}_{L_i}\to A_i$, $\mathcal{N}_{B_i}\to B_i$ be the line bundles associated with~$\mu$, $\lambda_i$ and~$\nu_i$ respectively. Let~$\mathcal{G}\to \prod A_i$ and~$\mathcal{F}_i\to B_i$ be the line bundles associated with~$g$ and~$f_i$.

From~$\wt{G}\circ \bigotimes \Sym^{t_i}\nu_i = g\tens (\mu\circ V)$ we get
\[
\mathcal{G}\tens(V^\ast \mathcal{M}_A)\simeq \mathcal{L}_{\ul{t}}:=\bigboxtimes \mathcal{L}^{\tens t_i}_{A_i}.
\]
From~$\wt{F_i}\circ \Sym^{d_i}\nu_i = f_i\tens (\lambda_i\circ \phi_i)$ we get
\[
\mathcal{F}_i\tens(\phi_i^\ast \mathcal{L}_{A_i})\simeq \mathcal{N}_{\ul{d}}:=\bigboxtimes \mathcal{N}^{\tens d_i}_{B_i}.
\]
We deduce, with
\[
\mathcal{M}:=\Phi^\ast V^\ast \mathcal{M}_A\qquad
\mathcal{P}:=\mathcal{N}_{(t_i\cdot d_i)_i},
\]
\begin{multline}
\left(\Phi^\ast \mathcal{G}\right)\tens \bigboxtimes \mathcal{F}_i^{\tens t_i}\simeq
\left(\mathcal{M}^\vee\tens \mathcal{L}_{\ul{t}}\right)
\tens 
\left(
\mathcal{L}_{\ul{t}}^\vee\tens
\mathcal{P}\right)
\simeq
\mathcal{M}^\vee
\tens \mathcal{P}.
\end{multline}
Similarly, with~$a_i=t_i\cdot d_i\cdot b_i^2$,
\[
[\ul{b}]^\ast(\left(\Phi^\ast \mathcal{G}\right)\tens \bigboxtimes \mathcal{F}_i^{\tens t_i})
\simeq [b]^\ast \mathcal{M}^\vee\tens \mathcal{N}_{\ul{a}}.
\]

\subsubsection{} We recall that~$\wh{h}_{\mathcal{N}_{\ul{a}}}=\sum a_i\cdot \wh{h}_{\mathcal{N}_{B_i}}$. By the definition of~$C()$,
\[
\abs*{h_{\xi\circ [\ul{b}]}
+
\wh{h}_{[b]^\ast\mathcal{M}}-\sum d_i\cdot t_i \cdot b_i^2\cdot \wh{h}_{\mathcal{N}_{B_i}}}
\leq C()\leq h([K])+C(\mu)+\sum d_i\cdot C(\nu_i).
\]
We recall
\[
C_\infty(h_{[b]^\ast\bigotimes\Sym^{d_i\cdot t_i}\nu_i})=
C_\infty(h_{\bigotimes\Sym^{d_i\cdot t_i}\nu_i})
\leq \sum d_i\cdot C_\infty(h_{\nu_i}).
\]
We deduce the following, which is helpful when working with the definition of~$h_\mathcal{M}$ from \cite[App. A]{Dill:20}.
\[
\abs*{\wh{h}_{[b]^\ast\mathcal{M}} - (h_{\bigotimes\Sym^{a_i}\nu_i} - h_{\xi\circ[b]})}\leq 
h([K])+C_\infty(h_\mu)+\sum 2d_i\cdot C_\infty(h_{\nu_i}).
\]

\subsection{Skewness and parameter height in families} We consider an abelian scheme~$\mathcal{A}\to S$ over a quasiprojective base. We consider an immersion
\[
\phi:\mathcal{A} \to P_N.
\]
We embed~$\mathcal{A}$ as the graph of~$[-1]:\mathcal{A}$ 
\[
x\mapsto (\phi(x),\phi(-x)):\mathcal{A}\to P_N\times P_N.
\]
Then~$[-1]$ extends to the involution~$\iota:(x,y)\mapsto (y,x):P_N\to P_N$ and correspondingly~$x\tens y\mapsto \to y\tens x$ extends to a linear involution~$P(\ol{\Q}^{N+1}\tens \ol{\Q}^{N+1})\simeq P_M$, using Segre embedding. Let~$X\subseteq P_{M}$ be the corresponding compactification of~$\mathcal{A}$. Then the line bundle~$O_{P_M}(1)\tens \iota^\ast O_{P_M}(1)$ induce a very ample line bundle~$\mathcal{L}$ on~$X$ which is symmetric on each fibre of~$\mathcal{A}\to S$. Possibly replacing~$\mathcal{L}$ by~$\mathcal{L}^{\tens 3}$, it is normally generated on the fibres.

Fibrewise, we have
\[
[b]^{\ast} \mathcal{L}\simeq \mathcal{L}^{\tens b^2}
\]
(global section?)

\subsection{Multihomogeneous multivariate polynomials}
We will use the following variant of, e.g.~\cite[Lemma 1.2]{Sombra}, for \emph{multi}-homogeneous polynomials.
\begin{lemma}\label{lem:composition multi}
    Let~$f_i:{\ol{\Q}}^{n_i}\to {\ol{\Q}}^{s_i}$ and~$g:\prod_{i=1}^m {\ol{\Q}}^{s_i}\to {\ol{\Q}}^T$ be polynomial maps, and assume
\[
f_i(\lambda\cdot \ul{x})=\lambda^{e_i}\cdot f_i(\ul{x})\qquad g((\lambda_i\cdot \ul{x}_i)_{1\leq i\leq m})=\left(\prod^{m}_{i=1} \lambda_i^{d_i} \right)\cdot g((\ul{x}_i)_{1\leq i\leq m}).
\]
Let~$h(f)$ denote the height of the vector of coefficients of~$f$ using~$\ell^\infty$ convention (resp.~$\ell^2$-convention). We have 
\begin{multline}
h(g\circ(f_1,\ldots,f_m))\leq h(g) + \sum d_i\cdot h(f_i)\\+\sum e_i\cdot d_i\cdot \log(n_i+1) +\sum e_i \cdot \log(s_i+1).  
\end{multline}
\end{lemma}
\begin{proof} The proof is standard. We recall that for polynomials~$P_1,\ldots,P_m\in \ol{\Q}[T_1,\ldots,T_n]$,
\begin{equation}\label{eq:height produit polynomials}
h(\prod P_i)\leq \sum h(P_i)+ \log C,
\end{equation}
where~$\eps=1/2$ in~$\ell^2$ convention and~$\eps=1$ in~$\ell^\infty$ convention, and 
where~$C$ is an upper bound of the number of non-zero terms in the expansion of~$\prod P_i$ occurring in a single monomial. That is
\[
C\geq \max_{\alpha}\#\{(\alpha_1,\ldots,\alpha_m)|\alpha=\sum \alpha_i, \prod c_{\alpha_i}(P_i)\neq 0\},
\]
where~$P_i=\sum_{\alpha\in\Z_{\geq0}^n}c_\alpha(P_i)\ul{X}^\alpha$.
\begin{proof}
    Let~$(M_{i,j})_{i\in (\Z_{\geq0}^n)^m,j\in\Z_{\geq0}^n}$ be the matrix such that, for each $(i,j)=((\alpha_1,\ldots,\alpha_m),\alpha)$, the entry~$M_{i,j}$ is~$1$ if~$\prod c_{\alpha_i}(P_i)\neq 0$ and~$\alpha=\sum\alpha_i$, and~$0$ otherwise. We consider an arbitrary embedding~$\ol{\Q}\to \C$.
    Each row has~$L^r$-norm at most~$C^{1/r}$. Each column has at most one non-zero term, and thus has norm at most~$1$. Using Young inequalities (\cite[Th. 0.3.1]{Sogge} for~$r=1$), we get operator norms bounds
    \[
    \rVert M \lVert_{\ell^p\to \ell^p} \leq C.
    \]
    Let~$\operatorname{vec}(P_i)$ be the vector of coefficients. We have~$\operatorname{vec}(\prod P_i)=M\times \bigotimes \operatorname{vec}(P_i)$. Since~$\norm{\bigotimes \operatorname{vec}(P_i)}_{\ell^p}=\prod \norm{\operatorname{vec}(P_i)}_{\ell^p}$, we have
    \[
    \norm{\operatorname{vec}(\prod P_i)}_{\ell^q}\leq \rVert M \lVert_{\ell^q\to \ell^p} \cdot \prod \norm{\operatorname{vec}(P_i)}_{\ell^q}.
    \]
    Applying~$\log^+{}$ and averaging over embedding~$\ol{\Q}\to\C$, we obtain, for~$p\in\{2;\infty\}$ and~$p=q$, in~$L^2$ or~$L^\infty$ convention,
    \[
    h_\infty(\prod P_i) \leq \sum h_\infty(P_i) +\log^+ (C).
    \]

    Since~$M$ has integer coefficients, its operator norm is at most 1 at every ultrametric place. Similarly, we get~$h_p(\prod P_i) \leq \sum h_p(P_i)$ at every prime~$p$. Summing up the local heights gives~\eqref{eq:height produit polynomials}.
\end{proof}
If the~$P_i$ are homogeneous of degree~$e_i$, we can use
\begin{equation}\label{eq:bound combinatorial length}
C\leq \prod {n+e_i \choose e_i}\text{ and } \log(C)\leq \sum e_i\cdot \log(n+1).
\end{equation}
Using~\eqref{eq:height produit polynomials} and~\eqref{eq:bound combinatorial length} for products~$P=\prod P_j^{\alpha_j}$ yields
\begin{align}
    h(P)&\leq \sum \alpha_j\cdot h(P_j) + \eps\cdot\sum \alpha_j\cdot e_j\cdot\log(n+1)
    \\
    &\leq\abs{\ul{\alpha}}\cdot  \max h(P_i) + \eps\cdot \abs{\ul{\alpha}}\cdot \max_j e_j \cdot \log(n+1).\label{eq:monomial height 1}
\end{align}
When~$P_1,\ldots,P_n$ have separate variables, we can use~$C=1$, yielding
\begin{equation}\label{eq:separate variables}
h(\prod P_i) \leq \sum h(P_i).
\end{equation}    
When~$g$ is a multihomogeneous monomial~$\ul{x_1}^{\ul{\alpha_1}}\cdot \ldots\cdot \ul{x_m}^{\ul{\alpha_m}}$ of multidegree~$(\abs{\ul{\alpha_1}},\ldots,\abs{\ul{\alpha_m}})$, using~\eqref{eq:separate variables} and then~\eqref{eq:monomial height 1}, we get
\begin{equation}
    \label{eq:monomial height 2}
h(f_1^{\ul{\alpha_1}}\cdot \ldots \cdot f_m^{\ul{\alpha_m}})\leq 
\sum h(f_i^{\ul{\alpha_i}})\leq \sum \abs{\ul{\alpha_i}}\cdot \max_j h(f_{i,j}) +\abs{\ul{\alpha_i}}\cdot e_i \cdot \log(n_i+1).
\end{equation}
For a general multihomogeneous~$g$, the number~$C'$ of monomials is bounded~by
\[
C'\leq \prod {s_i+d_i \choose s_i}\text{, yielding } \log(C')\leq \sum d_i\cdot \log(s_i+1).
\]
We obtain, at archimedan place using trianglualar...
\[
h(g\circ (f_1,\ldots,f_m))\leq h(g)
\sum d_i\cdot \max_j h(f_{i,j}) +\eps\cdot \sum d_i\cdot e_i \cdot \log(n_i+1) + \eps \cdot \sum d_i \log(s_i+1).
\]
\end{proof}

\subsubsection{}
We apply the Lemma iteratively to~$m=1$,~$g=f_i$ and~$n_i=s_i=T$.
\begin{lemma} Let~$F:\ol{\Q}^T\to \ol{\Q}^T$ be homogeneous of degree~$d\geq1$. We have
\begin{equation}
    \label{eq:iterate bound}
h(F^{\circ i})/d^i\leq h(F)/d+2\log(T+1).
\end{equation}
\end{lemma}
\begin{proof} We observe that~$\deg F^{\circ i}=d^i$. We study the sequence
\[
x_i=h(F^{\circ i})/d^i.
\]
Using Lemma~\ref{lem:composition multi} for~$F^{\circ i}\circ F^{\circ j}=F^{\circ i+j}$ gives
\[
h(F^{\circ i+j})\leq h(F^{\circ i})+d^i h(F^{\circ j}) + \eps\cdot d^i\cdot (d^j+1)\cdot\log(T+1),
\]
whence
\[
x_{i+j}\leq x_i/d^j+x_j+\eps\cdot (1+1/d^j)\cdot \log(T+1).
\]
Let~$c=(1+1/d)\cdot \log(1+T)$. We have~$c\geq 0$. Using~$x_{i+1}=x_i/d+x_1+c$, we prove by induction~$x_i\leq x_1+c$. This implies~\eqref{eq:iterate bound}.
\end{proof}

\subsubsection{} We obtain the following application (a variant of the duplication argument).

Let~$A\to P_N$ be a projectively normal embedding such that~$L_\beta$ is symmetric. For any~$b\in \Z$, there exists a polynomial representation~$G=(\Psi_0,\ldots,\Psi_N)\in \Sym^{b^2}\langle X_{0},\ldots,X_{N}\rangle$ such that, for~$[x_0:\ldots:x_n]\in A$,
\[
[b]([x_0:\ldots:x_n])=
[\Psi_0(x_0,\ldots,x_n),\ldots,\Psi_N(x_0,\ldots,x_n)].
\]
Then~$G^{\circ i}$ is a polynomial representation for~$[b^i]$. We obtain
\[
h(G^{\circ i}) \leq b^{2i} \cdot (h(G) + 2\log(n+1))
\]

\begin{proposition}\label{prop:smooth}
    Let~$\Z':=2^{\Z_{\geq0}}\cdot 3^{\Z_{\geq0}}\subseteq \Z_{\geq1}$ be the subset of~$2,3$-smooth numbers. Let~$G_2$ and~$G_3$ be polynomial representations of~$[2]$ and~$[3]$ of degree~$2^2$ and~$3^2$. Then, for every~$b=2^e\cdot 3^f\in\Z'$, 
\[
G_{b}:=G_2^{\circ e}\circ G_3^{\circ f}
\]
is a polynonial representation of~$[b]$ of degree~$b^2$ such that
\[
h(G_{b})\leq C\cdot b^2 
\]
with
\[
C:= h(G_2)/4+h(G_3)/9+ 6 \log(n+1).
\] 
\end{proposition}
\begin{proof} From Lemma~\ref{lem:composition multi}, with~$c= \log(n+1)$ we obtain
\[
h(G_{2^e})\leq (h(G_2)/4+2c)\cdot 2^{2e} 
\qquad
h(G_{3^f})\leq (h(G_3)/9+2c)\cdot 3^{2f}. 
\]    
From Lemma~\ref{lem:composition multi} we deduce
\begin{multline*}
    h(G_{2^e}\circ G_{3^f})\leq h(G_{2^e})+2^{2e}h(G_{3^f})+2^{2e}\cdot 3^{2f}\cdot c+ 3^{2f} \cdot c
\\ \leq 2^{2e}\cdot 3^{3f} \cdot \left((h(G_2)/4+2c)/3^{2f}+ h(G_3)/9+2c+ c (1+1/2^{2e})\right)\\ 
\leq 2^{2e}\cdot 3^{3f} \cdot (h(G_2)/4+h(G_3)/9+6c).\qedhere
\end{multline*}
\end{proof}

It would be convenient to have Proposition~\ref{prop:smooth} for~$\Z'=\Z_{\geq1}$. In~\cite[Proof of Lemma 4.7]{Dill:20}, via~ \cite[Prop. 5.2]{Rem:IVds}, a slightly more sophisticated statement that holds for~$b\in\Z_{\geq1}$ is used. Proposition~\ref{prop:smooth} will be enough for us thanks to the following approximation property.
\begin{lemma}\label{lemma:Tijdeman}
    Define~$\lfloor x\rfloor_{\Z'}:=\max\{k\in\Z'|k\leq x\}$ for~$x\in\R_{\geq1}$. Then
    \[
    x-\lfloor x\rfloor_{\Z'} = o(x)
    \]
    as~$x\to +\infty$.
\end{lemma}
See~\cite{Tijdeman} for an computable polylogarithmic bound~\(
\frac{x-\lfloor x\rfloor_{\Z'}}{x} \preccurlyeq \log(x).
\)

\subsection{} We combine Proposition~\ref{prop:smooth} and Proposition~\ref{prop:matrix lift} using Lemma~\ref{lem:composition multi}.

\begin{proposition}\label{prop:matrix lift scaled}
We consider the context of Proposition~\ref{prop:matrix lift}...
\end{proposition}
\subsection{Neron-Tate height and embedded height in families}
Let~$A\to S$ be an abelian scheme over a quasi-projective variety, let~$S\to P_M$ be an embedding, and let~$A\to P_N\times S$ be an embedding, all defined over~$\ol{\Q}$. The fibrewise mulitplication-by-two endomorphism $[2]:A\to A$ can be the We can write in coordinates
\[
[2]\left([p_0:\ldots:p_N],[s_0:\ldots:s_M]\right)=([\psi_0(p,s):\ldots:\psi_N(p,s),[s_0:\ldots:s_M]).
\]
We let~$[2]_s=[\psi_0(-,s):\ldots:\psi_N(-,s)]:A_s\to A_s$ be the fibre of~$[2]$, and~$\widehat{h}_s(P):=\lim_{i\to \infty} \frac{h_{P_N}([2]_s^iP)}{4^i}$.

By~$[2]^\ast\mathcal{L}\simeq \mathcal{L}^{\tens 4}$ for symmetric line bundles~$\mathcal{L}$, the~$\psi_i$ have degree~$\deg_{\omega_s}([2]^\ast \omega_s)=4$. Let~$d$ be the degree of the~$\psi_i$ in the variables~$s_i$, and let~$h(\Psi)$ be the height of the vector of coefficients of the~$\psi_i$. 
We have
\[
h(\Psi(p,s)) \leq h(\Psi)+ d\cdot h(s) + 4 h(p).
\]

\begin{lemma}\label{lem:hPNvshNT}
    We have
    \begin{equation}\label{eq:C[2]}
    C_{[2]}(h_s):=\sup_{P\in A_s(\ol{\Q})}\abs{\frac{h_{P_N}([2]_s(P))}{4}-h_{P_N}(P)} \leq C(s):= h(\Psi)+ d\cdot h_{P_M}(s). 
    \end{equation}
    and
    \begin{equation}\label{eq:hPN-hNT}
    \sup_{P\in A(\ol{\Q})} \abs{h_s(P)-\wh{h}_s(P)} \leq \frac{4}{3}\cdot C_{[2]}(h_s).    
    \end{equation}
\end{lemma}
\begin{proof}
    We deduce \eqref{eq:C[2]} from Proposition~\ref{prop:matrix lift}. 

We deduce~\eqref{eq:hPN-hNT} from~$\frac{h_{P_N}([2]_s(Q))}{4}-h_{P_N}(Q)\leq C_{[2]}(s)$ with~$Q=[2]_s^iP$ and the telescopic Abel summation:
\[\abs{h_s(p)-\wh{h}_s(p)} = \abs{\sum \frac{h_s([2]_s(2^{i+1} P)) - h_s([2]_s(2^i P))}{4^i}}\leq \sum \frac{1}{4^i}\cdot C(s).\qedhere\]
\end{proof}

\subsection{Faltings height and Discriminant height in Hybrid orbits}

Let~$A$ be an abelian variety over~$\ol{\Q}$, and let~$\Sigma\subseteq \mathbb{A}_g(\ol{\Q})$ be the hybrid orbit of~$A$ in~$\mathbb{A}_g$. If~$s\in\mathbb{A}_g$ corresponds is associated with an abelian variety~$B$, then~$s\in\Sigma$ if and only if~$B$ is isogeneous to a product of a~$CM$ abelian variety with a quotient of~$A^g$.

There is a Discriminant-Height function~$\Sigma\to \Z_{\geq1}$ defined in~\cite{RY:LMS}. Let~$h_F:\mathbb{A}_g\to \R_{0}$ be stable Faltings height function, and let~$h$ be the Weil height function associated with a quasi-projective embedding~$\mathbb{A}_g\to P_N$. 

We wish to have a polynomial control~$h(s)\preccurlyeq \Delta(s)$ on~$\Sigma$. We actually have a polylogarithmic control.
\begin{proposition}
    As~$s$ ranges through~$\Sigma$,
    \begin{equation}
        \label{eq:h prec delta}
        h(s)\preccurlyeq \log(\Delta(s)).
    \end{equation}
\end{proposition}
\begin{proof}
    ... For theta height Pazuki, 
    \[
    \abs{h(s)-h_F(B)}=o(\min\{h(s);h(b)\}.
    \]
    We recall that~$\Delta:\Sigma\to \Z_{\geq1}$ is a proper function (cf.). It is thus enough to prove~\eqref{eq:h prec delta} using stable Faltings height~$h_F(B)$ instead of~$h(s)$.

    By Lemma~\ref{lem:disc isotypique}, we can find an isogeny of controlled degree
    \[
    B\to A_i\times C_i
    \]
    with~$A_i$ isogeneous to a representant~$A_0$ of one of the finitely many isogeny classes of quotients of~$A^g$, and~$C_i$ a CM abelian variety.

    \[
    \Delta(B)\preccurlyeq \Delta(C_i)\cdot \Delta(A_i)
    \]
    We note that~$\Delta(C_i)$ is polynomially equivalence to the Discriminant of~$C_i$ as... cite{}.

    By averaged Colmez conjecture, we have
    \[
    h_F(C_i)\preccurlyeq\log\Delta(C_i).
    \]

    By Faltings inequality,
    \[
    h_F(A_i)\leq h_F(A_0)+\log(dmin(A_0,A_i))
    \]
    where~$dmin(A_0,A_i)$ is the minimal degree of an isogeny between~$A_i$ and~$A_0$.
    We conclude with 
    \[
    dmin(A_0,A_i)\preccurlyeq \Delta(A_i).
    \]
\end{proof}

\section{Polynomial representations and difference bundles}\label{sec:poly}

\subsection{Comparing coordinates and difference line bundle}
Let~$X$ be a projective~$\ol{\Q}$-variety and consider~$(\lambda,\nu):X\to P_L\times P_N$. 
There are situations in which we want to compare these two coordinates systems on~$X$.

Associated with~$\lambda$ and~$\mu$ are the line bundles~$\mathcal{L}:=\lambda^\ast O_{P_L}(1)$ and~$\mathcal{N}:=\lambda^\ast O_{P_N}(1)$ on~$X$ and families of global sections~$\ol{\Q}^{L+1}\to \Gamma(\mathcal{L})$ and~$\ol{\Q}^{N+1}\to \Gamma(\mathcal{N})$. These are "generating families" in the following sense: the image is a basepoint-free set of global sections; equivalently, the morphisms~$\ol{\Q}^{L+1}\tens_{\ol{\Q}} O_X\to \mathcal{L}$ and~$\ol{\Q}^{N+1}\tens_{\ol{\Q}} O_X\to \mathcal{N}$ are surjective.

A linear map~$\phi:\ol{\Q}^{N+1}\to \ol{\Q}^{L+1}$ induces a morphism
\[
[\phi]:P_{N}\dashrightarrow P_L
\]defined away from the subvariety of~$Z(\phi)\subseteq P_N$ of equation~$\phi=0$.

We study the linear subspace
\[
W(\nu,\lambda)
=
\left\{\phi\in \Hom(\ol{\Q}^{N+1},\ol{\Q}^{L+1})
\middle|
\forall x\in X\smallsetminus \nu^{-1}(Z(\phi)), [\phi](\nu(x))=\lambda(x)
\right\}.
\]

Consider~$\Hom(\mathcal{L},\mathcal{N})=\Gamma(\mathcal{L}^{\vee}\tens \mathcal{N})$. Let~$W\leq \Hom(\ol{\Q}^{L+1},\ol{\Q}^{N+1})$ be the linear subspace making~\eqref{eq:cartesian} a cartesian diagram.
\begin{equation}\label{eq:cartesian} 
    \begin{tikzcd} \Hom(\mathcal{L},\mathcal{N})\ar[r,hook] &  \Gamma(\mathcal{N})^{L+1}\\
        W \ar[r,hook]\ar[u]& \Hom(\ol{\Q}^{L+1},\ol{\Q}^{N+1})\ar[u,]
    \end{tikzcd}
\end{equation}

\begin{lemma}
We have~$W=\{{}^t\phi|\phi\in W(\lambda,\nu)\}$. The space~$W$ has defining equations
\begin{equation}\label{eq:defining equation W}
(W\times l) \wedge n = 0\text{ in } \ol{\Q}^{N+1}
\end{equation}
as~$x$ ranges through~$X$, and~$l$ through the line~$\lambda(x)\leq \ol{\Q}^{L+1}$ and~$n$ through the line~$\nu(x)\leq \bigwedge^2 \ol{\Q}^{N+1}$.
\end{lemma}
We consider a Zariski dense sequence~$x_i$ in~$X$ and define
\[
C(\lambda,\nu)=\liminf \left(h_{P_L}(\lambda(x))+h_{P_N}(\nu(x))\right)
\]
(or take the essential minimum of~$(\lambda,\nu)(X)\subseteq P_L\times P_N\subseteq P_{(N+1)(L+1)}$.)

\begin{theorem}\label{thm:diff bundle generation}
Let~$h:\Hom(\ol{\Q}^{L+1},\ol{\Q}^{N+1})$ be the~$L^2$-height of the vector of entries.

    There exists a basis~$w_1,\ldots,w_m\in W$ such that
    \begin{equation}\label{eq:basis of thm diff}
    h(w_1)+\ldots+h(w_m)\leq m\cdot n\cdot C    
    \end{equation}
    with~$m=\dim(W)$ and~$n=(L+1)(N+1)$ and~$C=\max\{C(\lambda)+C(\nu);1/4\}$.

    Assume that~$W\tens O_X\to \mathcal{L}^\vee \tens \mathcal{M}$ is surjective. Then there exists a linear map~$\ol{\Q}^{g+1}\to W$ such that
    \begin{itemize}
        \item the induced morphism~$\ol{\Q}^{g+1}\tens O_X\to \mathcal{L}^\vee \tens \mathcal{M}$ is surjective;
        \item for~$v_1,\ldots,v_{g+1}\in \Hom(\ol{\Q}^{L+1},\ol{\Q}^{N+1})$ the image of the standard basis of~$\ol{\Q}^{g+1}$, we have
        \[
        \forall 1\leq i\leq g+1, h(v_i)\leq m\cdot n \cdot C +\log(m).
        \]
    \end{itemize}
\end{theorem}
\begin{proof} The equation~\eqref{eq:defining equation W} for~$x=x_i$ has height at most~$h(n)+h(l)$. Therefore, for all~$\eps>0$, the space~$W$ is defined by equations of height at most~$\liminf h(x_i) +\eps$. We apply the absolute Siegel Lemma~\ref{thm:absolute Siegel lemma} and obtain a basis as in~\eqref{eq:basis of thm diff}. 

We prove the second and last claim of Theorem~\ref{thm:diff bundle generation}. For any roots of unity~$\zeta_1,\ldots,\zeta_m$, we have
\[
h(\zeta_1 w_1+\ldots+\zeta_m w_m)\leq \max_{1\leq i\leq m} h(w_i) +\log(m).
\]
where the log term accounts for triangular inequalities at the Archimedean places. Since~$\ol{\Q}_{tors}^m$ is Zariski dense in~$\ol{\Q}^m$, the~$w(\zeta_1,\ldots,\zeta_m):=\zeta_1 w_1+\ldots+\zeta_m w_m$ ranges a Zariski dense subset~$\Sigma\subseteq W$. It follows that any non empty Zariski open subset~$U\subseteq V:=W^{g+1}$ contains element~$v_1,\ldots,v_{g+1}\in \Sigma^{g+1}$.

We claim that for~$k\geq g+1$, there exists a Zariski dense open subset~$U\subseteq W^k$, such that for any~$(u_1,\ldots,u_k)\in W^k$, the morphism~$O_X\tens \bigoplus \ol{\Q}\cdot w_i\to \mathcal{L}^{\vee}\tens \mathcal{N}$ is surjective.
\begin{proof}
The locus of~$(u_1,\ldots,u_k)\in W$ such that~$\not\exists x\in X, u_1(x)=\ldots= u_k(x)=0$ is constructible. It is enough to show it is not empty. By assumption,~$O_X\tens W\to \mathcal{L}^\vee\tens\mathcal{N}$ as full rank everywhere. Equivalently, the sections given by~$w_1,\ldots,w_m$ have empty basepoint locus: they induce a morphism~$X\to P_{m-1}$. Let~$Y$ be the image of~$X$. For any hyperplane~$H$ of~$P_{m+1}$ that do not contain a component of~$Y$, the section~$Y\cap H$ has dimension at most~$\dim(Y)-1$. Since~$g\geq \dim(X)\geq \dim(Y)$, we prove by induction that for a generic~$(u_1,\ldots,u_{g+1})\in W^{g+1}$, the locus~$u_1=\ldots=u_{g+1}=0$ has empty image in~$Y$, and is thus empty. This proves the claim.
\end{proof}
We can therefore find~$(v_1,\ldots,v_{g+1})\in U\cap \Sigma^{g+1}$, and deduce the second claim. This concludes the proof of Theorem~\ref{thm:diff bundle generation}.
\end{proof}
\subsection{Remarks}
\subsubsection{}If~$\ol{\Q}^{N+1}\to\Gamma(\mathcal{N})$ is surjective, then~$W\to \Hom(\mathcal{L},\mathcal{N})$ is surjective. If furthermore~$\mathcal{L}^\vee \tens \mathcal{N}$ is globally generated, then~$W\tens O_X\to \mathcal{L}^\vee\tens \mathcal{N}$ is surjective.
\subsubsection{}
If~$\mathcal{N}=\mathcal{N}_0^{\tens d}$, for~$\mathcal{N}_0$ projectively normal, and~$N_0:=\dim \Gamma(\mathcal{N}_0)-1$ and we take~$\ol{\Q}^{N+1}=\Q^{{N_0+d\choose d}}\simeq \Sym^d(\Gamma(\mathcal{N}_0))$, then~$[\phi]$ induces a polynomial morphism, homogenous of degree~$d$, 
\[
[\phi]\circ V_d: P_{N_0} \dashrightarrow P_{L},
\]
where~$V_d:P_{N_0}\to P_{N}$ is Veronese embedding of degree~$d$.

\section{Polynomial representations}
\label{sec:coordinates}

We conceptualise and generalise \cite[Lemma 4.6--8]{Dill:20}.
    
\subsection{Small generators for difference of generated line bundles}
    
\subsubsection{}Let~$A$ be an abelian variety over~$\ol{\Q}$ and~$\beta:A\to P_M$ be a morphism. We define
\[
L_\beta:=\beta^\ast (O_{P_N}(1))\quad C(\beta):= \sup_{x\in A_{tors}} h_{P_N}\circ \beta (x).
\]
The surjection of vector bundles~$\pi_\beta:O^{M+1}_{P_M}\to O_{P_M}$ induces a surjection~$O^{M+1}_{A}\to L_{\beta}$. For another line bundle~$L_{\beta'}$ and surjection~$O_A^{N+1}$, we have natural linear maps
\[
\Hom(L_{\beta},L_{\beta'})\hookrightarrow 
\Hom(O^{M+1}_{A},L_{\beta'})\simeq \Gamma(L)^{M+1}\gets \Hom(O^{M+1}_A,O^{N+1}_A).
\]
The right-most is surjective if and only if~$\Gamma(O_A)^{M+1}\to \Gamma(L_{\beta})$ is surjective.

\begin{proposition}\label{prop:matrix lift}
    Let~$\beta:A\to P_N$ and~$\beta':A\to P_{M}$ be morphisms. Let~$W\leq \Hom(\ol{\Q}^{M+1},\ol{\Q}^{N+1})$ be the subspace fitting in a Cartesian diagram
    \begin{equation*} 
    \begin{tikzcd} \Hom(L_{\beta'},L_\beta)=\Gamma(A;L_{\beta'}^\vee\tens L_\beta) \ar[r,] &  \Gamma(L_{\beta})^{M+1}\\
        W \ar[r]\ar[u]& \Hom(\ol{\Q}^{M+1},\ol{\Q}^{N+1})\ar[u,]
    \end{tikzcd}
\end{equation*}
    Then, with~$n=N\cdot M$ and~$m=\dim(W)$, and~$h(w)$ the~$L^2$-height of the vector of entries of~$w$, and~$C:=\max\{C(\beta)+C(\beta');1/4\}$
    \begin{enumerate}
        \item If~$W\neq \{0\}$, there exists a non-zero element~$w\in W$ with
        \[
        h(w)\leq n \cdot C
        \]
        \item there exists a basis~$w_1\leq ...\leq w_m$ of~$W$ of average height 
        \[
        (h(w_1)+\ldots+h(w_m))/m\leq n \cdot C,
        \]
        \item Assume~$W\tens O_A\to L':=L_{\beta}^\vee\tens L_{\beta'}$ is an epimorphism. There exists a map~$\Z^k$ to~$W$ inducing an epimorphism~$O_A^k\to L'$ such that~$k\leq \dim(A)+1$ and the image~$v_1,\ldots,v_k\in W$ of the standard basis satisfies
        \[
        \forall 1\leq i\leq k, h(v_i)\leq m \cdot n\cdot C + \frac{\log(m)}{2}.
        \]
    \end{enumerate}
\end{proposition}
\begin{proof}
    The first conclusion follows from the second conclusion.

    For linear map~$M\in \Hom(\ol{\Q}^{M+1},\ol{\Q}^{N+1})$, we have~$\phi\in W$ if and only if for every~$a\in A(\ol{\Q})$, we have
    \[
    \phi(\beta'{a})\subseteq \beta(a)
    \]
    with~$\beta(a)\leq \ol{\Q}^{M+1}$ and~$\beta'(a)\leq \ol{\Q}^{N+1}$ viewed as a vector lines.
    Since~$A_{tors}\subseteq A(\ol{\Q})$ is Zariski-dense, a system of equations for~$\phi\in W$ is given by
    \[
     \left(\phi\times (b_0,\ldots b_M) \right)\wedge (b'_0,\ldots,b'_N) = 0\text{ in }\ol{\Q}^{N+1}
    \]
    as~$a$ ranges through~$A_{tors}$ and~$(b_0,\ldots b_N)$ through~$\beta(a)$ rand~$(b'_0,\ldots b'_N)$ through~$\beta'(a)$.
    
    In particular, the subspace~$W$ is defined by equations of height at most~$C(\beta)+C(\beta')$.

    By Roy-Thunder absolute Siegel Lemma~\ref{thm:absolute Siegel lemma}, with~$n= (N+1)(M+1)$ and~$C=C(\beta)+C(\beta')$, we obtain~$w_1,\ldots,w_m$ such as in Proposition~\ref{prop:matrix lift}.

    We claim that for Zariski generic ~$(v_1,\ldots,v_k)\in V:=W^k$, the map~$O_A\tens (\bigoplus Z \cdot v_i) \to L'$ is surjective, if~$k\geq \dim(A)+1$.
\begin{proof}    
    By assumption~$O_A\tens W\to L'$ has rank one everywhere, or equivalently, nowhere on~$A$ do the global sections of~$L'$ induced by~$w_1,\ldots,w_m$ vanish simultaneously. We have a well-defined associated map~$A\to P(W^\vee)$, and we let~$m'$ be the dimension of the image of~$A$. Cutting that image by~$m'+1$ generic sections yields an empty variety. The claim follows.
\end{proof}
    The locus of~$(v_1,\ldots,v_k)\in V$ such that~$(v_1,\ldots,v_k)$ is base-free set of sections in~$\Hom(L_{\beta'},L_{\beta})$ contains thus a Zariski-dense open subset of~$V$, when~$k\geq \dim(A)+1$. Since~$(\ol{\Q}^\times_{tors})^m\subseteq {\ol{\Q}}^m$ is Zariski dense, we can find~$(v_1,\ldots,v_k)\in V$, where each~$v_i$ is a linear combination of the~$w_1,\ldots,w_m$ with roots of unity as coefficients. Since roots of unity have height~$0$, we deduce
    \[
    h(v_i)\leq \sum/\max\{h(w_1);\ldots;h(w_m)\}+\log(m)/2.
    \]
    This concludes the proof.
\end{proof}

\begin{proposition}
    Let~$\phi:A\to A$ be an endomorphism such that~$\phi^\ast L=L^{\tens d}$ for $L$...

    There exists a polynomial representation~$\psi$ of~$\phi$ of degree~$d$ and of vector of coefficients height
    \[
    h(\psi)\leq {N+1+d\choose N+1}\cdot \max\{2C(\beta);1/4\} +...
    \]
\end{proposition}
\begin{proof}
    We seek a linear map~$M:\Sym^d(\ol{\Q}^{N+1})\to \ol{\Q}^{N+1}$ such that~$M\cdot \beta(a)\subseteq \beta(\phi(a))$ for every~$a\in A_{tors}$. By projective normality we know that such a~$M$ exists. We apply (1) of Proposition~\ref{prop:matrix lift}. The coordinates of~$M$ with respect to the monomial basis are the coefficients of~$\psi$.
\end{proof}
This control is polynomial, since~${N+1+d\choose N+1}\leq (d+1)^{N+1}$, in the degree~$d$.

\subsubsection{Absolute Siegel Lemma} 
\begin{theorem}[Roy-Thunder absolute Siegel Lemma \cite{RoyThunder}]\label{thm:absolute Siegel lemma}
Let~$W\leq \ol{\Q}^n$ be a linear subspace cut out by~$R\in\Z\cup\{\infty\}$ linear equations
\[
\sum_{i=1,\ldots,n} c_{i,r}\cdot x_i=0
\]
with~$h((c_{i,r})_i)\leq C$ for every~$1\leq r\leq R$ (using~$L^2$ metric at archimedean places).

If~$m:=\dim(W)\neq 0$, then there exists an element~$0\neq x\in W$ of height
\begin{equation}\label{eq:Siegel min}
h(x)\leq n\cdot\max\{C;1/4\}.\qedhere
\end{equation}and there exists a basis~$w_1,\ldots,w_m$ of~$W$ of average heights 
\begin{equation}\label{eq:Siegel average}
\frac{h(x_1)+\ldots+h(x_m)}{m}\leq \frac{m}{4}+ \frac{n-m}{m}\cdot C \leq n\cdot\max\{C;1/4\} 
\end{equation}
and maximal height
\begin{equation}\label{eq:Siegel max}
\max\{h(x_1);\ldots;h(x_m)\}\leq m\cdot n\cdot \max\{C;1/4\}.
\end{equation}
\end{theorem}
\begin{proof} Since~$h(~)\geq 0$, both~\eqref{eq:Siegel min} and~\eqref{eq:Siegel max} follow from~\eqref{eq:Siegel average}.

We define~$h=\log H_A$ with~$H_A$ as in~\cite[Theorem 2.2]{RoyThunder} for~$A=Id_n$. We apply \cite[Theorem 2.2]{RoyThunder} and get~$(h(x_1)+\ldots+h(x_m))/m\leq (m-1)/4+\eps+ h(W)/m$ where~$m=\dim(W)$ and we use~\cite{RoyThunder2} instead of~$\log(2)/2$. 
Let~$E$ be the~$R\times n$ matrix of the equations, which has rank~$n-m$, and let~$A$ be a~$(n-m)\times m$ submatrix of same rank and same kernel~$W$. Applying~\cite[\S 2.8.4 and Cor. 2.8.12 and Rem. 2.8.9]{BG} to a~$A$, we have~$h(W)\leq h_{Ar}(A)$ and~$h_{Ar}(A)\leq (n-m)\cdot C$. We choose~$\eps=1/4$ and deduce~\eqref{eq:Siegel average}.
\end{proof}

\section{Arithmetic assumptions}
\label{sec:arithmetic assumptions}
We describe a setting in which we can apply \cite[App. A]{Dill:20}.

\subsection{}\label{sec:situation}
We consider~$m\in\Z_{\geq0}$, and embedded Abelian varieties~$B_i\subseteq P_{N_i}$, $A_i\subseteq P_{M_i}$, for~$1\leq i\leq m$ and $A\subseteq P_R$, and morphisms of abelian varieties as in
\[
\begin{tikzcd}
\prod B_i \arrow[r,"{[\ul{b}]}"]
\arrow[d, "\prod \nu_i"] &
\prod B_i \arrow[r,"\Phi=\prod \phi_i"]
\arrow[d, "\prod \nu_i"] & 
\prod A_i \arrow[r, "V"] \arrow[d, "\prod \lambda_i"] & 
A \arrow[d, "\mu"] & 
\\
\prod P_{N_i}& 
\prod P_{N_i}& 
\prod P_{L_i}& 
P_M & 
\end{tikzcd}
\]
with~$[\ul{b}]:(P_1,\ldots,P_m)\mapsto([b_1]P_1,\ldots,[b_m]P_m)$.

We assume that the line bundles~$\mathcal{M}_A:=\mu^\ast O_{P_M}(1)$, $\mathcal{L}_{A_i}=\lambda_i^\ast O_{P_{L_i}}(1)$ and $\mathcal{N}_{B_i}=\nu_i^\ast O_{P_{N_i}}(1)$ are symmetric line bundles.

\subsection{}
We consider~$t_1,\ldots,t_m$ and~$d_1,\ldots,d_m$ such that the line bundles
\begin{equation}\label{eq:assumption globally generated}
    \text{ $V^\ast \mathcal{M_A}^\vee\tens \bigboxtimes\mathcal{L}^{\tens t_i}_{B_i}$
    and
    $\phi_i^\ast \mathcal{L}^\vee_{A_i}\tens \mathcal{N}_{B_i}^{\tens d_i}$ are globally generated.}
\end{equation}
\begin{lemma}\label{lem:di-1 bound}
    Assumption~\eqref{eq:assumption globally generated} holds true provided we have
    \begin{equation}\label{eq:criteria globally generated}
\hspace{-.2em}\text{$V^\ast c_1(\mathcal{M}_A)<\bigboxplus (t_i-1)\cdot c_1(\mathcal{L}_{A_i})$ and~$\phi_i^\ast c_1(\mathcal{L}_{A_i})<(d_i-1)\cdot c_1(\mathcal{N}_{B_i})$}.
    \end{equation}
\end{lemma}
\begin{proof}
Let~$L_1:=V^\ast \mathcal{M_A}^\vee\tens \bigboxtimes\mathcal{L}^{\tens t_i-1}_{B_i}$ (resp.~$L_1=\phi_i^\ast \mathcal{L}^\vee_{A_i}\tens \mathcal{N}_{B_i}^{\tens d_i-1}$) and~$L_2:=\bigboxtimes\mathcal{L}_{B_i}$ (resp.~$L_2:=\mathcal{N}_{B_i}$). We know that~$L_2$ is ample. By~\eqref{eq:criteria globally generated},~$L_1$ is ample. By~\cite{BS:tens},~$L_1\tens L_2$ is globally generated.
\end{proof}
\subsection{}
We assume that
\begin{equation}\label{eq:assumption normally generated}
    \text{ the embeddings~$\nu_i:B_i\to P_{N_i}$ are normally generated. }
\end{equation} The restriction maps~$\Gamma(P_{N_i};O_{P_{N_i}}(1))\simeq \ol{\Q}^{N_i+1}\to \Gamma(B_i;O_{P_{N_i}}(1)|_{B_i}$ induce
\begin{equation}\label{eq:Sym monomial bases}
\bigotimes \Sym^{d_i}(\ol{\Q}^{N_i+1}) \to \Gamma\left(\prod B_i;\bigboxtimes \mathcal{N}_{B_i}^{\tens d_i}\right), 
\end{equation}
and the normality assumption is that these~\eqref{eq:Sym monomial bases} are surjective. The standard bases of~$\ol{\Q}^{N_i+1}$ induces bases of the left-hand-side of~\eqref{eq:Sym monomial bases} -- the multihomogeneous monomials of multidegree~$t\cdot \ul{a}$ -- and their restriction to~$\prod B_i$ is a system of generators of the space of global sections on the right hand-side of~\eqref{eq:Sym monomial bases}. This is a "system of homogeneous coordinates for~$\mathcal{N}_{\ul{a}}$" in the sense of~\cite[p.1542]{Dill:20}.
\subsection{} Since the~$\mathcal{N}_{B_i}$ are symmetric and normally generated, there exist a polynomial representation~$E_i:\ol{\Q}^{N_i+1}\to \ol{\Q}^{N_i+1}$ of degree~$b_i^2$. We choose~$E_i(b_i)$ and~$C_{B_i}(b_i)$ such that
\[
h(E_i)\leq C_{B_i}(b_i)\cdot b_i^2.
\]
\subsection{}
\begin{proposition}\label{prop:arithmetic deltai}
    Let~$a_i=t_i\cdot d_i\cdot b_i^2$, and~$P:=\mathcal{N}_{\ul{a}}$ and~$\mathcal{M}:=[\ul{b}]^\ast\Phi^\ast V^\ast (\mathcal{M}_A)$. For any~$0\leq m\leq M$, let~$\iota_m$ be the image of the~$Z_m\in \Gamma(O_{P_M}(1))\simeq \ol{\Q}^{M+1}$ by
    \begin{multline}
        \ol{\Q}^{M+1}\to \Gamma(\mathcal{M}_A)\to \Gamma(\mathcal{M})\simeq \Gamma((\mathcal{M}\tens \mathcal{P})^\vee\tens\mathcal{P})\\
        =\Hom((\mathcal{M}\tens \mathcal{P})^\vee,\mathcal{P})\to
        \Hom(\Gamma(\mathcal{M}\tens \mathcal{P})^\vee),\Gamma(\mathcal{P}))
    \end{multline}

    With the assumptions above (notably \S\ref{sec:situation}, \eqref{eq:assumption normally generated}, \eqref{eq:assumption globally generated}) There exists a generating family~$\sigma_{(x,y_1,\ldots,y_m)}\in \Gamma(\mathcal{M}^\vee\tens \mathcal{P})$ and multihomogeneous polynomial maps~$K_{\ul{x}}\in \bigotimes (\Sym^{a_i}\ol{\Q}^{N_i+1})^{M+1}$, for~$(x,y_1,\ldots,y_m)\in \Sigma:=\{1;\ldots;1+\sigma \dim(A_i)\}\times\prod\{1;\ldots;1+\dim(B_i)\}$, such that~$\iota_m(\sigma_{\ul{x}})$ is the image of~$K^{(\ul{x})}_m$ by~$\Gamma(\mathcal{N}_{\ul{a}})\to \Gamma(\mathcal{P})$
    and
    \[
    \forall 0\leq m\leq M, \forall \ul{x}\in \Sigma, h(K_m^{\ul{x}})\leq \sum a_i\cdot \delta_i
    \]
    with
    \begin{align*}
        \delta_i&\leq C_i\cdot d_i^{N_i+1}\cdot t^{L_i+1}\\
        C_i&=C(L_i,N_i)\cdot (C_{B_i}(b_i)+C(\nu_i)+\sum C(\lambda_i))\\
        C(L_i,N_i)&\preccurlyeq \prod N_i\prod L_i.
    \end{align*}
\end{proposition}

\subsubsection{} We apply Theorem~\ref{thm:diff bundle generation} to $\prod A_i\to P(S)\times P_M$ with~$S:=\bigotimes \Sym^{t_i}(\ol{\Q}^{L_i+1})\simeq \ol{\Q}^{\dim(S)}
$ where
\[
\dim(S)=\prod {L_i+t_i \choose t_i}\leq \prod (t_i+1)^{L_i+1}\leq \prod 2^{L_i+1}\prod t_i^{L_i+1}.
\]

We are provided with
\[
v_1,\ldots,v_{1+\sum \dim(A_i)} \in W,
\]
with images a generating family
\[
\sigma'_1,\ldots,\sigma'_{1+\sum \dim(A_i)}\in \Gamma(V^\ast \mathcal{M}_A\tens \mathcal{L}_{\ul{t}}),
\]
and images
\[
g_1,\ldots,g_{1+\sum\dim(A_i)}\in \Hom(\ol{\Q}^{M+1},S).
\]
Let~$Z_0,\ldots,Z_m$ be the coordinates on~$P_M$
to each~$v_x$ is an multihomoegenous polynomial map~$G^{(x)}:\prod \ol{\Q}^{L_i+1}\to \ol{\Q}^{M+1}$ of multidegree~$\ul{t}$ that makes the following diagram commutative.
\[
\begin{tikzcd}
\prod A_i \arrow[r, "V"] \arrow[d, "\prod \lambda_i"] & 
A \arrow[d, "\mu"] & 
\\
\prod P_{L_i}\arrow[r, dashed, "{[G^{(x)}]}"]& 
P_M & 
\end{tikzcd}
\]
Moreover the height of the vector of coefficients of the~$G^{(x)}$ has property
\[
\forall 1\leq x\leq 1+\sum \dim(A_i), h(G^{(x)})\leq ...
\]
with [...]

\subsubsection{}
We apply Theorem~\ref{thm:diff bundle generation} to $B_i\to P(S)\times P_{L_i+1}$ with~$S:=\Sym^{d_i}(\ol{\Q}^{N_i+1})\simeq \ol{\Q}^{\dim(S)}
$ where
\[
\dim(S)={N_i+d_i \choose d_i}\leq (d_i+1)^{N_i+1}\leq 2^{N_i+1}\cdot d_i^{N_i+1}.
\]

We are provided with
\[
(v_{y_i})_{1\leq y_i\leq 1+\dim(B_i)} \text{ in } W,
\]
with images a generating family
\[
(\sigma''_{y_i})_{1\leq y_i\leq 1+\dim(B_i)}\text{ of } \Gamma(\phi_i^\ast \mathcal{L}_{A_i}\tens \mathcal{N}^{\tens d_i}_{B_i}),
\]
and images
\[
(f_{y_i})_{1\leq y_i\leq 1+\dim(B_i)} \Hom(\ol{\Q}^{M+1},S).
\]
Let~$Y_{0,i},\ldots,Y_{m,i}$ be the coordinates on~$P_{N_i}$.
To each~$v_{y_i}$ is associated an homoegenous polynomial map~$F_i^{(y_i)}: \ol{\Q}^{N_i+1}\to \ol{\Q}^{L_i+1}$ of degree~$d_i$ that makes the following diagram commutative.
\[
\begin{tikzcd}
B_i \arrow[r, "V"] \arrow[d, "\nu_i"] & 
A_i \arrow[d, "\lambda_i"] & 
\\
P_{N_i}\arrow[r, dashed, "{[F_i^{(y_i)}]}"]& 
P_{L_i} & 
\end{tikzcd}
\]
Moreover the height of the vector of coefficients of the~$F^{(y_i)}$ has property
\[
\forall 1\leq y_i\leq 1+\dim(B_i), h(F_i^{(y_i)})\leq ...
\]
with [...]
\subsubsection{} We fix a choice of~$(x,y_1,\ldots,y_m)\in \Sigma$.
We apply Lemma~\ref{lem:composition multi} to~$J:=G^{(x)}\circ((F^{(y_i)}_{i})_i)$.
We deduce
\begin{multline}
    h(J)\leq 
\end{multline}
We apply Lemma~\ref{lem:composition multi} to~$K:=J\circ((E_i)_i)$. We deduce
\begin{multline}
h(K)\leq     
\end{multline}
\subsubsection{}Conclusion.
Let
\[
\sigma_{\ul{x}}=(\prod [b_i]^\ast \sigma''_{y_i,i}) \circ [\ul{b}]^\ast \Phi^\ast \sigma'_{x}  
\]
be the image of~$\sigma'_x,\sigma''_{y_1,1},\ldots,\sigma''_{y_m,m})$ by
\[
\Hom(V^\ast M_A,\mathcal{L}_{\ul{t}})\times \prod \Hom(\phi^\ast_i \mathcal{L}_{A_i}) \to
\Hom(M,\mathcal{P})=\Gamma(\mathcal{M}^\vee\tens\mathcal{P}).
\]
We have commutative diagram
\[
 \begin{tikzcd}
 \prod B_i \arrow[r,"{[\ul{b}]}"]
 \arrow[d, "\prod \nu_i"] &
 \prod B_i \arrow[r,"\Phi=\prod \phi_i"]
 \arrow[d, "\prod \nu_i"] & 
 \prod A_i \arrow[r, "V"] \arrow[d, "\prod \lambda_i"] & 
 A \arrow[d, "\mu"] & 
 \\
  \prod P_{N_i}\ar[r,"{\prod E_i}"]& 
 \prod P_{N_i}\ar[r,dashed,"{\prod F^{(y_i)}_i}"]& 
 \prod P_{L_i}\ar[r,dashed,"{\prod G^{(x)}_i}"]& 
 P_M & 
 \end{tikzcd}
\]
By construction, the image of~$\sigma_{\ul{x}}$ by
 \[
 \Hom(\mathcal{M}^\vee,\mathcal{P})\to  
 \Hom(\Gamma(\mathcal{M}),\Gamma(\mathcal{P}))  
 \]
 is the dual? of the image of~$H$ in
 \[
 \Hom(\Gamma(\mathcal{M}),\Gamma(\mathcal{P}))?.
 \]

\subsection{old}
We also assume that the~$\lambda_i$ are projectively normal embeddings. 

In particular the~$\mathcal{L}_i$ and~$\mathcal{N}_i$ are very ample. (cf. cite{BS:tens}).

For~$\ul{a}\in\Z^m$ we write~$\mathcal{N}_{\ul{a}}=\boxtimes_i \mathcal{N}_{B_i}^{\tens a_i}$ and~$\mathcal{L}_{\ul{a}}=\boxtimes_i \mathcal{L}_{A_i}^{\tens a_i}$.

We consider~$\ul{t}$ and~$\ul{d}$ large enough such that the line bundles
\[
V^\ast \mathcal{M}^\vee_A\tens \mathcal{L}_{\ul{t}}\text{ and } \phi^\ast \mathcal{L}_{A_i}^\vee \tens \mathcal{N}^{\tens d_i}_{B_i}
\]
are globally generated.

We set~$a_i=d^+_i\cdot b^2_i$ and~$\ul{a}=(a_i)_i$.

\begin{proposition}
    
\end{proposition}

We study~$\mathcal{M}=(V\circ \Phi)^\ast \mathcal{L}$. We consider~$t$ large enough such that, with~$\mathcal{P}=\mathcal{N}_{t\ul{1}}$, the map
\[
\Hom(\mathcal{M},\mathcal{P})\tens O_B \to  
\mathcal{N}_{\ul{a}}\tens \mathcal{M}^\wedge
\]
is surjective.

Since
\[
\Hom(\mathcal{P}\tens\mathcal{M}^\vee,\mathcal{P
})=\Gamma\left(\prod B_i;(\mathcal{P}\tens \mathcal{M}^\vee)^\vee\tens \mathcal{P}\right)\simeq \Gamma(\prod B_i;\mathcal{M}),
\]
we have natural maps
\[
\Z^{R+1}\to \Gamma(P_{R};O_{P_R}(1))\to \Gamma(A;L)\to \Gamma\left(\prod B_i;\mathcal{M}\right)\to \Hom(\prod B_i;\mathcal{P}\tens\mathcal{M}^\vee,\mathcal{P
}).
\]
Each~$X_k=X_0,\ldots,X_R\in \Gamma(P_{R};O_{P_R}(1))$ maps to a morphism
\[
\iota_{X_k}: \mathcal{P}\tens\mathcal{M}^\vee\to \mathcal{P
},\text{ inducing }\Gamma(\mathcal{P}\tens\mathcal{M}^\vee)\to \Gamma(\mathcal{P
}),
\]
and
which is not zero on the open subset~$U_k\subseteq \prod B_i$ of equation~$ X_k\circ V\circ \Phi\neq 0$. Since the~$X_i\neq 0$ cover~$P_{R+1}$, the~$U_k$ cover~$\prod B_i$.

Let~$g_B:=\sum \dim(B_i)$ and~$N=-1+\prod {N_i+ta_i\choose N_i}$ and~$\prod B_i\to P_{N}$ be induced by Veronese and Segre embedding
\[
\prod B_i \to \prod P(\ol{\Q}^{N_i+1}) \to P(\bigotimes \Sym^{ta_i}(\ol{\Q}^{N_i+1}))\simeq P_N.
\]
We apply Proposition~\ref{prop:matrix lift} for~$\beta:\prod B_i\to P_{N}$ and~$\beta':\prod B_i\to P_R$. The~$v_1,\ldots,v_{g_B+1}$ map to a generating system~$z_1,\ldots,z_{g_B+1}\in \Gamma(\prod B_i; \mathcal{P}\tens\mathcal{M}^\vee)$, and 
\[
\iota_{X_k}(z_j) = v_j(e_k) \in \ol{\Q}^N
\]
is by~\eqref{eq:Sym monomial bases} the vector of coefficients of a multihomogeneous polynomial~$v_j(e_k)\in \bigotimes \Sym^{ta_i}(\ol{\Q}^{N_i+1})$, of height bounded by
\[
h(v_j(e_k))\leq n \cdot C + \frac{\log(n)}{2}\leq n\cdot (C+1/2)
\]
with~$C=\max\{C(B\to P_N)+\C(B\to P_R);1/4\}$ and~$n=(N+1)\cdot (R+1)$. 
Using~${b+a\choose a}=\dim \Sym^a \Q^{b+1}\leq \dim (\Q^{b+1})^{\tens a}$ induces
\[
N+1=\prod {N_i+td_i\choose N_i}\leq \prod (td_i+1)^{N_i}
\]
we get
\[
h(v_j(e_k))\leq (R+1)\cdot \prod (td_i+1)^{N_i} \cdot (C+1/2)
\]
\subsection{Scaling}
For~$\ul{b}\in {\Z'}^m$, we denote by~$[\ul{b}]$ the  endomorphism~$(x_1,\ldots,x_m)\mapsto ([b_1](x_1),\ldots,[b_m](x_m))$. As the~$\mathcal{N}_i$ are symmetric line bundles, 
we have
\[
[\ul{b}]^\ast \mathcal{N}_{\ul{d}}\simeq \mathcal{N}_{\ul{a}}
\]
with~$a_i=d_i\cdot b_i^2$. We consider
\[
\mathcal{M}_{\ul{b}}:= [\ul{b}]^\ast \mathcal{M},\qquad
\mathcal{P}_{\ul{b}}:=[\ul{b}]^\ast \mathcal{P}\simeq \mathcal{N}_{\ul{a}}.
\]
We consider a subset~$\Z'\leq \Z_{\geq1}$ be a and some~$C\in\R_{>0}$ such that for~$b\in \Z'$ there exists polynomial representation
\[
[\psi_{b,i}]:P_{N_i}\to P_{N_i}\qquad{[\psi_{b,i}]|}
_{B_i}=[b]:B_i\to B_i.
\]
of height~$h(\psi_{b,i})\leq C'\cdot b^2$, and le~$\psi_{\ul{b}}$ be the multihomogeneous map
\[
\prod \psi_{b_i,i}:\prod \ol{\Q}_{N_i+1}\to \prod \ol{\Q}_{N_i+1}.
\]

We apply Lemma~\ref{lem:composition multi} to~$g=v_{j}(e_k)$ and~$(f_i)_i=\psi_{\ul{b},i}$. We get
\begin{multline}
    h(v_j(e_k)\circ (\psi_{\ul{b}})
\leq
h(v_j(e_k))+ \sum t\cdot d_i\cdot C'\cdot b_i^2
\\
+ \sum t d_i b_i^2 \log(N_i+1) + \sum b_i^2 \log(N_i+1) 
\\
\leq
(R+1)(C+\frac{1}{2} )\prod (1+t d_i)^{N_i}
+\sum (1+t d_i) b_i^2 (C'+\log(N_i+1))
\\
\leq
\sum a_i \delta_i(d_i)
\end{multline}
with
\[
\delta_i(d_i)=(R+1)(C+1/2) \prod (2d_i)^{N_i}+2\sum (C'+\log(N_i+1))\preccurlyeq \prod d_i.
\]

Let
\[
\Psi_\ul{b}:= V\circ [\ul{b}]\circ \Phi= V\circ\Phi\circ[\ul{b}]:\prod B_i\to \prod A_i \to A.
\]
a
We consider~$t$ such that~$c_1(V^\ast \mathcal{L})\leq t\cdot \boxplus c_1(\mathcal{L}_i)$, and~$d_i^+$ such 
that~$\phi^\ast c_1(\mathcal{L}_i)\leq c_1(\mathcal{N}_i)$. 

Let~$\mathcal{P}_{\ul{b}}:=\mathcal{N}_{t\cdot \ul{a}}$ and~$\mathcal{P}:=\mathcal{P}_{\ul{1}}$ with~$t\in\Z_{\geq1}$ large enough so that that~$\mathcal{P}\tens\mathcal{M}^\vee$ is very ample and globally generated, for instance~$t\geq $ [...]. There exist non-zero maps
\[
\mathcal{M}_{\ul{1}}
\to 
\mathcal{P}:=\mathcal{N}_{t\cdot \ul{a}}.
\]

\subsection{Scaling by~$\ul{b}$}
For~$\ul{b}\in {\Z'}^m$, we denote by~$[\ul{b}]$ the  endomorphism~$(x_1,\ldots,x_m)\mapsto ([b_1](x_1),\ldots,[b_m](x_m))$, and by~$\psi_{\ul{b}}$ the multihomogeneous map
\[
\prod \psi_{b_i,i}:\prod \ol{\Q}_{N_i+1}\to \prod \ol{\Q}_{N_i+1}.
\]

We apply~$[\ul{b}]^\ast$ to the morphism~$\iota_{X_k}$ and to the~$z_j$. We obtain
\[
([\ul{b}]^\ast\iota_{X_k})([\ul{b}]^\ast z_j)=
v_j(e_k)\circ (\psi_{\ul{b}}).
\]
% ...
\subsection{} By construction we are in the situation of~\cite{Dill:20}: with~$t_1=t_2$ our~$t$; with~$\mathcal{P}$ and~$\mathcal{M}$ our~$\mathcal{P}_{\ul{b}}$ and~$\mathcal{M}_{\ul{b}}$; with
\[
\mathcal{P}=\mathcal{N}_{\ul{a}}^{\tens t_1}=\mathcal{N}_{\ul{a}}^{\tens t_1},
\]
tautologically monomially generated; with~$U_0$ being one of our~$U_k$; with~$\mathcal{P}\tens\mathcal{M}^{-1}\to \mathcal{N}_a^{\tens t_2}$ our~$\iota_{X_k}$; with~$M=R+1?$; with~$N_i$ our~$N_i$; with~$Z$ the set~$\{\beta_k(e_1);\ldots;\beta_k(e_{R+1}\}$.

\subsection{} By \S\eqref{sec:subsec on heights}, we have 
\[
\wh{h}_{\mathcal{N}_{\ul{a}}}-\sum a_i\cdot h_{L_i}=
\sum a_i \wh{h}_{\mathcal{L}_{i}}-\sum a_i\cdot h_{L_i}\leq \sum C(\beta_i).
\]
Moreover, by construction and compatibility of Weil heights with Segre and Veronese embeddings~\eqref{eq:Segre hnu} and~\eqref{eq:Veronese hnu}, the height function~$x\mapsto h(\Xi(x))$ from \cite[p. 1543]{Dill:20} is~$\sum a_i \wh{h}_{\mathcal{L}_{i}}-\sum a_i\cdot h_{L_i}$.

We observe that
\[
x\mapsto h(Z(x))
\]

\section{Vojta-Rémond-Dill inequality}
\label{sec:VDR inequality}

We consider a sequence~$x_i=(B_i,Q_i,\omega_i)=(A_{s_i},Q_i,\omega_{s_i})$ in~$\mathcal{A}_g$ contained in~$\Sigma:=\Sigma((A,P),\mathcal{A}_g)$.

\subsubsection{A decomposition of~$B_i$}\label{sec:subsec decompose B}
We define
\[
A_i=\Hom(A,B)\cdot A\qquad C_i=\bigcap\{\ker(\phi)^0|\phi\in\Hom(B,A)\}.
\]
Then~$A_i$ (resp.~$C_i$) is the sum of isotypic components of a type which is present (resp. absent) in the factorisation of~$A$. In particular, we have an almost direct product
\[
B_i=A_i+C_i\qquad \#(A_i\cap C_i) <\infty.
\]
Since~$B_i$ is in the hybrid orbit of~$A$, the abelian variety~$C_i$ has CM.

We require an upper bound for~$\#(A_i\cap C_i)$.
\begin{lemma}\label{lem:disc isotypique}
We have~$A_i\cap C_i\leq B_i[n_i]$ for some
\begin{equation}\label{eq:ni disc}
    n_i\leq Disc(\End(B_i))^{1/2}.
\end{equation}
\end{lemma}

Let~$Z=Z(\End(B_i))\leq \End(B_i)$ be the centre subalgebra. Then~$Z$ is an order in a product of number fields and we let~$\Delta(Z)$ be its discriminant. We will actually improve~\eqref{eq:ni disc} with the conductor of~$Z$ instead of~$\Delta(\End(B_i))^{1/2}$.
\begin{proof}
    Let~$Z\tens \Q= \prod K_j$ be a factorisation of~$Z\tens\Q$ in a product of number field, and let~$\pi_j\in Z\tens\Q$ be the unit element of~$K_j$. We have~$\pi_j\in O_{K_j}\leq R:=\prod O_{K_j}\leq R'$, for any maximal order~$R'\leq \End(B_i)\tens\Q$ containing~$\End(B_i)$. And therefore~$n_i\cdot \pi_j \in Z$ for any~$n_i$ such that~$n_i\cdot R\leq Z$, for instance
    \[n_i= \# [R:Z]\leq \# [\End(B_i):R']= \sqrt{Disc(\End(B_i))/Disc(R')}\leq Disc(\End(B_i)).\]
    Note that the images~$\pi_j(B_i)$ are the isotypic components of~$B_i$. Let~$\pi_{A_i}=\sum_{\pi_j(B_i)\leq A_i} \pi_j$ and~$\pi_{C_i}=Id_{B_i}-\pi_{A_i}$. We have~$n_i\pi_{A_i}, n_i\pi_{C_i}\in \End(B_i)$. Since
    \[
    ((a,c)\mapsto (a-c))\circ (n_i\pi_{A_i},-ni_i\pi_{C_i})=(n_i\pi_{A_i}+n_i\pi_{C_i})=n_iId_{B_i} 
    \]
    we have~$A_i\cap C_i\leq \ker (n_i\pi_{A_i}-
    n_i\pi_{C_i})\leq \ker [n_i]$, which proves~\eqref{eq:ni disc}.
\end{proof}
We claim
\[
Disc(End(A_i))\leq Disc(End(B_i)).
\]
\begin{proof}
    Since~$\pi_{A_i}$ is a central idempotent, we can view~$S:=\End(A_i)\tens \Q$ as a bilateral ideal, a.k.a direct factor,~$\pi_{A_i}\End(B_i)\tens\Q=\End(B_i)\tens\Q\pi_{A_i}\leq \End(B_i)\tens\Q$. Let~$S'=(1-\pi_{A_i})\End(B_i)\tens\Q=\End(C_i)$. Let~$O=O_S\times O_{S'}$ be a maximal order of~$\End(B_i)\tens \Q =S\times S'$ containing~$\End(B_i)$. 
    We have~$Disc(O)=Disc(O_S)\cdot Disc(O_S')\geq Disc(O_S)$. From~$\End(A_i)=\End(A_i)\tens\Q \cap \End(B_i)$ we get~$[O_S:\End(A_i)]\leq [O:\End(B_i)]$. We deduce 
    \begin{multline}
    Disc(\End(A_i))=Disc(O_S)\cdot [O_S:\End(A_i)]\\
    \leq Disc(O)\cdot [O_S:\End(B_i)]=Disc(\End(B_i)). \qedhere
    \end{multline}
\end{proof}

\subsubsection{}
We note that the~$A_i$ belong to at most finitely many isogeny class. Without losss of generality, 
\begin{equation}\label{eq:iso to A0}
\textbf{we assume that the~$A_i$ are isogeneous to a same~$A_0$.}    
\end{equation}
We fix a polarisation~$\omega_0$ on~$A_0$.

\subsection{} Let~$\pi'_i:A_i\times C_i\to B_i$ be the natural isogeny. Since~$\ker \pi'_i\leq B_i[n_i]=\ker [n_i]$, there is an isogeny
\[
\pi_i:B_i\to A_i\times C_i\text{ 
such that }\pi'_i\circ \pi_i=[n_i].
\]
We deduce, at the level of Néron-Severi groups,
\[
\pi^\ast_i NS(A_i\times C_i)
\leq 
\pi^\ast_i \pi'^\ast_iN S(B_i)=n_i^2 NS(B_i).
\]
Therefore 
\[
\omega'_i:=\pi'^\ast\omega_i\in NS(A_i)\times NS(C_i)\text{ is such that }\pi_i^\ast \omega'_i=n_i^2\omega_i.
\]
Since~$\Hom(A_i,C_i)=0$, we have
\(
NS(A_i\times C_i)=NS(A_i)\times NS(C_i)
\)
and we can write
\[
\omega'_i=
\omega'_{A_i}\boxplus\omega'_{C_i}=
\omega_i|_{A_i}\boxplus\omega_i|_{C_i}.
\]

\subsubsection{}
Let~$dmin(A_i,A_0)$ be the minimum degree of an isogeny~$A_i\to A_0$. By~\cite[Lem. 4.2 \& 5.1(b)]{MW:IHES}, we have
\[
dmin(A_i,A_0)\leq  \left(\frac{Disc(\End(A_i\times A_0))}{(1-2^4)^m Disc(A_i)Disc(A_0)}\right)^n\preccurlyeq Disc(A_i\times A_0).
\]

We consider an isogeny~$\phi'_i:A_i\to A_0$ 
and~$d_i^-\in\R_{>0},d_i^+\in \Z_{\geq1}$ such that
\begin{equation}\label{eq: d+ d- phi'i}
d_i^-\omega'_{A_i}\leq \phi'^\ast_{i} \omega_0 \leq d_i^+\omega'_{A_i}
\end{equation}
\subsubsection{Remark}
By Theorem~\ref{thm:reduction theorem} we can choose~$\phi'_i,d_i^-\in\R_{>0},d_i^+\in\Z_{\geq1}$ such that \(d^+_i/d^-_i\leq C(A_0)
\)
for some quantity~$C(A_0)$ depending only on~$A_0$, and~$d_i^+\preccurlyeq$ 
and, 
\[
d^+_i\preccurlyeq dmin(A_i,A_0) \preccurlyeq Disc(A_i\times A_0). 
\]
as $x_i$ ranges through~$\Sigma$.

\subsubsection{} We define
\begin{align}
\phi''_i(a,c)=\left(\phi'_i(a),\left\lfloor \sqrt{d^+_i} \right\rfloor\cdot c\right)&:A_i\to A_0\times C_i
\\    
\phi_i=\phi_i''\circ \pi_i&:B_i \to A_i\times C_i\to A_0\times C_i.
\end{align}

We have
\begin{equation}\label{eq:bound phi''ast}
\phi_i''^\ast (\omega_0\boxplus \omega'_{C_i})\leq d_i^+\omega'_{A_i}\boxplus \left\lfloor\sqrt{d^+_i}\right\rfloor^2\cdot \omega'_{C_i}\leq d_i^+\omega'_i
\end{equation}
and thus
\begin{equation}\label{eq:bound phiast1}
\phi_i^\ast (\omega_0\boxplus \omega'_{C_i})\leq n_i^2\cdot d_i^+\cdot \omega_i.
\end{equation}
Similarly, as soon as~$\sqrt{d_i^-}\leq \left\lfloor\sqrt{d^+_i}\right\rfloor$, we have
\begin{equation}\label{eq:bound phiast2}
\phi_i^\ast (\omega_0\boxplus \omega'_{C_i})
\geq n_i^2\cdot d_i^-\cdot \omega_i\geq C(A_0)^{-1}\cdot n_i^2\cdot d_i^+\cdot \omega_i.  
\end{equation}

We fix~$n\in\Z_{\geq0}$ and consider
\[
\Phi=(\phi_1,\ldots,\phi_n):B=\prod B_i\to \prod A_0\times C_i.
\]
We consider the 'hybrid' Vojta-Faltings map
\begin{align}
VF:\prod A_0\times C_i &\to A_0^{m-1}\times \prod C_i
\\
((a_1,c_1),\ldots,(a_n,c_n))&\mapsto \left((a_1-a_2,\ldots,a_n-a_{n-1}),(c_1,\ldots,c_n)\right).
\end{align}

\subsubsection{} We consider embeddings
\[
\nu_i:B_i\to P_{N_i}\qquad \lambda_0:A_0\to P_{L_0},
\]
with~$\mathcal{N}_{B_i}:=\nu_i^\ast O_{P_{N_i}}(1)$ and~$\mathcal{L}_0:=\lambda_0^\ast O_{P_{L_0}}(1)$ symmetric of Chern class~$c_1(\mathcal{N}_{B_i})=\omega_i$ and~$c_1(\mathcal{L}_{0})=\omega_0$. Then the embedding
\[
\nu'_i=\nu_i|_{A_i}\tens \nu_i|_{C_i}: {A_i}\times C_i \xrightarrow{(\pi'_{A_i},\pi'_{C_i})} B_i\times B_i \to P_{N_i}\times P_{N_i}\to P(\ol{\Q}^{N+1}\tens \ol{\Q}^{N+1})
\]
has Chern class~$\pi'^\ast \omega_i=\omega'_i$. We have
\[
C_\infty(h_{\nu_i|_{A_i}}),C_\infty(h_{\nu_i|_{C_i}})\leq C_\infty(h_{\nu_i}),\qquad
C_\infty(h_{\nu'_i})\leq C_\infty(h_{\nu_i|_{A_i}})+C_\infty(h_{\nu_i|_{C_i}}).
\]
The embedding
\[
\lambda_0\tens \nu_i|_{C_i} A_0\times C_i\to P_{L_0}\times P_{N_i}\to P_{L_i}=P(\ol{\Q}^{L_0+1}\tens \ol{\Q}^{N_i+1})
\]
has Chern class~$\omega_0\boxplus \omega_i|_{C_i}$ and
\[
C_\infty(h_{\lambda_i})\leq C_\infty(h_{\nu_i|_{C_i}})+C(h_{\lambda_0})\leq 
C_\infty(h_{\nu_i})+C(h_{\lambda_0}).
\]
The embedding
\[
\mu=\lambda_0^{\tens m-1}\tens \bigotimes \nu_i|_{C_i}:A_0^{m-1}\to P_M:=P((\ol{\Q}^{L_0+1})^{\tens m-1}\bigotimes \ol{\Q}^{N_i+1})
\]
has Chern class~$\omega_0^{\boxplus m-1}\boxplus \bigboxplus \omega_i|_{C_i}$ and
\[
C_\infty(h_\mu)\leq (m-1) \cdot C_\infty(\lambda_0)+\sum C_\infty(\nu_i|_{C_i})\leq  (m-1) \cdot C_\infty(\lambda_0)+\sum C_\infty(\nu_i).
\]

\subsection{} We apply the results of \S\ref{sec:arithmetic assumptions} to the following diagram
\[
\begin{tikzcd}
\prod B_i \arrow[r,"{[\ul{b}]}"]
\arrow[d, "\prod \nu_i"] &
\prod B_i \arrow[r,"\Phi=\prod \phi_i"]
\arrow[d, "\prod \nu_i"] & 
\prod (A_0\times C_i) \arrow[r, "VF"] \arrow[d, "\prod \lambda_i"] & 
A_0^{m-1}\times (\prod C_i) \arrow[d, "\mu"] & 
\\
\prod P_{N_i}& 
\prod P_{N_i}& 
\prod P_{L_i}& 
P_M & 
\end{tikzcd}
\]
We recall
\[
\mathcal{M}:=[\ul{b}]^\ast \Phi^\ast VF^\ast \mu^\ast O_{P_M}(1)
\]
\[
\mathcal{P}=\mathcal{N}_{\ul{a}}:=
\bigboxtimes \mathcal{N}^{\tens a_i}_{B_i}
\]
with
\[
a_i:=n_i\cdot d_i\cdot t_i\cdot b_i^2
\]

\subsubsection{} Let~$\ul{t}=(2,4,\ldots,4,2)$. By~\cite{Dill:20}, 
\[
VF^\ast \mathcal{M}_0^{\boxtimes m-1} \tens \mathcal{L}_{\ul{t}}
\]
is globally generated. By Lemma~\ref{lem:di-1 bound}, possibly substituting~$d_i^+$ by~$d_i^++1$, the~$\phi_i^\ast \mathcal{L}_{i}^\vee\tens \mathcal{N}_i^{\tens d_i^+}$ are globally generated. We can assume
\[
C(b_i)\leq C(\nu_i)..
\]
and even~$C(b)\leq $ for~$b\in\Z':=2^{\Z_{\geq1}}\cdot 3^{\Z_{\geq1}}$.

We apply Proposition~\ref{prop:arithmetic deltai}.

\subsection{} We consider irreducible subvariety~$X=\prod X_i\subseteq \prod B_i$, and~$x\in X$ not contained in the Ueno locus~$Z(X)$ of~$X$. Then for any subvariety~$Y=\prod Y_i$ such that~$x\in Y$, we have
\[
x\not\in Z(X)\supseteq Z(Y).
\]
It follows that~$Z(Y_i)\neq Y_i$.

By Theorem~\ref{thm:geo bounds}, we have
\[
\deg_\mathcal{M}(\prod Y_i)\geq \theta^{-1}\prod a_i^{2\dim (A_i)}\cdot \prod \deg_{\mathcal{N}_{B_i}}(Y_i)^{1-m}.
\]

\subsubsection{} Let~$h'_{\mathcal{M}}:=h_{\mathcal{N}_{\ul{a}}}-h...$ This is the quantity~$h_\mathcal{M}$ constructed in~\cite{Dill:20}.

By \S\ref{sec:subsec on heights application}, we have
\[
\abs{h'_{\mathcal{M}}-\wh{h}_{\mathcal{M}}}\leq ....
\]

\begin{proposition}[{\cite[Thm. A1]{Dill:20}}]
    Assume ....

    Then
    \[
    c_1\cdot \wh{h}_{\mathcal{M}}(x)\geq  \wh{h}_{\mathcal{N}_{\ul{a}}}(x).
    \]
\end{proposition}
Substituting
\[
\wh{h}_{\mathcal{M}}(x)=\sum \wh{h}_{\omega_0}(b_i\cdot \zeta_i-b_{i+1}\cdot \zeta_{i+1})
\qquad
\wh{h}_{\mathcal{N}_{\ul{a}}}(x)
=
\sum a_i\wh{h}_{\omega_i}(x_i)
\]
this becomes
\[
c_1 \cdot \sum \wh{h}_{\omega_0}(b_i\cdot \zeta_i-b_{i+1}\cdot \zeta_{i+1})
\leq 
\sum a_i\wh{h}_{\omega_i}(x_i)
\]

\begin{proposition}
Consider an abelian scheme~$\mathcal{A}\to S$.

Let~$\lambda:\mathcal{A}\to \mathcal{A}^\vee$
be a polarisation with Riemann form~$E$. Then the pullback by~$(Id_A,\lambda)$ of Poincaré bundle~$\mathcal{P}\to \mathcal{A}\times_S \mathcal{A}^\dual$ is a line bundle on~$\mathcal{A}$ which, on each fibre, is ample, symmetric and of class~$2c_1(\lambda_s)$.

For any ample line bundle~$L$ on a abelian variety,~$L^{\tens3}$ is very ample and normally generated. (\cite[Th. 7.3.1]{BL:CAV}).

A relatively very ample~$\mathcal{L}\to \mathcal{A}$ induces a vector bundle~$\mathcal{V}\to S$ with fibres~$\Gamma(A_s;\mathcal{L})$. 

Let~$S\to P_N$ be an embedding and~$\mathcal{N}:=O_{P_N}(1)|_S$. For~$m\gg0, \mathcal{V}\tens \mathcal{N}^{\tens m}$ is globally generated by finitely many global sections, whose restrictions
\[
\Gamma(A_s;\mathcal{L}|_{A_s}\tens \mathcal{N}_s)\simeq \Gamma(A;\mathcal{L}|_{A_s}).
\]
They normally generate~$\mathcal{L}|_{A_s}$ when~$\mathcal{L}|_{A_s}$ is normally generated.
\end{proposition}
    
\begin{proposition}
    There exists an embedding~$\mathcal{A}\to P_N$ that induces on every fiber~$A_s\subseteq\mathcal{A}$ a symmetric line bundle~$\mathcal{L}_s=O_{P_N}(1)|_{A_s}$ such that~$\Sym^d\ol{\Q}^{N+1}\to \Gamma(A_s;\mathcal{L}_s)$ is surjective.
\end{proposition}
\begin{proof}
    Passing to an appropriate level,~$\mathcal{A}$ is a fine moduli space. Let~$\mathcal{A} \to P_{N'}$ be a projective embedding, it induces a very ample line bundle on every fiber of~$\mathcal{A}$. Let~$a\mapsto (a,[-1](a))\mathcal{A} \to P_N\times P_N$ be the graph of~$[-1]$, acting fibre-wise. Then~$[-1]$ extends to the linear map map~$(x,y)\mapsto (y,x):P_N\times P_N$, which extends to a linear automorphism of the Segre product~$P_{N}:=P(\ol{\Q}^{N'+1}\tens \ol{\Q}^{N'+1})$. It implies that~$O_{P_N}(1)|_{\mathcal{A}}$ is a very ample line bundle which is symmetric along fibres. Possibly passing to a power~$O_{P_N}(m)|_{\mathcal{A}}$, it is normally generated on each fibre by~$\Gamma(P_N,O_{P_N}(1))$.
\end{proof}

\subsubsection{} Let~$\mathcal{N}_i$ be a symmetric line bundle~$\mathcal{N}_{B_i}/B_i$ of class~$\omega_i$.
Let~$\mathcal{L}_{i}=\mathcal{L}'_{A_i}\boxtimes \mathcal{L}'_{C_i}/A_i\times C_i$ be a symmetric line bundle of class~$\omega'=\omega'_{A_i}\boxplus \omega'_{C_i}$,
and~$\mathcal{M}_0/A_0$ be a symmetric line bundle of class~$\omega_0$.

We fix an embedding~$\mathcal{A}_g\to P_N$ which is projectively normal and induce symmetric line bundles on the fibres.

\subsection{} We define~$\zeta_i=\pi\circ \phi'_i (Q_i)\in A_0$. Since~$Q_i\in A_i\leq B_i$, we have
\[
\phi(Q_i)=(\zeta_i,0) \in A_0\times C_i.
\]
Let~$\Gamma_0=\Hom(A,A_0)\cdot P\leq A_0$. This is a finitely generated subgroup of rank at most~$\dim(\Hom(A,A_0)\tens\Q)\leq 2\dim(A)\cdot 2\dim(A_0)\leq 4g\dim(A)$. Moreover,~$\zeta_i\in \Gamma_0$.

Using Néron-Tate heights, we have
\[
\wh{h}_{\omega_0}(\zeta_i)=\wh{h}_{\omega_0\boxplus\omega'_{C_i}} (\zeta_i,0) = \wh{h}_{\phi_i^\ast(\omega_0\boxplus\omega'_{C_i})} (Q_i)
\]
and, from~\eqref{eq:bound phiast1}-\eqref{eq:bound phiast2},
\[
n_i^2\cdot d_i^+\cdot\wh{h}_{\omega_i}(Q_i)/C(A_0)
\leq 
\wh{h}_{\omega_0}(\zeta_i)\leq
n_i^2\cdot d_i^+\cdot 
\wh{h}_{\omega_i}(Q_i).
\]

We write~$\norm{\zeta_i}:=\sqrt{\wh{h}_{\omega_0}(\zeta_i}$, and introduce, with~$\Z'$ such as in Lemma~\ref{lemma:Tijdeman}
\[
b_i=\left\lfloor\,\frac{\norm{\zeta_m}}{\norm{\zeta_i}}\,\right\rfloor_{\Z'}:=\max\{b\in \Z'|b_i\cdot \norm{\zeta}_i\leq \zeta_n\}
\]
We have, by Lemma~\ref{lemma:Tijdeman}
\[
\frac{b_i\cdot \norm{\zeta_i}}{\norm{\zeta_m}} = 1+o(1)\text{ as }b_i\to \infty.
\]
We deduce
\[
\sum_{1\leq i<n} \wh{h}(b_i\zeta_i-b_{i+1}\zeta_{i+1})
=
\norm{\zeta_n}^2\cdot \sum_{1\leq i<n} \wh{h}(\zeta_i/\norm{\zeta_i}-\zeta_{i+1}/\norm{\zeta_{i+1}})\cdot (1+o(1))?
\]

Let~$a_i=n_i^2\cdot d^+_i\cdot b_i^2$. We have
\[
n\cdot \wh{h}_{\omega_0}(\zeta_n)\cdot (1+o(1))= 
\sum h_{\omega_0}(b_i\cdot \zeta_i)
\leq
\sum a_i h_{\omega_i}(Q_i).
\]
\[
\sum_{1\leq i<n} \wh{h}(b_i\zeta_i-b_{i+1}\zeta_{i+1})
=
\sum_{1\leq i<n} \wh{h}(b_i\zeta_i-b_{i+1}\zeta_{i+1})
\]

\section{Proof of the Height bound Vojta method}
\label{sec:Vojta method}

\begin{theorem}[height bound]\label{thm:height bound}

Let~$\mathcal{X}\subseteq \mathcal{A}_g$ be a subvariety, and let~$Z(\mathcal{X})$ be the Kamawata-Ueno locus of~$\mathcal{X}$.
Then
\[
\wh{h}_{\omega_B}(Q) 
\preccurlyeq
\Delta(B)
\]
as~$x=(B,Q,\omega_B)$ ranges through~$\Sigma \cap \left(Z(\mathcal{X})\right)$.
    
\end{theorem}

We argue by contradiction. Let~$x_i=(B_i,Q_i,\omega_{B_i})\in \Sigma \cap \left(Z(\mathcal{X})\right)$ be a sequence such that for 
\[
\forall a,b>0, \forall i\gg0,\wh{h}_{\omega_B}(Q_i)\geq a+\Delta(B)^b.
\]
We choose a sequence of isogenies~$\phi_i:B_i\to A_0\times C_i$ as in~\S\ref{sec:subsec decompose B}, possibly extracting a subsequence in order to ensure~\eqref{eq:iso to A0}. Let~$\Gamma_0=\Hom(A,A_0)\cdot P$. We define~$\zeta_i=\phi_i(Q_i)$, which we identify with its image in~$\Gamma_0\tens\R$.

We have
\[
n_i^2{d^-_i}\wh{h}_{\omega_i}(Q_i)\leq 
\wh{h}_{\omega_0}(\zeta_i)=\wh{h}_{\omega_0\boxplus \omega'_{C_i}}(\zeta_i,0)=
\wh{h}_{\phi^\ast_i\omega_0}(Q_i)\leq
n_i^2d^+_i\wh{h}_{\omega_i}(Q_i)
\]

Let~$\norm{\zeta}:=\sqrt{\wh{h}_{\omega_0}(\zeta)}$ on~$\Gamma_0\tens\R$. Since~$\Gamma_0$ is of finite rank, the unit sphere of the euclidean space~$(\Gamma_0\tens\R,\norm{~})$ is compact. Possibly extracting a subsequence, we may assume the sequence~$\zeta_i/\norm{\zeta_i}$ is a Cauchy sequence:
\[
\forall \eps>0,\forall i,j\gg 0, \zeta_i/\norm{\zeta_i}-\zeta_j/\norm{\zeta_j}\leq \eps. 
\]

Since~$\wh{h}_{\omega_i}(Q_i)\to\infty$ and thus~$\wh{h}_{\omega_0}(\zeta_i)\to \infty$, we can, for every~$\eps_0,\rho\in\R_{>0}$, find an arbitrarily long subsequence~$\zeta_1,\ldots,\zeta_m$ such that
\[
\norm{\zeta_i+1}\geq \rho \norm{\zeta_i}
\]
\[
\wh{h}_{\omega_{i+1}}(Q_{i+1})\geq \rho\cdot (n^2_i\cdot d_i)^2\cdot \wh{h}_{\omega_{i}}(Q_i).
\]
This implies
\[
\wh{h}_{\omega_{0}}(\zeta_{i+1})\geq \rho\cdot (n^2_i\cdot d_i)^2\cdot \wh{h}_{\omega_{0}}(\zeta_i)/C(A).
\]
We consider~$\Z'\subseteq \Z_{\geq1}$ as in~Lemma~\ref{lemma:Tijdeman}. Let~$b_i=\lfloor\norm{\zeta_m}/\norm{\zeta_i}\rfloor_{\Z'}$. We have
\[
\eps_i:=\frac {\norm{\zeta_m}/\norm{\zeta_i}}{b_i}-1\leq \eps(\norm{\zeta_m}/\norm{\zeta_i})\leq \eps(\rho) \text{ with }\lim_{r\to \infty}\eps(r)=0.
\]
We have
\begin{multline}
\norm{b_i\zeta_i-\zeta_m}
\leq 
\norm{b_i\zeta_i-\frac{\norm{\zeta_m}}{\zeta_i}\zeta_i}
+
\norm{\frac{\norm{\zeta_m}}{\zeta_i}\zeta_i-\zeta_m}
\\\leq 
\norm{\zeta_i}\cdot b_i\cdot \eps(a)
+
\norm{\zeta_m}\cdot \eps
\leq \norm{\zeta_m}\cdot (\eps+\eps(a)).
\end{multline}
We deduce
\begin{equation}\label{eq:antiVRD}
\sum_{i=1}^{m-1} \wh{h}_{\omega_0}(b_i\cdot \zeta_i-b_{i+1} \zeta_{i+1}) \leq m\cdot \wh{h}_{\omega_0}(\zeta_m)\cdot(\eps +\eps(a))^2.
\end{equation}

Let
\[
a_i=n^2_i\cdot d_i^? \cdot b_i^2.
\]
we have
\[
\wh{h}_{\omega_0}(\zeta_i)\approx
\wh{h}_{\omega_{i+1}}(Q_{i+1})\geq \rho\cdot (n^2_i\cdot d_i)^2\cdot \wh{h}_{\omega_{i}}(Q_i).
\]
\[
\frac{a_{i+1}}{a_i}=\frac{n^2_{i+1}d_{i+1}b^2_{i+1}}{n^2_i\cdot d_i^? \cdot b_i^2}
\leq 
\frac{n^2_{i+1}d_{i+1}\wh{h}(\zeta_m)/\wh{h}(\zeta_{i+1})}{n^2_{i}d_{i}(\wh{h}(\zeta_m)/\wh{h}(\zeta_{i})-\eps(\rho))}
\leq 
\frac{n^2_{i+1}d_{i+1}\wh{h}(\zeta_m)/\wh{h}(\zeta_{i+1})}{2n^2_{i}d_{i}\wh{h}(\zeta_m)/\wh{h}(\zeta_{i})}
\leq 
\frac{n^2_{i+1}d_{i+1}\wh{h}(\zeta_m)/\wh{h}(\zeta_{i+1})}{2n^2_{i}d_{i}\wh{h}(\zeta_m)/\wh{h}(\zeta_{i})}
\leq 
\]
We take~$m\geq g$, and~$a$ such that~$\eps(a)\leq \eps$ and~$a\geq c_2$ and~$\eps$ such that
\[
2m\eps^2< 1/c_1.
\]

Then~\eqref{eq:antiVRD} negates Vojta-Rémond-Dill inequality. Therefore 
\[
{h}_{\nu_i}(Q_i)\leq c\cdot (h(X_i)+\delta_i).
\]
Note that~$\deg(X_i)$ is uniformly bounded.

By.... we deduce
\[
{h}_{\nu_i}(Q_i)\preccurlyeq \Delta(B_i).
\]

This contradicts the premise and proves Theorem~\ref{thm:height bound}.

\section{Parameter and height for mixed hybrid orbits}\label{sec:parametrisation}

\subsection{}
We fix an abelian $\C$-variety~$A$, a point~$P\in A$ such that~$A=\ol{P\Z}^{Zar}$, and~$z\in \mathfrak{a}$ such that~$\exp_A(z)=P$.

For~$(B,Q)\in\mathcal{A}_g$ (of type~$B_0$) and a rigidification~$(\Z^{2g},\psi_0)\simeq (\Lambda_B,\psi)$, we obtain an element
\[
w\in W(\Q)^+, W=GSp/...
\]
and a linear map
\[
d\phi: \mathfrak{a}\to \mathfrak{b}\xrightarrow[\sim]{\beta\tens\R} \R^{2g},
\]
and, depending on~$z$, a unique~$t\in \Z^{2g}$ such that
\[
d\phi(z)+t\in [0;1[^{2g}.
\]

We consider the~$\Q$-algebraic affine variety
\[
W\times \mathfrak{a}^\vee\tens \Q^{2g} \times \Q^2g.
\]
We have a~$\R$-algebraic map
\[
W\times \mathfrak{a}^\vee\tens \Q^{2g} \times \Q^{2g}\to \mathfrak{H}_g\times \R^{2g}
\]
given by
\[
(\rho,\lambda,t)\mapsto (\rho|_\SDel, \lambda(z)+t).
\]
We define the semi-algebraic set
\[
\mathfrak{F}_z:=\{(\lambda,t)\in \mathfrak{a}^\vee\tens \R^{2g}\times \R^{2g}|\lambda(z)+t\in [0;1[^{2g}\}.
\]

Let~$\mathfrak{S}$ be a Siegel set for~$GSp(\psi)$. We can select, boundedly at most finitely many,~$\beta_B$ such that~$x_B:=\rho_{B,\beta}|_\SDel\in \mathfrak{S}$.

We can thus choose
\[
(\rho,d\phi,\lambda)\in W_{\mathfrak{S}}(\Q)\times \mathcal{F}_z(\Z).
\]

We consider the standard hermitian metric~$\omega_{st}$ on~$\Z^{2g}\simeq \C$, and, for~$x\in \mathfrak{H}_g$, denote by~$\omega_x$ the corresponding hermitian metric on~$\R^{2g}$.

\begin{lemma}
We have~$\omega_x \leq C\omega_{st} \leq C^2 \omega_x$ with
\[
C:=...\preccurlyeq H_\infty(x).
\]
\end{lemma}
\begin{proof} The map~$w\mapsto C(w):= $ is (continuous) and semi-algebraic. We can apply the general fact~[\S.]\cite{RY:Compositio}. We leave, for explicit affine embeddings, a quantitative proof to the interested reader.
\end{proof}
\begin{corollary}Assume~$A$,~$P$ and~$B$ are defined over~$\ol{\Q}$.
    We have
    \[
    H_\infty(d\phi,t)\preccurlyeq \wh{h}_{\omega_B}(Q), H_f(w).
    \]
\end{corollary}
\begin{proof}
We have
\[
\wh{h}_{\omega_B}(Q)=\wh{h}_{\omega_B}(\phi(P))=\wh{h}_{\phi^\ast \omega_B}(P)
\]
and, with~$\omega_P$ as in...,
\[
\wh{h}_{\phi^\ast \omega_B}(P)=\Tr(\phi^\ast \omega_B/\omega_P).
\]
On the other hand,
\[
\Tr(\phi^\ast \omega_B/\omega_P)
\]
is the~$L^2$-norm of~$\ phi$ with respect to metrics~$\omega_P$ on~$\mathfrak{A}$ and~$\omega_B$ on~$\R^{2g}$.
 
Therefore
\[
...
\] 
\end{proof}

We recall, from~\cite[]{RY:Compositio}
\[
H_\infty(x)\preccurlyeq H_\infty(w)\preccurlyeq H_f(w)\text{ as }w\in W_\mathfrak{S}(\Q).
\]

\begin{theorem}
    We have, using exponential global height
    \[
    H(\rho,d\phi,t)\preccurlyeq H_f(w)\cdot \wh{h}_{\omega_B}(Q)
    \]
    as... ranges...
\end{theorem}

\subsection{Pila-Wilkie theorem}
Let~$\wt{\mathcal{X}}\subseteq \mathfrak{H}_g\times [0;1[^{2g}$
be definable in an o-minimal structure.
From~\cite{RY:Compositio}t we have
\begin{theorem}[Pila-Wilkie]
    Let~$E(T):=\{\rho|_\SDel,\lambda(z)+t|(\rho,\lambda,t)\in W_\Sigma(\Q)\times\mathcal{F}_z, H(\rho,\lambda,t)\leq T\}$.
    If~$\wt{\mathcal{X}}$ does not contain a positive dimensional semialgebraic subset,
    \[
    \# \wt{\mathcal{X}}\cap E(T)\prec T \text{ as }t\to \infty.
    \]
\end{theorem}

\subsection{Functional transcendance}

Let~$\mathcal{X}$ be an algebraic subvariety, and let~$\wt{\mathcal{X}}$ be the inverse image of~$\mathcal{X}$ in~$\mathfrak{S}\times [0;1[^{2g}$.
\begin{theorem}
    If~$A\subseteq \wt{\mathcal{X}}$ is positive dimensional and semialgebraic and irreducible, then
    \[
    \ol{\pi(A)}^{Zar}
    \]
    is... (ref).
\end{theorem}
\subsection{OLD}
Let~$B$ be an abelian $\C$-variety, let~$\Lambda_B:=H_1(B(\C),\Z)$ be its Betti Tate module. We have~$\Lambda_A\simeq \pi_1(A(\C),0)\simeq \ker \mathfrak{b}\to B(\C)$, and the isomorphism~$\Lambda_A\tens\R\simeq \mathfrak{b}$ induces a~$\C$-structure on~$\Lambda_A\tens \R$, identified with a~$\R$-algebraic cocharacter
\[
\rho_B\SDel\to GL(\Lambda_B)_\R 
\]
from Deligne's torus~$\SDel:=Res_{\C/\R}GL(1)$. The Mumford-Tate group of~$A$ is the~$\Q$-algebraic group
\[
M_A:=\ol{\rho_B(\SDel)}^{Zar,\Q}\leq GL(\Lambda_B)\tens\Q.
\]
Consider a polarisation on~$B$, viewed as a symplectic form~$\psi\in {\bigwedge}^2{\Lambda_B}^\vee$.
We consider the groups
\[
GSp(\psi)\leq GL(\Lambda_B)
\]
and
\[
G_{\psi,B}=
\begin{pmatrix}
    GSp(\psi)&\Lambda_B\\
    0&1\\
\end{pmatrix}
\leq GL(\Lambda_B\oplus \Z(0))
\]
where~$\Z(0):=\Z$, endowed with trivial action of~$\S$ on~$\R(0):=\Z(0)\tens\R$,
and
\[
G:=(G_{\psi,B})_\Q.
\]

Let~$Q\in B(\C)$ and~$z\in \mathfrak{b}$ above~$Q$. We consider 
\[
H(A,P):=\{(y,k)\in (\Lambda_A\oplus \Z(0))\tens\R|\exp(y)=[k](Q)\text{ and }k\in \Z\}.
\]
Then
\[
H(A,P)=u(z)\times \Lambda_A\oplus \Z(0), \text{ where }
u(z):=\begin{pmatrix}
    Id_{\Lambda_B}&z\\
    0&1\\
\end{pmatrix}.
\]
We define cocharacters~$\rho_{B,Q},\rho_{B,z}:\SDel\to GL((\Lambda_A)\tens\R\oplus \R(0))$ by
\[
\rho_{B,Q}=\begin{pmatrix}
    \rho_B&0\\
    0&1\\
\end{pmatrix}
\qquad
\rho_{B,Q}=u(z)\begin{pmatrix}
    \rho_B&0\\
    0&1\\
\end{pmatrix}
u(z)^{-1}.
\]
We can then define the~$\Q$-algebraic groups
\begin{align}
M_{B,Q}&=\ol{\rho_{B,Q}(\SDel)}^{Zar,0}\leq GL(H(B,Q))_\Q\\
M_{B,z}&=\ol{\rho_{B,z}(\SDel)}^{Zar,0}\leq GL(\Lambda_B\oplus \Z(0))_\Q.
\end{align}

\subsubsection{} Let~$(\Z^{2g},\psi_0)$ be an integral symplectic form. For any symplectic isomorphism~$\beta:(\Z^{2g},\phi_0)\to \Lambda_B,\psi$, we obtain an isomorphism
\[
GSp_{\psi,B}\simeq GS(\psi_0)\ltimes {G_a}^{2g}.
\]
This leads to representations
\[
M_{B,z}\to GS(\psi_0)_\Q\ltimes {G_a,}_\Q^{2g}\qquad
\SDel\to GS(\psi_0)_\R\ltimes {G_a,}_\R^{2g}.
\]
\subsubsection{Functoriality}Let~$(A,P)$ be another pointed abelian $\C$-variety,
and let~$\phi\in \Hom(A,B)$ such that~$\phi(P)=Q$. We then have a morphism
\[
\phi_\ast:(z,k)\mapsto (d\phi(z),k):H(A,P)\to H(B,Q)
\]
which is equivariant for the actions~$\rho_{A,P}$ and~$\rho_{B,Q}$. Let~$\Pi$ be the stabiliser of~$\ker(\phi_\ast)$ in~$GL(H(A,P))$ and~$\Pi'\leq GL(H(B,Q))$ be the stabiliser of~$\phi_\ast(H(A,P))=H(\phi(A),Q)$. Restricting the action of~$\SDel$ and passing to the quotient representation induces
\[
\pi:\Pi\to GL(H(\phi(A),Q),\quad \pi':\Pi'\to GL(H(\phi(A),Q))
\]
such that~$\rho_{A,P}$ and~$\rho_{B,Q}$ factor through~$\Pi$ and~$\Pi'$, and such that
$\rho_{(\phi(A),Q)}=\pi\circ \rho_{A,P}=\pi'\circ \rho_{B,Q}$. Passing to the Zariski closure, we deduce epimorphisms
\[
M_{A,P}\to M_{\phi(A),Q}\gets M_{B,Q}. 
\]

\subsection{} We consider the product pointed variety~$(A\times B,(P,Q))$, a~$z\in \mathfrak{b}$ above~$Q$, a polarisation~$\psi$ on~$B$ and an isomorphism~$\beta:(\Z^{2g},\psi_0)\to (\Lambda_B,\psi)$. We have a diagram
\[
GSp(\psi_0)_\Q\ltimes{G_a}_\Q^{2g}\gets M_{B,Q}\gets M_{A\times B,(P,Q)}\to M_{A,P}.
\]

Let~$M:=M_{A,P}$, and~$G:=GSp(\psi_0)_\Q\ltimes{G_a}_\Q^{2g}$, and~$M'\leq M\times G$ be the image of~$M_{A\times B,(P,Q)}$. 
Then~$M'$ is an extension of~$M$ by~$M'\cap \{1\}\times G$.

Claim:when~$B/\phi(A)$ has~$CM$, then this is a central extension.

We consider the homogeneous varieties
\[
W:=\{1\}\times G/N_{\{1\}\times G}(M')\subseteq
W':=M\times G/N_{M\times G}(M').
\]

\begin{proposition} Assume that~$A=\ol{P\Z}^{Zar}$...
    We have
    \[
    N_{\{1\}\times G}(M')=\{1\}\times N_{G}(M_{B,Q})\cap ...Z_G...
    \]
\end{proposition}

\begin{theorem}
    The algebraic variety~$W$ is quasi-affine, and an affine embedding is given by...ir
\end{theorem}

\subsection{OLD}

Let~$A$ be an abelian variety and let~$\mathcal{A}\to S$ be an abelian scheme, and~$S\to P_M$ be a projective embedding. We fix a very ample symmetric bundle~$L/A$, and~$\mathcal{L}$ on~$\mathcal{A}/S$ giving, and after a choice of~$N$ global sections of~$L$ and~$N'$ global sections of~$?$, embeddings
\[
A\to P_N\qquad \mathcal{A}\to P_{N'}\times S \to P_{N'}\times P_{M}.
\]
This corresponds to morphisms of graded algebras
\[
K[X_0,\ldots,X_N]\simeq \Sym^\bullet(K^N)\simeq \to 
\bigoplus \Gamma(P_N;O_{P_N}(1)^{\tens\bullet})
\to
\bigoplus \Gamma(A;L^{\tens\bullet})
\]
mapping~$X_1,\ldots,X_N$ to the sections~$x_0:=X_0|_A,\ldots,x_N:=X_N|_A$ of~$L\simeq O_{P_N}(1)|_A$.

We consider~$s$ such that~$A$ and~$\mathcal{A}_s$ are isogeneous. Any isogeny~$\phi:A_s\to A$ can be written
\[
\phi([y_0:\ldots:y_{M'}]) = [\phi_0(y_0,\ldots,y_{N'}):\ldots:\phi_N(y_0,\ldots,y_{N'})]
\text{ in }A\subseteq P_N\]
for some homogeneous polynomials~$\phi_i\in K[Y_0,\ldots,Y_M]$ of a same degree~$d_\phi$. Dill's \cite[Th. A1]{Dill:20} require a study
\begin{itemize}
    \item of the degree of the~$\phi_i(-)$,
    \item of the height of their coefficients,
    \item and of the dimension of the linear subspace ... . 
\end{itemize}

\subsubsection{}
We define~$\deg(\phi):=\#\ker(\phi)$ its degree as a finite morphism. 

We denote by~$\omega$ and~$\omega_s$ the induced polarisations~$L/A$ and~$\mathcal{L}_s/A_s$. Then there exists~$d:=d_{\phi^\ast\omega}$ and~$c:=c_{\phi^\ast\omega}$ such that
\[
c^{-1}\cdot d\cdot \omega_s
\leq 
\phi^\ast\omega
\leq 
c\cdot d\cdot \omega_s.
\]
Let~$\phi^\star\omega=D\cdot \omega_S$, with~$\eps=\begin{pmatrix}
    \eps_0&&\\
    &\ddots&\\
    &&\eps_g
\end{pmatrix}$ be a diagonalisation of~$\omega$ in a hermitian basis for~$\omega_s$. Readily, the only constraint on~$c$ and~$d$ is 
\[
c^{-1}\cdot d \leq \eps_1\qquad \eps_m\leq c\cdot d.
\]

The following interpretation of~$\det(\omega'/\omega)$ and~$\Tr(\omega'/\omega)$ will become handy.
\begin{lemma}\label{lem:psi is psi'} Let~$A$ be an abelian variety and~$\omega, \omega'\in amp(A)$.
    Then
    \begin{equation}\label{eq:identity 1}
    \det(\omega'/\omega)={\omega'}^g/\omega^g={\omega'}^{[g]}/\omega^{[g]}=\deg_{\omega'}(A)/\deg_{\omega}(A)    
    \end{equation}
    and
    \begin{equation}\label{eq:identity 2}
    \Tr(\omega'/\omega)={\omega'}\cdot \omega^{[g-1]}/\omega^{[g]}
    \end{equation}
    Assume~$\omega'=\omega_{[Z]}$ for a divisor~$Z$ on~$A$ associated with a line bundle~$L\to A$ with Chern class~$\omega_{L}=c_1(L)$. Then~$\omega_{L}=\omega_{[Z]}$, and
    \[
    \deg'_\omega{Z}={\omega'}\cdot \omega^{[g-1]}/\omega^{[g]}.
    \]
    and
    \[
    \deg'_{\omega_L}(A)=\det(\omega'/\omega)\cdot \deg'_{\omega}(A).
    \]
    Let~$\phi:A\to A'$ be an isogeny, and assume~$\omega'=\phi^\ast\omega_{A'}$. Then
    \[
    \det(\omega')\cdot \deg_{\omega}(A)=\deg(\phi)\cdot \deg_{\omega_{A'}}(A').
    \]
\end{lemma}
\begin{proof} The identities~\eqref{eq:identity 1} and~\eqref{eq:identity 2} are direct computation in a diagonalisation of~$E:=\omega'/\omega$ in an hermitian basis of~$\omega$. The identity~$\deg_{\omega}(T)=\omega_{T}\cdot \omega^{[g-1]}/\omega^{[g]}$ for~$T=[Z]$ follows by linearity from the case~$T=\eta_W$ for a hyperplane~$W\leq V:=H_1(A;\R)$, in which case it is an immediate computation in a basis adapted to~$W$. The identity~$\omega_{[Z]}=\omega_{L}$...

Let~$[A]$ be the cycle class of~$A$. Then~$\phi_\ast [A]=\deg(\phi)\cdot [A']$. Therefore
Then~
\begin{multline}
\det(\omega')\cdot \deg_{\omega}(A)=\det(\omega')\int_A \omega^g=
\int_A {\omega'}^g\\=
\int_A \phi^\ast \omega_{A'}^g=\int_{\phi_\ast [A]}\omega_{A'}^g=\deg(\phi)\cdot \int_{A'}\omega_{A'}=\deg(\phi)\cdot \deg_{\omega'}(A').
\end{multline}
Multiplying by~$1/g!$, we get~$\det(\omega')\cdot \deg'_{\omega}(A)=\det(\omega')\cdot \deg'_{\omega}(A)$ as well.
\end{proof} 

\subsubsection{}
We recall that the integral classes~$\omega\in NS(A)=\Hod^1(A)$ are exactly the Chern classes~$\omega_L$ of line bundles~$L\to A$, and~$L$ is ample if and only if~$\omega_L\in Amp(A)\cap NS(A)$. Moreover, for every~$\omega\in NS(A)$, there exists a symmetric line bundle, unique up to~$Pic^0(A)[2]\simeq (\Z/2\Z)^{2g}$, such that~$\omega=\omega_L$.
Finally, for every ample~$L\to A$, the line bundle~$L^{\tens 2}$ is globally generated and~$L^{\tens n}$ is very ample whenever~$n\geq 3$.
More generally, for ample~$P,N$, the line bundle~$P\tens N$ is globally generated and~$P\tens N\tens N$ is very ample.

We deduce that
\[
\forall \omega_{N}\geq \omega_P \in Amp(A)\cap NS(A), N\tens P^{\vee}\text{ is ample},
\]
if moreover~$N$ is ample, then~$P^{\vee}\tens N^{\tens2}$ is globally generated and~$P\tens N^{\tens3}$ is very ample.

This implies the following, translated in other terms.
\begin{proposition} Let~$A\hookrightarrow P_{N}$ be a projective embedding associate with the very ample~$\mathcal{N}=\iota^\ast O_{P_N}(1)$. Let~$\mathcal{P}\in NS(A)$ and~$\lambda\in \R_{>0}$ be such that
\[
\omega_\mathcal{P}\leq \lambda \cdot \omega_\mathcal{N}.
\]
Then there exists finitely many sections~$s_1,\ldots,s_M\in ~\Hom(\mathcal{P},\mathcal{N}^{x+1})$ such that for every~$a\in A$, there at least one of~$s_1,\ldots,s_M$ is non zero in a neighburhoos of~$a$.
\end{proposition}
\subsection{} Let~$...$ height of...

\section{Reduction to the geometric part}\label{sec:Main}
 We now address Theorem~\ref{thm:Main}. 

 To be precise, we fix an integral symplectic form~$\psi:\Z^{2g}\times\Z^{2g}\to \Z$, and let~$\mathcal{A}_g$ be the a moduli space of of triples~$(B,Q,\omega)$ where~$B$ is an abelian variety of dimension $g$, and~$Q\in B$ and~$\omega$ is a polarisation on~$B$ of the given type. Correspondingly~$\mathbb{A}_g$ denotes the coarse moduli space of pairs~$(B,\omega)$.

Let~$\Sigma\subseteq \mathcal{A}_g$ denote the hybrid orbit of~$(A,P)$ in~$\mathcal{A}_g$.

\subsection{Reduction to non-Zariski dense Ueno locus}

We recall that the Ueno locus of a subvariety~$X$ of an abelian variety~$A$ is the set of~$x\in X$ such that there exists an abelian subvariety~$0<B\leq A$ such that~$s+B\subseteq X_s$. The Ueno locus of 
of a subvariety~$\mathcal{X}$ of an abelian scheme~$\mathcal{A}\to S$ is the union of the Ueno locus of the fibres. By~\cite[Théorème 1.2]{McQ:CRAS} The Ueno locus of~$\mathcal{X}$ is a closed subvariety~$Z(X)\subseteq X$.

\begin{lemma} Let~$\mathcal{X}\subseteq \mathcal{A}_g$ be an irreducible subvariety let~$W$ be the image of~$\mathcal{X}$ and let~$\eta_W$ be a generic point of~$W$ and~$\ol{\eta_W}$ be a geometric point above~$\eta_W$. The following are equivalent
\begin{itemize}
    \item the Ueno locus of~$\mathcal{X}$ is~$\mathcal{X}$
    \item the Ueno locus of~$X=\mathcal{X}_{\eta_W}$ is~$X$
    \item the Ueno locus of~$X_{\ol{\C(W)}}=\mathcal{X}_{\ol{\eta_W}}$ is~$X_{\ol{\C(W)}}$.
\end{itemize}

If~$X$ is geometrically irreducible, this is equivalent to
\begin{itemize}
    \item the stabiliser~$B=Stab_A(X)$ of~$X$, with respect to the translation action of~$A$, is positive dimensional.
\end{itemize}

If furthermore~$\End_{\C(W)}(A_{\eta_W})=\End_{\ol{\C(W)}}(A_{\ol{\eta_W}})$ , this is equivalent
\begin{itemize}
    \item the fibre-wise stabiliser~$Stab_{\mathcal{A}_g}(X)$ of~$\mathcal{X}$ contains a non zero abelian subscheme~$\mathcal{B}\to W$ of~$\mathcal{A}_g|_W$.
\end{itemize}
[TODO]
\end{lemma}
\begin{proof}

As the Ueno locus~$Z(\mathcal{X})$ is an algebraic subvariety and since~$\mathcal{X}$ is irreducible, we have~$Z(\mathcal{X})= \mathcal{X}$ if and only if~$Z(\mathcal{X})$ contains a generic point of~$\mathcal{X}$. Note that the generic point of~$\mathcal{X}$ is contained in the generic fibre~$X$ of~$\mathcal{X}$ above the generic point of the image~$W$ of~$Z(\mathcal{X})$ in~$\mathbb{A}_g$. We deduce the equivalence of the first two properties.

Morevoer any generic point of any geometric component of~$X$ maps to the generic point of~$X$. We deduce the equivalence with the third property.

The equivalence with the fourth property is \cite[Lemme 1.3]{McQ:CRAS}.

The assumption~$\End_{\C(W)}(A_{\eta_W})=\End_{\ol{\C(W)}}(A_{\ol{\eta_W}})$ guarantees that
\begin{itemize}
      \item any subvariety of~$A_{\ol{\eta_W}}$ is~$\C(W)$-rational,
      \item and extends uniquely an abelian subscheme~$\mathcal{B}\leq \mathcal{A}_g|_W$ with fibre~$B=\mathcal{B}_{\eta_W}$ above~$B$. 
  \end{itemize}

\end{proof}

Let~$\mathcal{X}$ be an irreducible subvariety such that~$\ol{\mathcal{X}\cap\Sigma}^{Zar}=\mathcal{X}$, let~$W$ be the image of~$\mathcal{X}$ in~$\mathbb{A}$, let~$\eta_W=Spec(\C(W))$ be the generic point of~$W$ and let~$X=\mathcal{X}_{\eta_W}$ be the generic fibre of~$\mathcal{X}$. After passing to a finite cover of~$\mathbb{A}'\to\mathbb{A}$ and substituting~$\mathcal{X}$ with an irreducible component~$\mathcal{X}'$ of
\[
\mathcal{X}\times_{\mathbb{A}}\mathbb{A}'\subseteq\mathcal{A}':=\mathcal{A}\times_\mathbb{A}\mathbb{A}'\] 
and~$\Sigma$ with its inverse image in~$\mathcal{A}'$, we may assume that:~$X$ is geometrically irreducible and~$\End_{\C(W)}(A_{\eta_W})=\End_{\ol{\C(W)}}(A_{\ol{\eta_W}})$.

Let~$B:=Stab_{A_{\eta_W}}(X)^0$ and~$\mathcal{B}=\ol{B}^{Zar}
\leq \mathcal{A}|_W$ be the corresponding abelian subscheme.
Let~$\pi\in \End(A_{\eta_W})$ be such that~$\ker(\pi)^0=B$ and let~$n=[\ker(\pi)^0:B]$. We extend~$\pi$ to an endomorphism~$\pi\in \End(\mathcal{A}|_W\to W)$. Then~$X$ is an irreducible component of~$\pi^{-1}(\pi(X))$, and it is enough to prove that~$\pi(X)$ is weakly special subvariety of~$A_{\eta_W}$ contiaining a constant/uptotorsion point.

We observe that~$Stab(\pi(X))^0=\{0\}$. As~$\pi(X)$ is irreducible, this implies
\[
Z(\pi(X))\neq \pi(X).
\]
We note that~$\pi(\mathcal{X}\cap \Sigma)\subseteq \pi(X)\cap \Sigma$. Recall that~$\mathcal{X}\cap \Sigma\subseteq \mathcal{X}$ is Zariski-dense and~$\mathcal{X}$ is irreducible. Therefore~$\pi(\mathcal{X}\cap \Sigma)\subseteq \pi(\mathcal{X})$ is Zariski-dense subset and~
$\pi(\mathcal{X})$ is irreducible.

\begin{proposition}\label{prop:reduction to pi X}
 Let~$\mathcal{X}\subseteq \mathcal{A}$ be an irreducible subvariety, let~$\pi\in \End(\mathcal{A})$, and let~$\mathcal{X}\subseteq \mathcal{X}\subseteq \pi^{-1}(\pi(\mathcal{X}))$ be an irreducible component.

If~$\pi(\mathcal{X})$ is weakly special, then~$\mathcal{X}$ is weakly special. 

If~$\ol{\mathcal{X}\cap \Sigma}^{Zar}=\mathcal{X}$, then~~$\ol{\pi(\mathcal{X})\cap \Sigma}^{Zar}=\pi(\mathcal{X})$.
\end{proposition}
\begin{proof}
    It follows from the definition that~$\pi(\Sigma)\subseteq \Sigma$. We deduce the second conclusion.

    Since~$\mathcal{X}$ and~$\mathcal{X}'$ have the same image in~$\mathbb{A}$, the property~\eqref{def:wspecial1} of Definition~\ref{def:wspecial} holds true for~$\mathcal{X}$ if and only if it holds true for~$\mathcal{X}'$.

    We can check the property~\eqref{def:wspecial2} of Definition~\ref{def:wspecial} on the generic fibres. Since the inverse image of a coset~$a+B\subseteq A_{\eta_W}$ is a union of cosets, the property~\eqref{def:wspecial2} of Definition~\ref{def:wspecial} holds true for~$\mathcal{X}$ whenever it holds true for~$\mathcal{X}'$.

    We assume property~\eqref{def:wspecial2} for~$\mathcal{X}'$ and therefore for~$\mathcal{X}$.Let~$A\leq \mathcal{A}$ be the maximal constant abelian subscheme. Then~$\pi^{-1}(A)\leq A+\ker(\pi)$. It follows that property~\eqref{def:wspecial3} of Definition~\ref{def:wspecial} holds true for~$\mathcal{X}$ whenever it holds true for~$\mathcal{X}'$.

    Proposition~\ref{prop:reduction to pi X} follows.
\end{proof}

It is thus enough to prove the following.
We recall the property~\eqref{def:wspecial1} of Definition~\ref{def:wspecial} follows from~\cite{RY:Hybrid1}.
\begin{theorem}\label{thm:not Ueno implies finite}
    Let~$\mathcal{X}\subseteq \mathcal{A}_g$ be an irreducible subvariety such that~$Z(\mathcal{X})\neq \mathcal{X}=\ol{\mathcal{X}\cap \Sigma}^{Zar}$.
    and let~$\mathcal{U}$ be its Ueno locus. 
    
    Then~$X=\{x\}$ with~$x \in A_{\eta_W}$ a point defined over~$\C$.

    In particular
    \[
    \mathcal{X}\to W
    \]
    is a finite morphism, and
    \[
    X\subseteq A_{\eta_W}\cap \Sigma?
    \]
\end{theorem}


\subsection{}
Let~$\mathcal{X}$ be as in Theorem~\ref{thm:not Ueno implies finite}. There is a sequence~$x_n=(A_{s_n},Q_n,\omega_{s_n})\in\mathcal{X}\cap$ which is Zariski generic in~$\mathcal{X}$. Therefore its image~$s_n$ in~$\mathbb{A}_g$ is generic in~$W$. Since~$\mathcal{X}\neq \mathcal{X}$, we have, after removing finitely many terms,
\[
\forall i\geq 0, x_i\in\mathcal{X}\smallsetminus Z(\mathcal{X}).
\]
We consider the smallest special subvariety containing~$S$. Then~$W$ contains a geometric Hodge generic point of~$S$.

\subsection{}
We define~$B_n:=B_{s_n}$. Let~$A'_n:=\Hom(A,B_n)\cdot A$. It is the sum of the isotypic subvarieties associated with simple factors of~$A$. Let~$C'_n\leq B_n$ be a supplementary abelian subvariety. It the sum of the other isotypic subvarieties. 

Since the image of~$\Sigma$ in~$\mathbb{\A}$ is the hybrid orbit of~$A$, these~$C'_n$ are CM abelian varieties.

We consider the height function defined in~\cite{RY:Hybrid1}, or the height function of~\cite{RY:LMS}, on the hybrid orbit of~$A$ and denote by~$\Delta(s_n)\in\Z_{\geq1}$ the height of~$s_n$. We also denote by~$\Delta_{PEL}(s_n)$ the Discriminant of~$\End_{\C}(A)$. We refer to~\cite{RY:New} for explicit definitions and useful properties.

Mixed Shimura varieties have canonical models over number fields. For~$\mathcal{A}_g$, this is the natural coarse moduli space over~$\Q$.

By~\cite{RY:LMS}, for any finitely generated field~$K/\Q$ such that~$s_0\in \mathbb{A}_g(\ol{K})$ we have
\[
[\Q(s):\Q]\succcurlyeq \Delta(A_s).
\]
For the interested reader, this Large Galois degree bound is in principle semi-effective on isogeny classes, depending only on a finite index in the integral Tate conjecture for the Galois representation of~$Gal(\ol{K}/K)$ on the $\wh{\Z}$-Tate module~$\wh{T}(B_0)\simeq\Hom(\Q/\Z,B_0(\ol{K}_{tors})$. For the full hybrid orbit, it depends on effecitivy for the Galois bounds derived from~\cite{BSY}-\cite{AOFinal}. In~$\mathbb{A}_g$ the latter directly depends on results on the averaged Colmez conjecture.

We let~$\Delta:\tilde{\Sigma?}\Sigma\to \Z_{\geq 1}$ be the height defined in~\S?. We deduce the following from Theorem~\ref{thm:NTheights bounds}, proved in \S\ref{sec:Vojta method}.
\begin{theorem} As~$x=(A_s,Q,\omega_s)$ ranges through~$\Sigma\cap(\mathcal{X}\smallsetminus Z(\mathcal{X}))$,
We have
\[
\Delta(x)\Delta(\wt{x}?)\preccurlyeq [\Q(s):\Q] \leq [\Q(x):\Q]
\]
\end{theorem}
\begin{proof}
    
\end{proof}

\subsection{} We now set up the Pila-Zannier strategy.

We choose a finitely generated extension~$K/\Q$ such that~$A$ is defined over~$K$, and~$P\in A(K)$ and~$\mathcal{X}$ is defined over~$K$. We observe that~$\Sigma\subseteq \mathcal{A}_g(\ol{K})$ is sta
ble under the action of~$Gal(\ol{K}/K)$. In particular, 
for every~$\sigma\in Gal(\ol{K}/K)$.
Therefore
\[
\Sigma\cap (\mathcal{X}\smallsetminus U)
\]
is a~$Gal(\ol{K}/K)$ stable subset contained in~$\mathcal{X}(\ol{K})$.

We note the trivial bound
\[
[K(x):K]\geq [K(s):K].
\]
We recall that
\[
\Delta(A_s)=\Delta(A_{\sigma(s)}).
\]
We now assume~$K$ is a number field. We denote by
\[
\hNT_{A_s}:A_s(\ol{K})\to \R_{\geq 0}
\]
the Néron-Tate height induced by the polarisation~$\omega$ (mod uniform O(1)? Or embedd?).
We recall that for~$(A_s,Q,\omega_s)\in\mathcal{A}_g(\ol{\Q})$
\[
\hNT_{A_{\sigma(s)}}(\sigma(Q))=
\hNT_{A_{s}}(Q).
\]

Combining above equalities and Theorem~\ref{thm:NTheights bounds}, we see that
\begin{proposition}
    As~$x$ ranges through~$\Sigma\cap \mathcal{X}\smallsetminus U$,
\[
\Gal(\ol{\Q}/K)\cdot x
\]
is a subset of~$\mathcal{X}\smallsetminus  U$ of cardinality 
\[
[K(s):K]\succcurlyeq \Delta(A_s)
\]
of points such that
\[
\Delta(A_{\sigma(s)}) = \Delta(A_s)
\]
and such that
\[
\hNT_{A_s}(\sigma(x))=
\hNT_{A_s}(x) \preccurlyeq \Delta(A_s)\preccurlyeq [K(s):K].
\]
\end{proposition}
\subsubsection{Uniformisation}
We choose a polarisation~$\omega$ on~$A$, let~$g'=g\dim(A)$ consider the moduli point~$(A^g,\omega^{\boxplus g}) \in \mathcal{A}_{g'}$, the corresponding universal abelian variety, with implicit polarisation type the type of~$\omega^{\boxplus g}$.

We study 
\[
\mathcal{W}= \{(A^g,\omega^{\boxplus g})\} \times \mathcal{A}_g\subseteq \mathcal{A}_{g'}\times \mathcal{A}_g
\]

We can uniformise
\[
\Gamma\backslash \C^g\times \mathfrak{H}_g\to \mathcal{A}_g,
\]
where~$\mathfrak{H}_{g'}$ is Siegel half-space, 
and~$G:=GSp(\psi)$ is the~$\Q$-algebraic group associated with the implicit polarisation type, and~$P=G\ltimes V$ and~$\Gamma$ is the corresponding natural arithmetic subgroup~$G(\Z)\ltimes \Lambda$.

We refer to~\cite{VdD} \cite{Pila:Book} for the notion of o-minimality. We use the o-minimal structure~$\R_{an,\exp}$ or any structure for which the following holds true. Definability will be understood with respect to this o-minimal structure. 
\begin{theorem}[\cite{BBKT:24}
\cite{PS:13}]
For any semialgebraic Siegel set~$\mathcal{S}\subseteq \mathfrak{H}_g$, and any parallepiped~$\Omega\subseteq \C^g$, the map
\[
\pi|_{\Omega\times \mathcal{S}} \to \mathcal{A}_g
\]
is definable in~$\R_{an,exp}?$.
\end{theorem}
We recall that, since~$\mathcal{A}_g$ is a quasi-projective variety, the notion of definable subsets of~$\mathcal{A}_g$ is unambiguous.

We uniformise correspondingly
\[
\Gamma\times \Gamma'\backslash \C^{g'}\times \mathfrak{H}_{g'}\times \C^g\times\mathfrak{H}_g\to \mathcal{A}_g.
\]

Let~$S$ be the smallest special subvariety of~$\mathbb{A}_{g'}$ passing through the moduli point~$\{A^g\}$. 

Homogeneous parametrisation of (mordellic part) of mixed hybrid orbit and height functions?

\begin{lemma} For~$z \in \Omega\times \mathfrak{S} \cap ?(\Q)^+$ with image~$x\in \Sigma$ and image~$s$ in~$\mathbb{A}_g$, we have
\[
H_f(z) ?vs? \hNT(x)+\Delta(A_s). 
\]
\end{lemma}
\begin{proof}
    ...
\end{proof}

\subsubsection{Functional transcendance}

We use the following. See~\cite{GaoKl:MathAnn23} for the state of the art.
\begin{theorem}[{Ax-Lindemann-Weierstrass for~$\mathcal{A}_g$ \cite[Th. 3.1.4]{Gao:PhD}
\cite{Gao:Crelle2015}}]
    For every subvariety~$\mathcal{X}\subseteq \mathcal{A}$, and every positive dimensional semialgebraic~$A\subseteq \Omega\times \mathfrak{\Sigma}$ such that
    \[
    \pi(A)\subseteq \mathcal{X},
    \]
    we have~$\ol{\pi(A)}^{Zar}\subseteq U$.???
    Actually~$\ol{\pi(A)}^{Zar}$ is a finite union of weakly special.
\end{theorem}

\section{Gao's Geometric part of the mixed André-Oort conjecture}

In order to spare the reader the language of mixed Shimura data, we reformulate Gao's results~\cite{Gao:panorama} in our context.

Let~$\mathfrak{X}\subseteq \mathcal{A}_g$ be an irreducible subvariety. Let~$Z(\mathcal{X})\subseteq \mathcal{X}$ be the Ueno-Kawamata locus of~$\mathcal{X}$, and let~$\mathfrak{W}(\mathcal{X})$ be the union of positive dimensional weakly special subvarieties contained in~$\mathcal{X}$.

Let~$W\subseteq \mathbb{A}_g$ be the image of~$\mathcal{X}$ and let~$S\subseteq \mathbb{A}_g$ be the smallest special subvariety containing~$W$. Let~$\ol{\eta}\in W$ be a geometric generic point. Then~$\ol{\eta}$ is Hodge generic in~$S$. Let~$A:=\mathcal{A}_\ol{\eta}$ be the abelian variety above~$\ol{\eta}$, and~$MT(A)$ be its Mumford-Tate group.

We can factor
\(
MT(A)^{ad}=\prod M_i
\)
into a product of~$\Q$-simple algebraic groups, and there is correspondingly a factorisation
\[
S =\prod_i S_i 
\]
(up to passing through the finite map~$S\to S^{ad}$, which we ignore) into irreducible Shimura varieties.

Let~$X:=\mathcal{X}_{\ol{\eta}}$ and let~$B\leq A$ be the smallest abelian subvariety such that~$[N!](X)\subseteq B$ for~$N\gg0$. We denote by~$\mathcal{B}\leq \mathcal{A}_g|_S$ the abelian subscheme over~$S$ with fibre~$\mathcal{B}|_{\ol{\eta}}=B$ (up to passing to a finite level cover of~$S$, which we ignore).

We consider the factorisation
\[
S=S'\times S''
\]
corresponding to~$MT(A)^{ad}=MT(B)^{ad}\times M''$. It corresponds a factorisation
\[
\mathcal{B}=\mathcal{B}'\times S''
\]
with~$\mathcal{B}'\to S'$ a natural abelian scheme (corresponding to the representation~$MT(B) \to GL(H_1(B;\Q))$).

There exists a maximal factorisation
\[
S''=T\times T'
\]
such that
\[
\mathcal{X}=\mathcal{X}'\times T'
\]
with~$\mathcal{X}'\subseteq \mathcal{B}'\times T$.

We can now reformulate~\cite{Gao:panorama}.

\begin{theorem}[Gao]
If~$\mathcal{X}=\mathfrak{W}(\mathcal{X})$, then at least one of the following holds true
\begin{enumerate}
    \item we have~$\mathcal{X}=Z(\mathcal{X})$
    \item or else~$\dim(T')>0$.
\end{enumerate}
\end{theorem}
\subsection{}
We will now prove Theorem~\ref{thm:Main} by induction on~$\dim(\mathcal{X})$ assuming that for irreducible subvarieties~$\mathcal{X}'\mathcal{A}_{g'}$ for any~$g'$?,  
\[
\ol{\mathcal{X}'\cap \Sigma}^{Zar} = \mathcal{X}'\Rightarrow \mathcal{X}'=\mathfrak{W}(\mathcal{X}).
\]

Let~$D=Stab_A(X)^0$. There exists~$\pi\in \End(A)$ such that~$D=\ker(\pi)^0$. One can check that~$X$ is an irreducible component of~$\stackrel{-1}{\pi}(\pi(X))$. Possibly passing to a congruence cover of~$S$, we can extend~$\pi$ into an endomorphism of abelian schemes~$\mathcal{A}_g|_S\to \mathcal{A}_g|_S$.

By definition of~$\Sigma$ we have~$\pi(\Sigma\cap \mathcal{A}_g|_S)\subseteq \Sigma\cap \mathcal{A}_g|_S$. 

Therefore, with~$\mathcal{X}':=\pi(\mathcal{X})$,
\begin{equation}\label{eq:X' assumption}
    \mathcal{X}'\supseteq \ol{\mathcal{X}'\cap \Sigma}^{Zar}\supseteq \ol{\pi(\mathcal{X}\cap \Sigma)}^{Zar}=
\pi(\ol{\mathcal{X}\cap \Sigma}^{Zar})=
\pi(\mathcal{X})=\mathcal{X}'.
\end{equation}

Assume~$\mathcal{X}=Z(\mathcal{X})$. Since~$Z(\mathcal{X})$ is Zariski closed, we have~$Z(X)=X$, and by~\cite[Lemme 1.3]{McQ:CRAS}, we have~$\dim(D)>0$. We deduce that~$\dim(\pi(X))<\dim(X)$, and that~$\dim(\mathcal{X}')<\dim(\mathcal{X})$. By the induction hypothesis, we apply Theorem~\ref{thm:Main} to~$\mathcal{X}'$. The assumption of Theorem~\ref{thm:Main} holds true for~$\mathcal{X}'$ holds true by~\eqref{eq:X' assumption}. Therefore~$\mathcal{X}'$ is weakly special. We deduce that~$\mathcal{X}$ is weakly special.

Assume~$\dim(T')>0$. By definition we have
\[
\Sigma \cap \mathcal{B}
=
(\Sigma \cap \mathcal{B}')
\times 
(\Sigma \cap S''),
\]
where~$\Sigma \cap S''$ is the hybrid orbit of~$A$ in the sense of~\cite{RY:LMSLNS} \cite{RY:LMSLNS}. We also have \cite{RY:LMSLNS}
\[
\Sigma \cap S''=(\Sigma \cap T) \times (\Sigma \cap T').
\]
We deduce
\[
(\mathcal{X}\cap \Sigma)
=
(\mathcal{X}'\cap \Sigma)
\times 
(T'\cap \Sigma).
\]
In particular~$
(T'\cap \Sigma)\neq \emptyset$.
By the previous section we get~$\ol{T'\cap \Sigma}^{Zar}=T'$.

We deduce
\[
(\mathcal{X}\cap \Sigma)
=
(\mathcal{X}'\cap \Sigma)
\times T',
\]
and
\[
\ol{\mathcal{X}'\cap \Sigma}=\mathcal{X}'.
\]

Fix~$t'\in T'\cap \Sigma$ and identify~$\mathcal{X}'$ with~$\mathcal{X}'\times\{t'\}\subseteq \mathcal{B}\subseteq \mathcal{A_g}$. It identifies
\[
(\mathcal{X}'\cap \Sigma)\times\{t'\}
=
(\mathcal{X}'\cap \times\{t'\}) \cap \Sigma.
\]
(REDO)

We can thus apply Theorem~\ref{thm:Main} by induction to~$\mathcal{X}'$. Again,~$\mathcal{X}'$ is weakly special and we deduce that~$\mathcal{X}$ is weakly special. This proves Theorem~\ref{thm:Main}, and Conjecture~\ref{conj:MHCAg}. 

\printbibliography 

@article {Faltings:91,
    AUTHOR = {Faltings, Gerd},
     TITLE = {Diophantine approximation on abelian varieties},
   JOURNAL = {Ann. of Math. (2)},
  FJOURNAL = {Annals of Mathematics. Second Series},
    VOLUME = {133},
      YEAR = {1991},
    NUMBER = {3},
     PAGES = {549--576},
      ISSN = {0003-486X,1939-8980},
   MRCLASS = {11G10 (11J99)},
  MRNUMBER = {1109353},
MRREVIEWER = {Joseph\ H.\ Silverman},
       DOI = {10.2307/2944319},
       URL = {https://doi.org/10.2307/2944319},
}

@incollection {Faltings91:general,
    AUTHOR = {Faltings, Gerd},
     TITLE = {The general case of {S}. {L}ang's conjecture},
 BOOKTITLE = {Barsotti {S}ymposium in {A}lgebraic {G}eometry ({A}bano
              {T}erme, 1991)},
    SERIES = {Perspect. Math.},
    VOLUME = {15},
     PAGES = {175--182},
 PUBLISHER = {Academic Press, San Diego, CA},
      YEAR = {1994},
      ISBN = {0-12-197270-4},
   MRCLASS = {11G10 (14G05 14K99)},
  MRNUMBER = {1307396},
MRREVIEWER = {Juan-Carlos\ Naranjo},
}

@incollection {PinkC05,
    AUTHOR = {Pink, Richard},
     TITLE = {A combination of the conjectures of {M}ordell-{L}ang and
              {A}ndr\'e-{O}ort},
 BOOKTITLE = {Geometric methods in algebra and number theory},
    SERIES = {Progr. Math.},
    VOLUME = {235},
     PAGES = {251--282},
 PUBLISHER = {Birkh\"auser Boston, Boston, MA},
      YEAR = {2005},
      ISBN = {0-8176-4349-4},
   MRCLASS = {11G10 (11G18 14G35)},
  MRNUMBER = {2166087},
MRREVIEWER = {Mihran\ Papikian},
       DOI = {10.1007/0-8176-4417-2\_11},
       URL = {https://doi.org/10.1007/0-8176-4417-2_11},
}

@article {McQ95:Inventiones,
    AUTHOR = {McQuillan, Michael},
     TITLE = {Division points on semi-abelian varieties},
   JOURNAL = {Invent. Math.},
  FJOURNAL = {Inventiones Mathematicae},
    VOLUME = {120},
      YEAR = {1995},
    NUMBER = {1},
     PAGES = {143--159},
      ISSN = {0020-9910,1432-1297},
   MRCLASS = {14G05 (14K05)},
  MRNUMBER = {1323985},
MRREVIEWER = {Alexandru\ Buium},
       DOI = {10.1007/BF01241125},
       URL = {https://doi.org/10.1007/BF01241125},
}

@book {Pila:Book,
    AUTHOR = {Pila, Jonathan},
     TITLE = {Point-counting and the {Z}ilber-{P}ink conjecture},
    SERIES = {Cambridge Tracts in Mathematics},
    VOLUME = {228},
 PUBLISHER = {Cambridge University Press, Cambridge},
      YEAR = {2022},
     PAGES = {x+254},
      ISBN = {978-1-009-17032-1},
   MRCLASS = {11U09 (11-02 11D45 11G35)},
  MRNUMBER = {4420059},
MRREVIEWER = {Ricardo\ Bianconi},
       DOI = {10.1017/9781009170314},
       URL = {https://doi.org/10.1017/9781009170314},
}

@article {Vojta96:Inventiones,
    AUTHOR = {Vojta, Paul},
     TITLE = {Integral points on subvarieties of semiabelian varieties. {I}},
   JOURNAL = {Invent. Math.},
  FJOURNAL = {Inventiones Mathematicae},
    VOLUME = {126},
      YEAR = {1996},
    NUMBER = {1},
     PAGES = {133--181},
      ISSN = {0020-9910,1432-1297},
   MRCLASS = {14G05 (11G10)},
  MRNUMBER = {1408559},
MRREVIEWER = {Alexandru\ Buium},
       DOI = {10.1007/s002220050092},
       URL = {https://doi.org/10.1007/s002220050092},
}

@article {RY:IHÉS,
    AUTHOR = {Richard, Rodolphe and Yafaev, Andrei},
     TITLE = {Generalised {A}ndr\'e-{P}ink-{Z}annier conjecture for
              {S}himura varieties of {A}belian type},
   JOURNAL = {Publ. Math. Inst. Hautes \'Etudes Sci.},
  FJOURNAL = {Publications Math\'ematiques. Institut de Hautes \'Etudes
              Scientifiques},
    VOLUME = {141},
      YEAR = {2025},
     PAGES = {249--331},
      ISSN = {0073-8301,1618-1913},
   MRCLASS = {11G18 (14G05 14G35)},
  MRNUMBER = {4916236},
MRREVIEWER = {H.\ Lange},
       DOI = {10.1007/s10240-025-00154-4},
       URL = {https://doi.org/10.1007/s10240-025-00154-4},
}

@article {RY:IHÉS-CRAS,
    AUTHOR = {Richard, Rodolphe and Yafaev, Andrei},
     TITLE = {Generalised {A}ndr\'e-{P}ink-{Z}annier conjecture for
              {S}himura varieties of abelian type},
   JOURNAL = {C. R. Math. Acad. Sci. Paris},
  FJOURNAL = {Comptes Rendus Math\'ematique. Acad\'emie des Sciences. Paris},
    VOLUME = {363},
      YEAR = {2025},
     PAGES = {873--878},
      ISSN = {1631-073X,1778-3569},
   MRCLASS = {11G18 (03C64 11F80 11G50 14G35 20G35)},
  MRNUMBER = {4934572},
       DOI = {10.5802/crmath.751},
       URL = {https://doi.org/10.5802/crmath.751},
}

@article {RY:Compositio,
    AUTHOR = {Richard, Rodolphe and Yafaev, Andrei},
     TITLE = {Height functions on {H}ecke orbits and the generalised
              {A}ndr\'e-{P}ink-{Z}annier conjecture},
   JOURNAL = {Compos. Math.},
  FJOURNAL = {Compositio Mathematica},
    VOLUME = {160},
      YEAR = {2024},
    NUMBER = {11},
     PAGES = {2531--2584},
      ISSN = {0010-437X,1570-5846},
   MRCLASS = {11F80 (03C64 11G18 11G50 14G35 20G35)},
  MRNUMBER = {4827751},
MRREVIEWER = {G.\ K.\ Sankaran},
       DOI = {10.1112/S0010437X2400722X},
       URL = {https://doi.org/10.1112/S0010437X2400722X},
}

@article {RY:Compositio-CRAS,
    AUTHOR = {Richard, Rodolphe and Yafaev, Andrei},
     TITLE = {On the generalised {A}ndr\'e-{P}ink-{Z}annier conjecture},
   JOURNAL = {C. R. Math. Acad. Sci. Paris},
  FJOURNAL = {Comptes Rendus Math\'ematique. Acad\'emie des Sciences. Paris},
    VOLUME = {361},
      YEAR = {2023},
     PAGES = {1717--1722},
      ISSN = {1631-073X,1778-3569},
   MRCLASS = {11G18 (03C64 11F80 11G50 14G35 14L30 15A16)},
  MRNUMBER = {4683347},
MRREVIEWER = {Yifan\ Yang},
       DOI = {10.5802/crmath.491},
       URL = {https://doi.org/10.5802/crmath.491},
}

@misc{AOFinal,
Author = {Jonathan Pila and Ananth N. Shankar and Jacob Tsimerman and Hélène Esnault and Michael Groechenig},
Title = {Canonical Heights on Shimura Varieties and the André-Oort Conjecture},
Year = {2021},
Eprint = {arXiv:2109.08788},
}

@article {BSY,
    AUTHOR = {Binyamini, Gal and Schmidt, Harry and Yafaev, Andrei},
     TITLE = {Lower bounds for {G}alois orbits of special points on
              {S}himura varieties: a point-counting approach},
   JOURNAL = {Math. Ann.},
  FJOURNAL = {Mathematische Annalen},
    VOLUME = {385},
      YEAR = {2023},
    NUMBER = {1-2},
     PAGES = {961--973},
      ISSN = {0025-5831,1432-1807},
   MRCLASS = {11G18 (11G50 14G35)},
  MRNUMBER = {4542738},
MRREVIEWER = {Adrian\ Barquero-Sanchez},
       DOI = {10.1007/s00208-021-02309-0},
       URL = {https://doi.org/10.1007/s00208-021-02309-0},
}

@incollection {RY:LMSLNS,
    AUTHOR = {Richard, Rodolphe and Yafaev, Andrei},
     TITLE = {A common generalisation of the {A}ndr\'e-{O}ort and
              {A}ndre-{P}ink-{Z}annier conjectures},
 BOOKTITLE = {Moduli, motives and bundles---new trends in algebraic
              geometry},
    SERIES = {London Math. Soc. Lecture Note Ser.},
    VOLUME = {499},
     PAGES = {447--468},
 PUBLISHER = {Cambridge Univ. Press, Cambridge},
      YEAR = {2026},
      ISBN = {978-1-009-49719-0},
   MRCLASS = {14G05 (11G18 11G35 14G35)},
  MRNUMBER = {5101987},
}

@article {RY:LMS,
    AUTHOR = {Richard, Rodolphe and Yafaev, Andrei},
     TITLE = {Heights on `hybrid orbits' in {S}himura varieties},
   JOURNAL = {Proc. Lond. Math. Soc. (3)},
  FJOURNAL = {Proceedings of the London Mathematical Society. Third Series},
    VOLUME = {133},
      YEAR = {2026},
    NUMBER = {2},
     PAGES = {Paper No. e70186, 43},
      ISSN = {0024-6115,1460-244X},
   MRCLASS = {11G18 (11F80 11G50 14G35 20G35)},
  MRNUMBER = {5110241},
       DOI = {10.1112/plms.70186},
       URL = {https://doi.org/10.1112/plms.70186},
}

@article {Gao:CRAS,
    AUTHOR = {Gao, Ziyang},
     TITLE = {About the mixed {A}ndr\'e-{O}ort conjecture: reduction to a
              lower bound for the pure case},
   JOURNAL = {C. R. Math. Acad. Sci. Paris},
  FJOURNAL = {Comptes Rendus Math\'ematique. Acad\'emie des Sciences. Paris},
    VOLUME = {354},
      YEAR = {2016},
    NUMBER = {7},
     PAGES = {659--663},
      ISSN = {1631-073X,1778-3569},
   MRCLASS = {11G18 (14G35)},
  MRNUMBER = {3508560},
MRREVIEWER = {Ahmad\ El-Guindy},
       DOI = {10.1016/j.crma.2016.01.024},
       URL = {https://doi.org/10.1016/j.crma.2016.01.024},
}

@article {McQ:CRAS,
    AUTHOR = {McQuillan, Michael},
     TITLE = {Quelques compl\'ements \`a{} une d\'emonstration de
              {F}altings},
   JOURNAL = {C. R. Acad. Sci. Paris S\'er. I Math.},
  FJOURNAL = {Comptes Rendus de l'Acad\'emie des Sciences. S\'erie I.
              Math\'ematique},
    VOLUME = {319},
      YEAR = {1994},
    NUMBER = {7},
     PAGES = {649--652},
      ISSN = {0764-4442},
   MRCLASS = {11G35 (11G10 14K05)},
  MRNUMBER = {1300063},
MRREVIEWER = {Alexandru\ Buium},
}

@article {Rémond:2000,
    AUTHOR = {R\'emond, Ga\"el},
     TITLE = {In\'egalit\'e{} de {V}ojta en dimension sup\'erieure},
   JOURNAL = {Ann. Scuola Norm. Sup. Pisa Cl. Sci. (4)},
  FJOURNAL = {Annali della Scuola Normale Superiore di Pisa. Classe di
              Scienze. Serie IV},
    VOLUME = {29},
      YEAR = {2000},
    NUMBER = {1},
     PAGES = {101--151},
      ISSN = {0391-173X,2036-2145},
   MRCLASS = {11J95 (11G10 11G50 14G05 14K15)},
  MRNUMBER = {1765539},
MRREVIEWER = {Carlo\ Gasbarri},
       URL = {http://www.numdam.org/item?id=ASNSP_2000_4_29_1_101_0},
}

@article {Dill:20,
    AUTHOR = {Dill, Gabriel A.},
     TITLE = {Unlikely intersections with isogeny orbits in a product of
              elliptic schemes},
   JOURNAL = {Math. Ann.},
  FJOURNAL = {Mathematische Annalen},
    VOLUME = {377},
      YEAR = {2020},
    NUMBER = {3-4},
     PAGES = {1509--1545},
      ISSN = {0025-5831,1432-1807},
   MRCLASS = {11G18 (11G50 14G40 14K02)},
  MRNUMBER = {4126900},
MRREVIEWER = {\'Eric\ Gaudron},
       DOI = {10.1007/s00208-020-02024-2},
       URL = {https://doi.org/10.1007/s00208-020-02024-2},
}

@article {Gao:APZ,
    AUTHOR = {Gao, Ziyang},
     TITLE = {A special point problem of {A}ndr\'e-{P}ink-{Z}annier in the
              universal family of {A}belian varieties},
   JOURNAL = {Ann. Sc. Norm. Super. Pisa Cl. Sci. (5)},
  FJOURNAL = {Annali della Scuola Normale Superiore di Pisa. Classe di
              Scienze. Serie V},
    VOLUME = {17},
      YEAR = {2017},
    NUMBER = {1},
     PAGES = {231--266},
      ISSN = {0391-173X,2036-2145},
   MRCLASS = {11G18 (03C64 14G35)},
  MRNUMBER = {3676047},
MRREVIEWER = {Min\ Ho\ Lee},
}

@book{Demailly,
  author    = {Demailly, Jean-Pierre},
  title     = {Complex Analytic and Differential Geometry},
  publisher = {Universit{\'e} de Grenoble I, Institut Fourier},
  address   = {38402 Saint-Martin-d'H{\`e}res, France},
  year      = {2012},
  note      = {OpenContent book, version of June 21, 2012 (originally typeset in 1997)},
  url       = {https://www-fourier.univ-grenoble-alpes.fr/~demailly/manuscripts/agbook.pdf}
}

@book {BL:CAV,
    AUTHOR = {Birkenhake, Christina and Lange, Herbert},
     TITLE = {Complex abelian varieties},
    SERIES = {Grundlehren der mathematischen Wissenschaften [Fundamental
              Principles of Mathematical Sciences]},
    VOLUME = {302},
   EDITION = {Second},
 PUBLISHER = {Springer-Verlag, Berlin},
      YEAR = {2004},
     PAGES = {xii+635},
      ISBN = {3-540-20488-1},
   MRCLASS = {14-02 (14H37 14Kxx 32G20)},
  MRNUMBER = {2062673},
MRREVIEWER = {Fumio\ Hazama},
       DOI = {10.1007/978-3-662-06307-1},
       URL = {https://doi.org/10.1007/978-3-662-06307-1},
}

@book {Mu:AV,
    AUTHOR = {Mumford, David},
     TITLE = {Abelian varieties},
    SERIES = {Tata Institute of Fundamental Research Studies in Mathematics},
    VOLUME = {5},
      NOTE = {With appendices by C. P. Ramanujam and Yuri Manin,
              Corrected reprint of the second (1974) edition},
 PUBLISHER = {Tata Institute of Fundamental Research, Bombay; by Hindustan
              Book Agency, New Delhi},
      YEAR = {2008},
     PAGES = {xii+263},
      ISBN = {978-81-85931-86-9},
   MRCLASS = {14Kxx},
  MRNUMBER = {2514037},
}

@book {Helgason,
    AUTHOR = {Helgason, Sigurdur},
     TITLE = {Differential geometry, {L}ie groups, and symmetric spaces},
    SERIES = {Graduate Studies in Mathematics},
    VOLUME = {34},
      NOTE = {Corrected reprint of the 1978 original},
 PUBLISHER = {American Mathematical Society, Providence, RI},
      YEAR = {2001},
     PAGES = {xxvi+641},
      ISBN = {0-8218-2848-7},
   MRCLASS = {53C35 (22E10 22E46 22E60)},
  MRNUMBER = {1834454},
       DOI = {10.1090/gsm/034},
       URL = {https://doi.org/10.1090/gsm/034},
}

@book {Borel:Intro,
    AUTHOR = {Borel, Armand},
     TITLE = {Introduction aux groupes arithm\'etiques},
    SERIES = {Publications de l'Institut de Math\'ematique de
              l'Universit\'e{} de Strasbourg, XV. Actualit\'es Scientifiques
              et Industrielles},
    VOLUME = {No. 1341},
 PUBLISHER = {Hermann, Paris},
      YEAR = {1969},
     PAGES = {125},
   MRCLASS = {14.50 (20.00)},
  MRNUMBER = {244260},
MRREVIEWER = {James\ E.\ Humphreys},
}

@article {RU,
    AUTHOR = {Richard, Rodolphe and Ullmo, Emmanuel},
     TITLE = {\'Equidistribution de sous-vari\'et\'es faiblement sp\'eciales
              et {$o$}-minimalit\'e: {A}ndr\'e-{O}ort g\'eom\'etrique},
      NOTE = {with an appendix by Jiaming Chen, Richard and Ullmo},
   JOURNAL = {Ann. Inst. Fourier (Grenoble)},
  FJOURNAL = {Universit\'e{} de Grenoble. Annales de l'Institut Fourier},
    VOLUME = {74},
      YEAR = {2024},
    NUMBER = {6},
     PAGES = {2667--2721},
      ISSN = {0373-0956,1777-5310},
   MRCLASS = {14G35 (03C64 14D07 14M17 37A17)},
  MRNUMBER = {4810247},
MRREVIEWER = {Qijun\ Yan},
       DOI = {10.5802/aif.3644},
       URL = {https://doi.org/10.5802/aif.3644},
}

@article {Ullmo:Applications,
    AUTHOR = {Ullmo, Emmanuel},
     TITLE = {Applications du th\'eor\`eme d'{A}x-{L}indemann hyperbolique},
   JOURNAL = {Compos. Math.},
  FJOURNAL = {Compositio Mathematica},
    VOLUME = {150},
      YEAR = {2014},
    NUMBER = {2},
     PAGES = {175--190},
      ISSN = {0010-437X,1570-5846},
   MRCLASS = {14G35 (03C64 11G18)},
  MRNUMBER = {3177266},
MRREVIEWER = {Christopher\ Daw},
       DOI = {10.1112/S0010437X13007446},
       URL = {https://doi.org/10.1112/S0010437X13007446},
}

@article {JvB,
    AUTHOR = {Von Buhren, J\'er\^ome},
     TITLE = {Borne de hauteur semi-effective pour le probl\`eme de
              {M}ordell-{L}ang dans un tore},
   JOURNAL = {Funct. Approx. Comment. Math.},
  FJOURNAL = {Uniwersytet im. Adama Mickiewicza w Poznaniu. Wydzia\l\
              Matematyki i Informatyki. Functiones et Approximatio
              Commentarii Mathematici},
    VOLUME = {61},
      YEAR = {2019},
    NUMBER = {1},
     PAGES = {109--120},
      ISSN = {0208-6573,2080-9433},
   MRCLASS = {11G35 (11G50 14G05)},
  MRNUMBER = {4012365},
MRREVIEWER = {Jorge\ Mello},
       DOI = {10.7169/facm/1779},
       URL = {https://doi.org/10.7169/facm/1779},
}

@article {Rem:IVG,
    AUTHOR = {R\'emond, Ga\"el},
     TITLE = {In\'egalit\'e{} de {V}ojta g\'en\'eralis\'ee},
   JOURNAL = {Bull. Soc. Math. France},
  FJOURNAL = {Bulletin de la Soci\'et\'e{} Math\'ematique de France},
    VOLUME = {133},
      YEAR = {2005},
    NUMBER = {4},
     PAGES = {459--495},
      ISSN = {0037-9484,2102-622X},
   MRCLASS = {11G50 (11G35 14G25)},
  MRNUMBER = {2233693},
MRREVIEWER = {Bjorn\ Poonen},
       DOI = {10.24033/bsmf.2494},
       URL = {https://doi.org/10.24033/bsmf.2494},
}

@article {Rem:IVds,
    AUTHOR = {R\'emond, Ga\"el},
     TITLE = {In\'egalit\'e{} de {V}ojta en dimension sup\'erieure},
   JOURNAL = {Ann. Scuola Norm. Sup. Pisa Cl. Sci. (4)},
  FJOURNAL = {Annali della Scuola Normale Superiore di Pisa. Classe di
              Scienze. Serie IV},
    VOLUME = {29},
      YEAR = {2000},
    NUMBER = {1},
     PAGES = {101--151},
      ISSN = {0391-173X,2036-2145},
   MRCLASS = {11J95 (11G10 11G50 14G05 14K15)},
  MRNUMBER = {1765539},
MRREVIEWER = {Carlo\ Gasbarri},
       URL = {http://www.numdam.org/item?id=ASNSP_2000_4_29_1_101_0},
}

@article {Evertse,
    AUTHOR = {Evertse, Jan-Hendrik},
     TITLE = {An explicit version of {F}altings' product theorem and an
              improvement of {R}oth's lemma},
   JOURNAL = {Acta Arith.},
  FJOURNAL = {Acta Arithmetica},
    VOLUME = {73},
      YEAR = {1995},
    NUMBER = {3},
     PAGES = {215--248},
      ISSN = {0065-1036,1730-6264},
   MRCLASS = {11J17 (11G35 11J13 14G05)},
  MRNUMBER = {1364461},
MRREVIEWER = {Michel\ Waldschmidt},
       DOI = {10.4064/aa-73-3-215-248},
       URL = {https://doi.org/10.4064/aa-73-3-215-248},
}

@article {Ferretti,
    AUTHOR = {Ferretti, Roberto},
     TITLE = {An effective version of {F}altings' product theorem},
   JOURNAL = {Forum Math.},
  FJOURNAL = {Forum Mathematicum},
    VOLUME = {8},
      YEAR = {1996},
    NUMBER = {4},
     PAGES = {401--427},
      ISSN = {0933-7741,1435-5337},
   MRCLASS = {11G35 (11J99 14G40)},
  MRNUMBER = {1393322},
MRREVIEWER = {Klaus\ K\"unnemann},
       DOI = {10.1515/form.1996.8.401},
       URL = {https://doi.org/10.1515/form.1996.8.401},
}

@incollection {Rem:produit,
    AUTHOR = {R\'emond, Ga\"el},
     TITLE = {Sur le th\'eor\`eme du produit},
      NOTE = {21st Journ\'ees Arithm\'etiques (Rome, 2001)},
   JOURNAL = {J. Th\'eor. Nombres Bordeaux},
  FJOURNAL = {Journal de Th\'eorie des Nombres de Bordeaux},
    VOLUME = {13},
      YEAR = {2001},
    NUMBER = {1},
     PAGES = {287--302},
      ISSN = {1246-7405,2118-8572},
   MRCLASS = {11J95 (11G50)},
  MRNUMBER = {1838088},
       DOI = {10.5802/jtnb.322},
       URL = {https://doi.org/10.5802/jtnb.322},
}

@article {KUY,
    AUTHOR = {Klingler, Bruno and Yafaev, Andrei},
     TITLE = {The {A}ndr\'e-{O}ort conjecture},
   JOURNAL = {Ann. of Math. (2)},
  FJOURNAL = {Annals of Mathematics. Second Series},
    VOLUME = {180},
      YEAR = {2014},
    NUMBER = {3},
     PAGES = {867--925},
      ISSN = {0003-486X,1939-8980},
   MRCLASS = {11G18 (14G35)},
  MRNUMBER = {3245009},
MRREVIEWER = {Mihran\ Papikian},
       DOI = {10.4007/annals.2014.180.3.2},
       URL = {https://doi.org/10.4007/annals.2014.180.3.2},
}

@article {EdYa,
    AUTHOR = {Edixhoven, Bas and Yafaev, Andrei},
     TITLE = {Subvarieties of {S}himura varieties},
   JOURNAL = {Ann. of Math. (2)},
  FJOURNAL = {Annals of Mathematics. Second Series},
    VOLUME = {157},
      YEAR = {2003},
    NUMBER = {2},
     PAGES = {621--645},
      ISSN = {0003-486X,1939-8980},
   MRCLASS = {11G18 (11J91)},
  MRNUMBER = {1973057},
MRREVIEWER = {James\ Milne},
       DOI = {10.4007/annals.2003.157.621},
       URL = {https://doi.org/10.4007/annals.2003.157.621},
}

@phdthesis{Yafaev:PhD,
  TITLE = {{Subvarieties of Shimura varieties}},
  AUTHOR = {Yafaev, Andrei},
  URL = {https://theses.hal.science/tel-04391600},
  SCHOOL = {{Universit{\'e} de Rennes 1}},
  YEAR = {2000},
  TYPE = {Theses},
  HAL_ID = {tel-04391600},
  HAL_VERSION = {v1},
}

@article {Faltings:83,
    AUTHOR = {Faltings, G.},
     TITLE = {Endlichkeitss\"atze f\"ur abelsche {V}ariet\"aten \"uber
              {Z}ahlk\"orpern},
   JOURNAL = {Invent. Math.},
  FJOURNAL = {Inventiones Mathematicae},
    VOLUME = {73},
      YEAR = {1983},
    NUMBER = {3},
     PAGES = {349--366},
      ISSN = {0020-9910,1432-1297},
   MRCLASS = {11D41 (11G30 14G25)},
  MRNUMBER = {718935},
MRREVIEWER = {James\ Milne},
       DOI = {10.1007/BF01388432},
       URL = {https://doi.org/10.1007/BF01388432},
}

@article {Faltings:erratum,
    AUTHOR = {Faltings, G.},
     TITLE = {Erratum: ``{F}initeness theorems for abelian varieties over
              number fields''},
   JOURNAL = {Invent. Math.},
  FJOURNAL = {Inventiones Mathematicae},
    VOLUME = {75},
      YEAR = {1984},
    NUMBER = {2},
     PAGES = {381},
      ISSN = {0020-9910,1432-1297},
   MRCLASS = {11D41 (11G30 14G25)},
  MRNUMBER = {732554},
MRREVIEWER = {James\ Milne},
       DOI = {10.1007/BF01388572},
       URL = {https://doi.org/10.1007/BF01388572},
}

@incollection {Faltings:english,
    AUTHOR = {Faltings, Gerd},
     TITLE = {Finiteness theorems for abelian varieties over number fields},
 BOOKTITLE = {Arithmetic geometry ({S}torrs, {C}onn., 1984)},
     PAGES = {9--27},
      NOTE = {Translated from the German original [Invent.\ Math.\ {\bf 73}
              (1983), no.\ 3, 349--366; MR0718935; ibid.\ {\bf 75} (1984),
              no.\ 2, 381; MR0732554] by Edward Shipz},
 PUBLISHER = {Springer, New York},
      YEAR = {1986},
      ISBN = {0-387-96311-1},
   MRCLASS = {11G10 (14K15)},
  MRNUMBER = {861971},
}

@Inbook{Raynaud:1983,
author="Raynaud, Michel",
editor="Artin, Michael
and Tate, John",
title="Sous-vari{\'e}t{\'e}s d'une vari{\'e}t{\'e} ab{\'e}lienne et points de torsion",
bookTitle="Arithmetic and Geometry: Papers Dedicated to I.R. Shafarevich on the Occasion of His Sixtieth Birthday Volume I Arithmetic",
year="1983",
publisher="Birkh{\"a}user Boston",
address="Boston, MA",
pages="327--352",
isbn="978-1-4757-9284-3",
doi="10.1007/978-1-4757-9284-3_14",
url="https://doi.org/10.1007/978-1-4757-9284-3_14"
}

@article {Hindry:1988,
    AUTHOR = {Hindry, Marc},
     TITLE = {Autour d'une conjecture de {S}erge {L}ang},
   JOURNAL = {Invent. Math.},
  FJOURNAL = {Inventiones Mathematicae},
    VOLUME = {94},
      YEAR = {1988},
    NUMBER = {3},
     PAGES = {575--603},
      ISSN = {0020-9910,1432-1297},
   MRCLASS = {11G10 (11J89 14K15)},
  MRNUMBER = {969244},
MRREVIEWER = {Michel\ Laurent},
       DOI = {10.1007/BF01394276},
       URL = {https://doi.org/10.1007/BF01394276},
}

@article {PZ:08,
    AUTHOR = {Pila, Jonathan and Zannier, Umberto},
     TITLE = {Rational points in periodic analytic sets and the
              {M}anin-{M}umford conjecture},
   JOURNAL = {Atti Accad. Naz. Lincei Rend. Lincei Mat. Appl.},
  FJOURNAL = {Atti della Accademia Nazionale dei Lincei. Rendiconti Lincei.
              Matematica e Applicazioni},
    VOLUME = {19},
      YEAR = {2008},
    NUMBER = {2},
     PAGES = {149--162},
      ISSN = {1120-6330,1720-0768},
   MRCLASS = {11J95 (11G10 14G05)},
  MRNUMBER = {2411018},
MRREVIEWER = {Pavlos\ Tzermias},
       DOI = {10.4171/RLM/514},
       URL = {https://doi.org/10.4171/RLM/514},
}

@article {R:Weyl1,
    AUTHOR = {Richard, Rodolphe},
     TITLE = {Manin-{M}umford par le crit\`ere de {W}eyl},
   JOURNAL = {J. Number Theory},
  FJOURNAL = {Journal of Number Theory},
    VOLUME = {239},
      YEAR = {2022},
     PAGES = {137--150},
      ISSN = {0022-314X,1096-1658},
   MRCLASS = {11G10 (11K06 14G17 14K15)},
  MRNUMBER = {4434490},
       DOI = {10.1016/j.jnt.2021.11.007},
       URL = {https://doi.org/10.1016/j.jnt.2021.11.007},
}

@article {R:Toulouse,
    AUTHOR = {Richard, Rodolphe},
     TITLE = {Manin-{M}umford topologique fort},
   JOURNAL = {Ann. Fac. Sci. Toulouse Math. (6)},
  FJOURNAL = {Annales de la Facult\'e{} des Sciences de Toulouse.
              Math\'ematiques. S\'erie 6},
    VOLUME = {33},
      YEAR = {2024},
    NUMBER = {2},
     PAGES = {419--446},
      ISSN = {0240-2963,2258-7519},
   MRCLASS = {11G10 (11K06 14E05)},
  MRNUMBER = {4806789},
MRREVIEWER = {Christian\ Wuthrich},
       DOI = {10.5802/afst.1776},
       URL = {https://doi.org/10.5802/afst.1776},
}

@article {UY:Shafa,
    AUTHOR = {Ullmo, Emmanuel and Yafaev, Andrei},
     TITLE = {Mumford-{T}ate and generalised {S}hafarevich conjectures},
   JOURNAL = {Ann. Math. Qu\'e.},
  FJOURNAL = {Annales Math\'ematiques du Qu\'ebec},
    VOLUME = {37},
      YEAR = {2013},
    NUMBER = {2},
     PAGES = {255--284},
      ISSN = {2195-4755,2195-4763},
   MRCLASS = {11G18 (11G10)},
  MRNUMBER = {3117743},
MRREVIEWER = {Susan\ L.\ Schmoyer},
       DOI = {10.1007/s40316-013-0009-4},
       URL = {https://doi.org/10.1007/s40316-013-0009-4},
}

@misc{RY:New,
Author = {Rodolphe Richard and Andrei Yafaev},
Title = {An invariant of Special subvarieties and Large Degree Conjecture},
Year = {2027},
Eprint = {In preparation},
}

@misc{Daw:Review,
      title={Unlikely intersections in Shimura varieties and beyond: a survey}, 
      author={Christopher Daw},
      year={2026},
      eprint={arXiv:2506.02900},
      archivePrefix={arXiv},
      primaryClass={math.NT},
      url={https://arxiv.org/abs/2506.02900}, 
}

@misc{RY:Hybrid1,
Author = {Rodolphe Richard and Andrei Yafaev},
Title = {Hybrid Conjecture in a Mixed Shimura variety},
Year = {2026},
      archivePrefix={arXiv},
      primaryClass={math.NT},
Eprint = {arXiv:2604.23376},
url={https://arxiv.org/abs/2604.23376}, 
}

@article {BD,
    AUTHOR = {Barroero, Fabrizio and Dill, Gabriel A.},
     TITLE = {Hecke orbits and the {M}ordell-{L}ang conjecture in
              distinguished categories},
   JOURNAL = {J. Number Theory},
  FJOURNAL = {Journal of Number Theory},
    VOLUME = {287},
      YEAR = {2026},
     PAGES = {154--190},
      ISSN = {0022-314X,1096-1658},
   MRCLASS = {11G18 (14G35 14K10 14L10)},
  MRNUMBER = {5075853},
MRREVIEWER = {Ricardo\ Bianconi},
       DOI = {10.1016/j.jnt.2026.01.004},
       URL = {https://doi.org/10.1016/j.jnt.2026.01.004},
}

@article {Gao:Crelle2015,
    AUTHOR = {Gao, Ziyang},
     TITLE = {Towards the {A}ndre-{O}ort conjecture for mixed {S}himura
              varieties: the {A}x-{L}indemann theorem and lower bounds for
              {G}alois orbits of special points},
   JOURNAL = {J. Reine Angew. Math.},
  FJOURNAL = {Journal f\"ur die Reine und Angewandte Mathematik. [Crelle's
              Journal]},
    VOLUME = {732},
      YEAR = {2017},
     PAGES = {85--146},
      ISSN = {0075-4102,1435-5345},
   MRCLASS = {14G35 (11G18 14C30)},
  MRNUMBER = {3717089},
MRREVIEWER = {Rolf\ Berndt},
       DOI = {10.1515/crelle-2014-0127},
       URL = {https://doi.org/10.1515/crelle-2014-0127},
}

@phdthesis{Gao:PhD,
  TITLE = {{Le th{\'e}or{\`e}me d'Ax-Lindemann mixte et ses applications {\`a} la conjecture de Zilber-Pink}},
  AUTHOR = {Gao, Ziyang},
  URL = {https://theses.hal.science/tel-01321110},
  NUMBER = {2014PA112347},
  SCHOOL = {{Universit{\'e} Paris Sud - Paris XI ; Universiteit Leiden (Leyde, Pays-Bas)}},
  YEAR = {2014},
  MONTH = Nov,
  DOI = {10.70675/826f36b6z2e5bz4155z9e68z78f93f5b2de6},
  TYPE = {Theses},
  HAL_ID = {tel-01321110},
  HAL_VERSION = {v1},
}

@article {GaoKl:MathAnn23,
    AUTHOR = {Gao, Ziyang and Klingler, Bruno},
     TITLE = {The {A}x-{S}chanuel conjecture for variations of mixed {H}odge
              structures},
   JOURNAL = {Math. Ann.},
  FJOURNAL = {Mathematische Annalen},
    VOLUME = {388},
      YEAR = {2024},
    NUMBER = {4},
     PAGES = {3847--3895},
      ISSN = {0025-5831,1432-1807},
   MRCLASS = {14D07 (32G20 32S35)},
  MRNUMBER = {4721781},
MRREVIEWER = {Ruijie\ Yang},
       DOI = {10.1007/s00208-023-02614-w},
       URL = {https://doi.org/10.1007/s00208-023-02614-w},
}

@article {BBKT:24,
    AUTHOR = {Bakker, Benjamin and Brunebarbe, Yohan and Klingler, Bruno and
              Tsimerman, Jacob},
     TITLE = {Definability of mixed period maps},
   JOURNAL = {J. Eur. Math. Soc. (JEMS)},
  FJOURNAL = {Journal of the European Mathematical Society (JEMS)},
    VOLUME = {26},
      YEAR = {2024},
    NUMBER = {6},
     PAGES = {2191--2209},
      ISSN = {1435-9855,1435-9863},
   MRCLASS = {03C64 (14C30 22F30 32S35)},
  MRNUMBER = {4742809},
MRREVIEWER = {Tobias\ Kaiser},
       DOI = {10.4171/jems/1319},
       URL = {https://doi.org/10.4171/jems/1319},
}

@article {PS:13,
    AUTHOR = {Peterzil, Ya'acov and Starchenko, Sergei},
     TITLE = {Definability of restricted theta functions and families of
              abelian varieties},
   JOURNAL = {Duke Math. J.},
  FJOURNAL = {Duke Mathematical Journal},
    VOLUME = {162},
      YEAR = {2013},
    NUMBER = {4},
     PAGES = {731--765},
      ISSN = {0012-7094,1547-7398},
   MRCLASS = {03C64 (11F46 11G18 14G35 14K25)},
  MRNUMBER = {3039679},
MRREVIEWER = {Jean-Philippe\ Rolin},
       DOI = {10.1215/00127094-2080018},
       URL = {https://doi.org/10.1215/00127094-2080018},
}

@article {MW:IHES,
    AUTHOR = {Masser, D. W. and W\"ustholz, G.},
     TITLE = {Factorization estimates for abelian varieties},
   JOURNAL = {Inst. Hautes \'Etudes Sci. Publ. Math.},
  FJOURNAL = {Institut des Hautes \'Etudes Scientifiques. Publications
              Math\'ematiques},
    NUMBER = {81},
      YEAR = {1995},
     PAGES = {5--24},
      ISSN = {0073-8301,1618-1913},
   MRCLASS = {11G10 (14K02)},
  MRNUMBER = {1361754},
MRREVIEWER = {Enric\ Nart},
       URL = {http://www.numdam.org/item?id=PMIHES_1995__81__5_0},
}

@article {RoyThunder,
    AUTHOR = {Roy, Damien and Thunder, Jeffrey Lin},
     TITLE = {An absolute {S}iegel's lemma},
   JOURNAL = {J. Reine Angew. Math.},
  FJOURNAL = {Journal f\"ur die Reine und Angewandte Mathematik. [Crelle's
              Journal]},
    VOLUME = {476},
      YEAR = {1996},
     PAGES = {1--26},
      ISSN = {0075-4102,1435-5345},
   MRCLASS = {11J13 (11H50 11J61 11R56)},
  MRNUMBER = {1401695},
MRREVIEWER = {Michel\ Waldschmidt},
       DOI = {10.1515/crll.1996.476.1},
       URL = {https://doi.org/10.1515/crll.1996.476.1},
}

@article {RoyThunder2,
    AUTHOR = {Roy, Damien and Thunder, Jeffrey Lin},
     TITLE = {Addendum and erratum to: ``{A}n absolute {S}iegel's lemma''
              [{J}. {R}eine {A}ngew.\ {M}ath.\ {\bf 476} (1996), 1--26;
              {MR}1401695 (97h:11075)]},
   JOURNAL = {J. Reine Angew. Math.},
  FJOURNAL = {Journal f\"ur die Reine und Angewandte Mathematik. [Crelle's
              Journal]},
    VOLUME = {508},
      YEAR = {1999},
     PAGES = {47--51},
      ISSN = {0075-4102,1435-5345},
   MRCLASS = {11J13 (11H50 11J61 11R56)},
  MRNUMBER = {1676868},
MRREVIEWER = {Michel\ Waldschmidt},
       DOI = {10.1515/crll.1999.029},
       URL = {https://doi.org/10.1515/crll.1999.029},
}

@book {BG,
    AUTHOR = {Bombieri, Enrico and Gubler, Walter},
     TITLE = {Heights in {D}iophantine geometry},
    SERIES = {New Mathematical Monographs},
    VOLUME = {4},
 PUBLISHER = {Cambridge University Press, Cambridge},
      YEAR = {2006},
     PAGES = {xvi+652},
      ISBN = {978-0-521-84615-8},
   MRCLASS = {11G50 (11-02 11G10 11G30 11J68 14G40)},
  MRNUMBER = {2216774},
MRREVIEWER = {Yuri\ Bilu},
       DOI = {10.1017/CBO9780511542879},
       URL = {https://doi.org/10.1017/CBO9780511542879},
}

@article {Tijdeman,
    AUTHOR = {Tijdeman, R.},
     TITLE = {On the maximal distance between integers composed of small
              primes},
   JOURNAL = {Compositio Math.},
  FJOURNAL = {Compositio Mathematica},
    VOLUME = {28},
      YEAR = {1974},
     PAGES = {159--162},
      ISSN = {0010-437X,1570-5846},
   MRCLASS = {10H20},
  MRNUMBER = {345917},
MRREVIEWER = {Ivan\ Niven},
}

@article {BS:tens,
    AUTHOR = {Bauer, Th. and Szemberg, T.},
     TITLE = {On tensor products of ample line bundles on abelian varieties},
   JOURNAL = {Math. Z.},
  FJOURNAL = {Mathematische Zeitschrift},
    VOLUME = {223},
      YEAR = {1996},
    NUMBER = {1},
     PAGES = {79--85},
      ISSN = {0025-5874,1432-1823},
   MRCLASS = {14K05 (14C20)},
  MRNUMBER = {1408863},
MRREVIEWER = {H.\ Lange},
       DOI = {10.1007/PL00004266},
       URL = {https://doi.org/10.1007/PL00004266},
}

@article {Dill:GVRI,
    AUTHOR = {Dill, Gabriel A.},
     TITLE = {Generalized {V}ojta-{R}\'emond inequality},
   JOURNAL = {Int. J. Number Theory},
  FJOURNAL = {International Journal of Number Theory},
    VOLUME = {16},
      YEAR = {2020},
    NUMBER = {1},
     PAGES = {107--120},
      ISSN = {1793-0421,1793-7310},
   MRCLASS = {11G35 (11G50 14G25 14G40)},
  MRNUMBER = {4059126},
MRREVIEWER = {\'Eric\ Gaudron},
       DOI = {10.1142/S1793042120500062},
       URL = {https://doi.org/10.1142/S1793042120500062},
}

@book {VdD,
    AUTHOR = {van den Dries, Lou},
     TITLE = {Tame topology and o-minimal structures},
    SERIES = {London Mathematical Society Lecture Note Series},
    VOLUME = {248},
 PUBLISHER = {Cambridge University Press, Cambridge},
      YEAR = {1998},
     PAGES = {x+180},
      ISBN = {0-521-59838-9},
   MRCLASS = {03-02 (03C50 03C60 14P10 52-02 54-02 55-02 57-02)},
  MRNUMBER = {1633348},
MRREVIEWER = {O.\ V.\ Belegradek},
       DOI = {10.1017/CBO9780511525919},
       URL = {https://doi.org/10.1017/CBO9780511525919},
}

@article {Moonen,
    AUTHOR = {Moonen, Ben},
     TITLE = {Linearity properties of {S}himura varieties. {I}},
   JOURNAL = {J. Algebraic Geom.},
  FJOURNAL = {Journal of Algebraic Geometry},
    VOLUME = {7},
      YEAR = {1998},
    NUMBER = {3},
     PAGES = {539--567},
      ISSN = {1056-3911,1534-7486},
   MRCLASS = {14G35},
  MRNUMBER = {1618140},
MRREVIEWER = {Conjeeveram\ S.\ Rajan},
}

@article {Sombra,
    AUTHOR = {Krick, Teresa and Pardo, Luis Miguel and Sombra, Mart\'in},
     TITLE = {Sharp estimates for the arithmetic {N}ullstellensatz},
   JOURNAL = {Duke Math. J.},
  FJOURNAL = {Duke Mathematical Journal},
    VOLUME = {109},
      YEAR = {2001},
    NUMBER = {3},
     PAGES = {521--598},
      ISSN = {0012-7094,1547-7398},
   MRCLASS = {11G50 (11G35 13P10 14Q20)},
  MRNUMBER = {1853355},
MRREVIEWER = {J\"org\ Jahnel},
       DOI = {10.1215/S0012-7094-01-10934-4},
       URL = {https://doi.org/10.1215/S0012-7094-01-10934-4},
}

@inproceedings {Gao:panorama,
    AUTHOR = {Gao, Ziyang},
     TITLE = {Panorama on {A}x type transcendence results},
 BOOKTITLE = {Proceedings of the {S}eventh {I}nternational {C}ongress of
              {C}hinese {M}athematicians. {V}ol. {II}},
    SERIES = {Adv. Lect. Math. (ALM)},
    VOLUME = {44},
     PAGES = {33--51},
 PUBLISHER = {Int. Press, Somerville, MA},
      YEAR = {2019},
      ISBN = {978-1-57146-370-8},
   MRCLASS = {11G18 (14G35)},
  MRNUMBER = {3971889},
MRREVIEWER = {Yuri\ Bilu},
}

@book {Sogge,
    AUTHOR = {Sogge, Christopher D.},
     TITLE = {Fourier integrals in classical analysis},
    SERIES = {Cambridge Tracts in Mathematics},
    VOLUME = {210},
   EDITION = {Second},
 PUBLISHER = {Cambridge University Press, Cambridge},
      YEAR = {2017},
     PAGES = {xiv+334},
      ISBN = {978-1-107-12007-5},
   MRCLASS = {42-02 (35S05 35S30 42B15 42B20 47G30 58J40 58J47)},
  MRNUMBER = {3645429},
       DOI = {10.1017/9781316341186},
       URL = {https://doi.org/10.1017/9781316341186},
}
\end{document}